\documentclass{amsart}

\usepackage{amsmath}
\usepackage{amscd}
\usepackage{amssymb}
\usepackage{mathabx}
\usepackage{amsthm}
\usepackage{enumerate}
\usepackage[normalem]{ulem}
\usepackage{mathtools}
\usepackage[usenames,dvipsnames]{xcolor}
\usepackage{stmaryrd}
\usepackage[left=1in,top=1in,right=1in]{geometry}
\usepackage[T2A]{fontenc}
\usepackage[utf8]{inputenc}
\usepackage{mathrsfs}
\usepackage{tikz,quiver}

\newtheorem{thm}{Theorem}[section]
\newtheorem{lem}[thm]{Lemma}
\newtheorem{prop}[thm]{Proposition}
\newtheorem{cor}[thm]{Corollary}

\theoremstyle{definition}
\newtheorem{defn}[thm]{Definition}
\newtheorem{ex}[thm]{Example}
\newtheorem{rem}[thm]{Remark}

\numberwithin{equation}{section}

\newcommand{\bC}{{\mathbb C}}

\newcommand{\bE}{{\mathbb E}}
\newcommand{\bF}{{\mathbb F}}

\newcommand{\bK}{{\mathbb K}}

\newcommand{\bM}{{\mathbb M}}
\newcommand{\bN}{{\mathbb N}}

\newcommand{\bR}{{\mathbb R}}

\newcommand{\bZ}{{\mathbb Z}}

\newcommand{\cH}{{\mathcal H}}

\newcommand{\cK}{{\mathcal K}}

\newcommand{\cT}{{\mathcal T}}
\newcommand{\cU}{{\mathcal U}}

\renewcommand{\Re}{\operatorname{Re}}
\renewcommand{\Im}{\operatorname{Im}}
\DeclareMathOperator{\Spec}{Spec}

\DeclareMathOperator{\id}{id}

\DeclareMathOperator{\tr}{tr}
\DeclareMathOperator{\Tr}{Tr}

\DeclareMathOperator{\Span}{span}

\DeclareMathOperator{\supp}{supp}

\DeclareMathOperator{\Ball}{Ball}

\DeclareMathOperator{\Ext}{Ext}

\DeclareMathOperator{\co}{co}

\DeclarePairedDelimiter{\norm}{\lVert}{\rVert}
\DeclarePairedDelimiter{\ip}{\langle}{\rangle}

\usepackage[bookmarks=true, colorlinks=true, linkcolor=blue, citecolor= red,hypertexnames=false,pdftex,
            pdfproducer={Latex with hyperref},
            pdfcreator={pdflatexl}]{hyperref}

\let\oldtocsubsection=\tocsubsection
\renewcommand{\tocsubsection}[2]{\hspace{.75cm}\oldtocsubsection{#1}{#2}}
\begin{document}

\title{Selflessness with respect to a family of traces}

\author{Felipe Flores}
\address{\parbox{\linewidth}{Department of Mathematics, University of Virginia, \\
141 Cabell Drive, Kerchof Hall,
P.O. Box 400137
Charlottesville, VA 22904}}
\email{floresllarena@gmail.com}

\author{Ben Hayes}
\address{\parbox{\linewidth}{Department of Mathematics, University of Virginia, \\
141 Cabell Drive, Kerchof Hall,
P.O. Box 400137
Charlottesville, VA 22904}}
\email{brh5c@virginia.edu}

\author{Aareyan Manzoor}
\address{\parbox{\linewidth}{Department of Mathemetics, University of Waterloo\\
200 University Avenue, 
Waterloo, Ontario, Canada N2L 3G1
}}
\email{a2manzoo@uwaterloo.ca}

\author{Christopher Schafhauser}
\address{\parbox{\linewidth}{Department of Mathematics, University of Nebraska--Lincoln,
\\ 203 Avery Hall, 1144 T St.,
Lincoln, NE 68588}}
\email{cschafhauser2@unl.edu}

\maketitle







\begin{abstract}
We study strict comparison, pureness, and stable rank for $C^*$-algebras with multiple traces. To this end, we define two notions of selflessness for a unital, non-simple $C^{*}$-algebra $A$ with respect to a compact, nonconvex family of traces $K\subseteq \mathcal T(A)$: plain selflessness and uniform selflessness. Selflessness of $(A,K)$ implies strict comparison of $A$, a uniform Dixmier averaging property, that every nonzero quotient has a tracial state,  that $\cT(A)$ is a Bauer simplex with extreme points $K$, and that $A$ has stable rank at most $2$. In the case that $A$ is a $C^{*}$-bundle over $K$, both notions are equivalent and imply that $A$ is pure. 

In particular, we obtain the following results:
\begin{enumerate}
    \item Selflessness for reduced group $C^*$-algebras associated with central extensions of PHP groups. When the PHP group is exact, we also obtain that the associated $C^*$-algebra is pure. This applies to central extensions of acylindrically hyperbolic groups with trivial finite radical.
    \item Locally trivial bundles of monotracial selfless algebras are selfless. In particular, we prove $C[0,1]^n\otimes A$ has stable rank $2$ when $A$ is unital, simple, monotracial, and pure and $n>1$,
    \item Continuous bundles of unital, simple, monotracial and pure $C^*$-algebras over a finite dimensional base are selfless and hence pure.
    \item Selflessness for amalgamated free products $A_1 \ast_B A_2$ with $B$ containing an algebra $D$ central in both $A_1$ and $A_2$ whenever $A_1$ and $A_2$ satisfy natural Avitzour-type conditions and $B$ satisfies natural weak malnormality-type conditions with respect to $D$.
\end{enumerate}
\end{abstract}

\section{Introduction}

Selflessness for $C^{*}$-algebras was introduced in the recent foundational work of Robert \cite{robert2023selfless}. Much of the interest in selflessness comes from the fact that in the tracial setting, it implies many desirable structural properties, such as simplicity, unique trace, stable rank one, and strict comparison by the unique trace. Robert's approach for strict comparison builds on techniques established in the works of Dykema-R\o rdam on free products \cite{DykemaRordamI, DykemaRordamII} (see also Barlak-Szab\'o \cite{BarlakSzabo2016seqsplit} for the related notion of sequentially split homomorphisms).

The notion of strict comparison was first defined by Blackadar in \cite{BlackadarComparison} as a means to generalize the notion of Murray-von Neumann equivalence of projections to a general $C^{*}$-algebra, even for $C^*$-algebras lacking projections. In \cite{RordamCuntz}, strict comparison is reframed in terms of the Cuntz semigroup, introduced in \cite{Cuntz} (see \cite{gardella2022moderntheorycuntzsemigroups} for a recent survey). We state this definition now: for positive elements $a$ and $b$ in a $C^*$-algebra $A$, one says that $a$ is \emph{Cuntz subequivalent} to $b$ if there exists a sequence $(x_n)_{n\in \mathbb{N}} \subseteq  A$ such that $x_nbx_n^*\rightarrow a$. Now, if $\tau$ is a quasitrace on $A$, we denote by $\Tr\otimes \tau$ the canonical extension of $\tau$ to $\bK\otimes A$. Being a quasitrace, for every $a\in (\bK\otimes A)_{+}$ there is a  unique Borel measure $\mu_{a,\Tr\otimes \tau}$ on $\Spec(a)$ such that 
\[(\Tr\otimes \tau)(f(a))=\int f\,d\mu_{a,\Tr\otimes \tau} \text{ for all $f\in C_{0}(\Spec(a))_{+}.$}\]
We set $d_{\tau}(a)=\mu_{a,\Tr\otimes \tau}((0,\infty))$. 
We say that $A$ has \emph{strict comparison} if 
$$
 d_\tau(a)<d_\tau(b)\quad\hbox{for every quasitrace }\tau
 \quad\Longrightarrow\quad a\lesssim b,
 \qquad \forall a,b\in(\bK\otimes A)_+.
$$
This phenomenon is particularly interesting when strict comparison can be carried out by traces alone, which will be the case in this article. Indeed, we say that $A$ has strict comparison with respect to $K\subseteq \mathcal T(A)$ if the condition $d_\tau(a)<d_\tau(b)$ only needs to be satisfied by all $\tau \in K$ for us to conclude that $a\lesssim b$.

Selflessness was quickly exploited in the influential work carried out by Amrutam-Gao-Kunnawalkam Elayavalli-Patchell \cite{AGKEP}, which used Louder and Magee's quantitative Baumslag-Solitar lemma from \cite{loudermagee2025limitgroups} to show reduced free group algebras are selfless with respect to their unique trace and hence have strict comparison with respect to said trace. This settled a widely-known open problem with initial motivations arising from \cite{DykemaRordamI, DykemaRordamII}.
Since then, the subject has developed rapidly, and many natural classes of $C^{*}$-algebras have been shown to be selfless (see, e.g., \cite{arimoto2026mathrmcselflessnessgroupshomeomorphisms, basu2026selfless,bell2026selflessnonnuclearcrossedproducts, fmmm2025selflessfreeprod, flores2026simplicity, HKER,  HKEPR,GaoKunnawalkamElayavalliPatchellTeryoshin2026,klisse2026newcharacterisationselflessness,omland2026mathcal,  raum2025strict, vigdorovich2025st, vigdorovich2026selfless}).

For connections to $W^{*}$-bundles and tracially complete $C^{*}$-algebras, as well as for developing the theory of strict comparison beyond the class of simple $C^{*}$-algebras, it is useful to explore what selflessness would mean for a non-simple $C^{*}$-algebra, particularly one that has many traces. 
In this paper, we develop two notions of selflessness for a unital $C^{*}$-algebra $A$ with respect to a compact (but not convex) subset $K$ of the tracial state space $\cT(A)$.  For notation, if $\tau\in \cT(A)$, we use $\pi_{\tau}$ for its associated GNS representation. The first version of selflessness of $(A,K)$ is called \emph{uniform selflessness}. This property amounts to demanding the existence of a net $(u_{i})_{i}$ of unitaries in $A$ such that for any finite tuple $a\in A^{\ell}$ and any noncommutative $*$-polynomial $P$, we have that $\tau(P(a,u_{i}))$ and $\|P(\pi_{\tau}(a),\pi_{\tau}(u_{i}))\|$ are close, uniformly for $\tau\in K$,  to $\tau(P(a,v))$, $\|P(\pi_{\tau}(a),v)\|$, where $v$ is a unitary free from $\pi_{\tau}(A)$ and distributed according to Lebesgue measure on the circle (see Definition \ref{defn:main defn} for more details).

The second definition, which we deem \emph{selflessness} of the pair $(A,K)$, is built on the uniform reduced free product $(A,K_{A})*(B,K_{B})$ of two pairs of unital $C^{*}$-algebras equipped with compact, faithful families of traces of $K_{A}$ and $K_{B}$ (see Definition \ref{defn: uniform free product} for the precise definitions). Selflessness of $(A,K)$ amounts to demanding that the first factor embedding $(A,K)$ into $(A,K)*(C^{*}_{\lambda}(\bZ),\tau_{\bZ})$ is existential in the sense that there is an isometric embedding of $(A,K)*(C^{*}_{\lambda}(\bZ),\tau_{\bZ})$ into some norm ultrapower $A_\mathcal{U}$ (here $\mathcal{U}$ is a cofinal ultrafilter on a directed set) so that all limit traces in $A_\mathcal{U}$ arising from nets of elements of $K$ pull back to an element of $\{\tau*\tau_{\bZ}:\tau\in K\}$ (see Definition \ref{defn:plain selflessness} for more details).

We show that selflessness and uniform selflessness of the pair $(A,K)$ have the following structural consequences.

\begin{thm}\label{thm:main thm intro1}
Let $A$ be  a unital $C^{*}$-algebra and $K$ a weak$^{*}$-compact and faithful subset of the tracial state space.
\begin{enumerate}[(i)]
\item If $(A,K)$ is uniformly selfless, then $(A,K)$ is selfless.
\item Suppose $(A,K)$ is selfless.
\begin{enumerate}[(a)]
\item There is a unique $*$-isomorphism $\phi\colon C(K)\to Z(A)$ satisfying $\pi_{\tau}(\phi(f))=f(\tau)$. Furthermore, we have a conditional expectation $\bE\colon A\to C(K)$ given by $\bE(a)(\tau)=\tau(a)$. 
\item $A$ satisfies uniform Dixmier averaging with respect to $\bE$: given $\varepsilon>0$ and $a\in A$, we may find $u_{1},\cdots,u_{n}\in \cU(A)$ with
\[\Big\|\bE(a)-\frac{1}{n}\sum_{j=1}^{n}u_{j}au_{j}^{*}\Big\|<\varepsilon.\] \label{item:UDA intro}
\item $\cT(A)$ is a Bauer simplex with $\Ext(\cT(A))=K$.
\item Every nonzero quotient of $A$ has a tracial state.
\item $A$ has strict comparison with respect to $\cT(A)$.
\item All 2-quasitraces on $A$ are traces.
\item $(\pi_{\tau}(A),\tau)$ is selfless for all $\tau\in K$.
\item The map $\tau\mapsto \ker(\pi_{\tau})$ gives a bijection between $K$ and the set of maximal ideals of $K$.
\item $A$ is tracially pure.\footnote{There is some debate as to what tracial pureness should mean in the non-simple setting, we refer the reader to Definition \ref{defn: tracial pure} for what our convention is.}
\item $A$ has stable rank at most $2$.  \label{item: tsr 2}
\end{enumerate}
\item \label{item: bundle hypothesis intro} Suppose that $\tau\mapsto \|\pi_{\tau}(a)\|$ is continuous for all $a\in A$.
\begin{enumerate}[(a)]
\item $(A,K)$ is selfless if and only if $(A,K)$ is uniformly selfless.
\item If $(A,K)$ is selfless, then $A$ is a pure $C^{*}$-algebra. 
\end{enumerate}
\end{enumerate}
\end{thm}

We do not know if selflessness of $(A,K)$ implies that $(A,K)$ is uniformly selfless when the additional assumption of (\ref{item: bundle hypothesis intro}) is dropped. 

The reader should compare Theorem \ref{thm:main thm intro1}  with the known consequences of selflessness for a $C^{*}$-algebra with respect to a fixed trace $\tau$ (i.e., when $K$ is a point). Firstly, selflessness still implies strict comparison.
Secondly,  selflessness of $(A,K)$ implies a  natural replacement for the fact that selflessness with respect to one trace implies Dixmier averaging for that trace. The fact that $\cT(A)$ is a Bauer simplex with $\Ext(\cT(A))=K$ is a suitable replacement for monotraciality by saying that $K$ gives all extremal traces. Meanwhile,  we have a replacement for simplicity by saying that $K$ parameterizes all maximal ideals of $A$. Selflessness of a  $C^{*}$-algebra may be viewed as a $C^{*}$-analogue of a $\textrm{II}_{1}$-factor (via Popa's theorem \cite{popa1995free}  characterizing being a $\textrm{II}_{1}$-factor as having a Haar unitary in the ultrapower freely independent of the diagonal; see also \cite{robert2026strictcomparisonselflessness}, which satisfactorily shows that in the tracial setting, selflessness is the $C^{*}$-analog to characterizing a $\textrm{II}_{1}$-factor as being an infinite dimensional factor with a finite trace).
Every $\textrm{II}_{1}$-von Neumann algebra
has a faithful center-valued trace. Similarly, if $(A,K)$ is selfless, then analogously  $A$ has a faithful center-valued trace. Since each $\pi_{\tau}(A)$ is selfless for $\tau\in K$, this can be viewed as analogous to a $\textrm{II}_{1}$ von Neumann algebra having a center-valued trace with $\textrm{II}_{1}$-factor fibers. Finally, stable rank at most $2$ should be viewed as analogous to stable rank one. Under the assumption of (\ref{item: bundle hypothesis intro}) (i.e., the case where $A$ is a $C^{*}$-bundle over $K$), we get pureness, which implies being nowhere scattered. In \cite{TVNowhereScattered}, nowhere scatteredness was shown to be the $C^{*}$-algebraic version of having no type $I$ summand, lending more credence to the belief that selflessness with respect to a family of traces is the $C^{*}$-algebraic version of a type $\textrm{II}_{1}$ von Neumann algebra. Our proof of pureness in the setting of $C^{*}$-bundles heavily utilizes that we may restrict a uniformly selfless pair $(A,K)$ to any closed subset $F$ of $K$ and maintain being uniformly selfless. This is clear when $(A,K)$ is uniformly selfless, but less so when $(A,K)$ is only selfless. It is helpful that in the setting of $C^{*}$-bundles, both conditions are equivalent.  

There has been a very active program to study strict comparison and pureness for reduced group $C^*$-algebras. Indeed, recently many classes of groups have been proven to be $C^*$-selfless, and as a result, they have pure reduced $C^*$-algebras. One of the major mechanisms for this has been proving that a group satisfies Ozawa's property PHP (see \cite{ozawa2025proximalityselflessnessgroupcalgebras}).  It was conjectured in \cite{Thiel2026PureGroups} that all non-amenable groups should be pure, which was subsequently disproved in \cite{Bell2026Nonamenable}. This work makes it interesting to find more examples of groups with pure $C^*$-algebras to indicate what the right characterization should be if its not just non-amenable. The group in question is not known to fail strict comparison, so the question of strict comparison in non-amenable groups remains open. Towards these ends, we prove strict comparison and pureness for a large class of non-simple reduced group $C^*$-algebras:

\begin{thm}\label{intro:central-ext}(See Theorem \ref{central-ext})
    Suppose that $G$ is a countable discrete group and that $G/Z(G)$ has Ozawa's property PHP (see Definition \ref{defn:php}) and let $\omega\in Z^2(G,\mathbb{T})$ be a 2-cocycle. Then $C_\lambda^*(G,\omega)$ is selfless with respect to it's extreme traces. In particular, $C^{*}_{\lambda}(G,\omega)$ has strict comparison with respect to traces.
    
      Furthermore, if $G/Z(G)$ is also assumed to be exact, then $C^{*}_{\lambda}(G,\omega),$ is also uniformly selfless and pure. 
\end{thm}
Note that in the above theorem, if $G/Z(G)$ is not exact, we might not obtain a continuous bundle. In this case, the fibers don't need to have faithful traces, and these might exhibit failure of pureness.
We remark that the class of PHP groups contains every acylindrically hyperbolic group with trivial finite radical \cite{ozawa2025proximalityselflessnessgroupcalgebras} and every non-trivial linear group with trivial amenable radical \cite{vigdorovich2026selfless}. Before this, the only non-simple reduced group algebras that were known to have strict comparison/pureness essentially came from selfless groups: finite extensions of certain such groups \cite{flores2026purenessstablerankreduced} and certain products with such groups \cite{GouldRobert2026, SethVilalta2026}.  It was suggested in \cite{flores2026purenessstablerankreduced} that pureness results for cocycle twisted group algebras should be useful in proving pureness results for extensions of groups, and indeed such results were necessary for us to even prove selflessness for the untwisted group algebra. We prove the cocycle twist in the theorem above to aid in future results on e.g. iterated central extensions.

In \cite{SethVilalta2026}, Seth and Vilalta proved that trivial bundles produce pure $C^*$-algebras, as long as the fibers are pure and simple. Their result implies that the $C^*$-algebra of a direct product of an abelian group and a PHP group is pure. Note that the above stated theorem does not fully recover this result due to the exactness hypothesis. However, the next theorem will recover this result, as it deals with locally trivial bundles whose fibers are monotracially selfless.

\begin{thm}\label{intro: trivial-bundle}(See Theorems \ref{thm: trivial bundles} and \ref{thm: locally trivial})
    Let $(A,\tau)$ be an infinite dimensional, simple, unital, monotracial $C^*$-algebra that has strict comparison with respect to $\tau$, and let $K$ be a compact Hausdorff space. Let $B$ be a locally trivial bundle over $K$ whose fibers are isomorphic to $A$, and let $q_{x}\colon B\to A$ be the corresponding fiber quotient maps. Then $(B,\{\tau\circ q_{x}\}_{x\in K})$ is uniformly selfless. In particular, the trivial bundle $(C(K)\otimes A,\{\delta_{x}\otimes \tau\}_{x\in K})$ is uniformly selfless.
\end{thm}

Our result bounding the stable rank obtained in item (\ref{item: tsr 2}) is of interest in light of the conjecture that the stable rank of $C_{0}(X)\otimes A$ should be at most $\lfloor{\dim(X)/2\rfloor}+\mathrm{sr}(A)$ (see \cite[p. 980]{NagisaOsakaPhillips2001}). By the above, when $A$ is infinite dimensional, simple, monotracial, and has strict comparison, we get an upper bound of $2$ on the stable rank, verifying the conjecture when $\dim(X)\geq 2$.  
In \cite{NagisaOsakaPhillips2001}, it is shown that if $A$ has stable rank $1$ and real rank zero, then the stable rank of $C([0,1])\otimes A$ is $1$, and that the stable rank of $C([0,1]^{2})\otimes A$ is at least $2$. 
There are few exact computations in the literature of stable rank, especially in the case of bundles (\cite[Theorem 1.3]{AntoineBosaPereraPetzka2014} shows that $\mathrm{sr}(C([0,1])\otimes A)=1$ if $A$ has real rank one). We get from our work examples of cases where $C(X)\otimes A$ has stable rank exactly $2$. This also shows that the upper bound of $2$ in item (\ref{item: tsr 2}) is optimal. 
 
\begin{cor}
Let $(A,\tau)$ be an infinite dimensional, simple, unital, monotracial $C^*$-algebra with strict comparison (e.g., $A=C^{*}_{\lambda}(\bF_{r})$ for $r\geq 2$). Then the stable rank of $C([0,1]^{n})\otimes A$ is exactly $2$ for $n>1$.  
\end{cor}

In \cite[Theorem 4.6]{HirshbergRordamWinter2007}, the authors prove that $C(X)$-algebras with $\mathcal{Z}$-stable fibers are again $\mathcal{Z}$-stable, assuming $X$ is finite dimensional. Since $\mathcal{Z}$-stable algebras are pure \cite{RordamCuntz}, these results produce a large class of examples of non-simple pure algebras. We prove the analogous results in our setting and obtain an even larger class of pure $C^*$-algebras:

\begin{thm}\label{thm: fd base intro}(See Theorem \ref{thm: finite dim})
 Let $K$ be a finite dimensional (in the sense of covering dimension), compact, Hausdorff space, and let $A$ be a continuous $C^{*}$-bundle over $K$ with fiber quotient maps $q_{x}\colon A\to A_{x}$ for $x\in K$. If each $A_{x}$ is unital, infinite dimensional, monotracial, and has strict comparison with respect to the unique trace $\tau_{x}$, then $(A,\{\tau_{x}\circ q_{x}\}_{x\in K})$ is uniformly selfless. Further, these $C^*$-algebras are pure.
\end{thm}
We remark that while pureness and $\mathcal{Z}$-stability are now known to be equivalent in the simple nuclear setting by the recent resolution of the Toms-Winter conjecture \cite{EvingtonEtAl2026}\footnote{OpenAI claims a solution beyond the simple setting too; however, this is yet to be verified \cite{OpenAI2026CuntzComparison}.}, beyond the nuclear setting, pureness is much weaker than $\mathcal{Z}$-stability. Indeed, $C_\lambda^*(\mathbb{F}_2)$ is pure but not $\mathcal{Z}$-stable, as the latter would imply $L(\mathbb{F}_2)$ is McDuff. So our result works with a much weaker hypothesis on the fibers in terms of regularity. Of course, the results in \cite{HirshbergRordamWinter2007} do not demand simplicity, monotraciality, or continuity; thus, our results do not completely generalize theirs.

Finally, we generalize the main theorem of \cite{GaoKunnawalkamElayavalliPatchellTeryoshin2026}. It was speculated in their paper that pureness or strict comparison should hold for some classes of non-simple amalgamated free products, and we confirm that this is true:
\begin{thm}\label{intro: AFP}(See Theorem \ref{thm: AFP are selfless with avitzour})
     Let $D\subseteq B\subseteq A_1,A_2$ be unital $C^*$-algebras with $D$ central in both $A_1$ and $A_2$, and let $E_i\colon A_i\to B$ and $E_B\colon B\to D$ be tracial conditional expectations. Suppose these satisfy the Avitzour condition; i.e., there are unitaries $u\in A_1$ and $v_1,v_2\in A_2$ such 
    \[E_1(u)=E_2(v_1)=E_2(v_2)=E_2(v_1^*v_2)=0.\]
    Also suppose that $u^*Bu$ and $B$ are orthogonal with respect to $E_B\circ E_1$.
    Then the inclusion \[C^*(u,v_1,v_2)\subseteq (A_1\ast_B A_2,\{\chi\circ E_B\circ \tilde{E}\}_{\chi \in \operatorname{Spec}(D)})\] is selfless, where $\tilde{E}:A_1\ast_B A_2\to B$ is the extension to the amalgamated free product of $E_i$. 

    In particular, if $A_1\ast_B A_2$ is a continuous $C^*$-bundle over $D$ (e.g., when $D=B$ and $A_1$ and $A_2$ are both continuous $C^*$-bundles over $D$ and one of them is exact), then it is pure.
\end{thm}

In order to prove Theorems \ref{intro:central-ext} and \ref{intro: AFP}, we developed analogs of the Toeplitz algebra technology introduced in the groundbreaking work of Ozawa \cite{ozawa2025proximalityselflessnessgroupcalgebras}. These techniques can also be used effectively in the study of strong convergence broadly (see \cite{gao2026newsourcepurelyfinite, gao2026toeplitz}, with some applications that preceded Ozawa's work (see \cite{Male, MageeThomas2023}). Similar Toeplitz techniques were introduced in the work of Gao-Junge-Kunnawalkam Elayavalli-Patchell-Robert \cite{gao2026selflessccorrespondencesoperatorvalued}. 
By adapting these techniques to our setting, we obtain the following theorem.
\begin{thm}\label{intro:PHP}(See Theorem \ref{thm: PHP multiple traces})
    Let $A$ be a unital $C^*$-algebra with a center-valued trace $E:A\to Z(A)$. Let $B\supset A$ be a unital $C^*$-algebra and suppose that there is an isometry $T\in B_\mathcal{U}$ with $T^*aT=E(a)$ and $T+T^*\in A_\mathcal{U}$ for each $a\in A$ . Also suppose $E$ extends to an expectation $\tilde{E}:B\to Z(A)$ with $\tilde{E}^\mathcal{U}(aTT^*a^*)=0$. If $K:=\{\chi\circ E\}_{\chi\in \operatorname{Spec}(Z(A))}$, then $(A,K)$ is selfless.
\end{thm}
The theorem above proves that our notion of selflessness is equivalent to the notion of relative selflessness introduced in \cite{gao2026selflessccorrespondencesoperatorvalued}. To be more precise, $(A,K)$ is selfless in our sense if and only if the center-valued trace of $A$ is selfless in the sense of Gao-Junge-Kunnawalkam Elayavalli-Patchell-Robert (see Remark \ref{rem: GJKERP}). In \cite{gao2026selflessccorrespondencesoperatorvalued}, it is shown that if $\bE\colon A\to C(K)$ is a conditional expectation and $(A,\bE)$ is selfless, then $A$ has uniform Dixmier averaging with respect to $\bE$. This could make it seem like (\ref{item:UDA intro}) is a consequence of \cite{gao2026selflessccorrespondencesoperatorvalued}. However, this ends up not being the order in which things are proved. In fact, in order to prove that $(A,K)$ being selfless provides an embedding of $C(K)$ into $Z(A)$, we must first obtain a version of Dixmier averaging (see the proof of Theorem \ref{cor: bundle cor}).

We list some other examples proven throughout the course of the paper, demonstrating the utility of our methods.
\begin{thm}\label{Intro: minor examples}
    \begin{enumerate}[(i)]
        \item \label{intro:Z-stable} Let $A$ be a unital $C^*$-algebra, $E\colon A\to Z(A)$ a center-valued trace with uniform Dixmier averaging, and also suppose $A$ is $\mathcal{Z}$-stable and 1-subexponential (a strictly weaker condition than exactness). Then $A$ is selfless with respect to $\{\chi\circ E: \chi \in \operatorname{Spec}(Z(A))\}$. (See Theorem \ref{Z-stable})
        \item\label{intro: free product} Let $(A, K_A)$ be a unital $C^*$-algebra with a distinguished faithful, weak$^*$-compact family of traces.  If $(A, K_A)$ is selfless and $B$ is a unital $C^*$-algebra with a center-valued trace $E_B:B\to Z(B)$, then $(A,K_A)\ast (B,K_B)$ is selfless where $K_B:=\{\chi\circ E_B\}_{\chi\in \operatorname{Spec}(B)}$. (See Theorem \ref{free product of selfless and arbritary thing})
        \item \label{intro: free product unif} Suppose $(A_{1},K_{1}),(A_{2},K_{2})$ are unital $C^{*}$-algebras with distinguished faithful, weak$^{*}$-compact families of traces. If $(A_{1},K_{1})$ is uniformly selfless, then so is $(A_{1},K_{1})*(A_{2},K_{2})$. (See Proposition \ref{prop: unif seflessness closed under free prod})
        \item\label{intro: designer} Let $(\varepsilon_{j})_{j=1}^{\infty}$ be a sequence of positive real numbers tending to $0$. For $j\in \bN$, let $\Omega_{j}=\{z\in S^{1}:|z-1|\leq\varepsilon_{j}\}$, and let 
    \[B_{0}=C^{*}_{\lambda}(\bF_{\infty})*_{\textnormal{full}} \bigast_{\textnormal{full},j\in \bN}C(\Omega_{j}),\]
    We can rig up some quotients of these to be uniformly selfless (See Section \ref{sec: flexible construction} for details).
    \end{enumerate}
\end{thm}

We remark that (\ref{intro:Z-stable}) and (\ref{intro: free product}) require Toeplitz techniques, specifically Theorem \ref{intro:PHP}. However, for  (\ref{intro: free product unif}) and (\ref{intro: designer}), we have a better ability to control estimates, so we do not require Toeplitz techniques. Observe that, in order to apply these Toeplitz techniques, one needs to know \emph{in advance} that the tracial state space of $A$ is a Bauer simplex and also to be granted access to a center-valued trace $\bE\colon A\to C(K)$ beforehand. Comparing (\ref{intro: free product}) and (\ref{intro: free product unif}), we see that the former requires us to assume a pre-existing center-valued trace, whereas the latter works without this assumption. We also note that (\ref{intro: designer}) allows for a very flexible class of constructions. This item gives us examples of uniformly selfless algebras that are not continuous bundles over their trace spaces. For these examples, the easiest way we know to show that the tracial state space of $A$ is Bauer is to find a faithful, weak$^{*}$-compact $K$ such that $(A,K)$ is uniformly selfless. It is also the easiest way we know to show that $A$ has a center-valued trace. Furthermore, we prove that the examples in Theorem \ref{intro: AFP} are not $C^{*}$-bundles over $K$. Since the strong topology is not compact, the limiting tracial data along a sequence of traces in $K$ may not match the limiting norm data. This makes it less clear whether one could even apply Toeplitz techniques in this setting, since one requires a state with a faithful GNS representation to apply the Gauge invariant uniqueness theorem (whereas the limiting data alluded to above will produce a nonfaithful trace on a $C^{*}$-algebra, hence one whose GNS representation is not faithful).

\subsection*{Acknowledgments}
FF acknowledges support from the Simons Foundation Dissertation Fellowship SFI-MPS-SDF-00015100 and from the NSF CAREER award DMS-2144739. AM acknowledges support from the Jane Street Graduate Research Fellowship. BH acknowledges support from NSF CAREER award DMS-2144739.  CS acknowledges support from NSF grant DMS-2400178. 

The authors had extensive discussions at the Institut Henri Poincar\' e (UAR 839 CNRS-Sorbonne Universit\'e) during fundamental parts of this collaboration. They thank the IHP for their hospitality and for providing an environment that fosters collaboration. The authors would also like to thank David Jekel, Max Ryder, and Stuart White for informing of of the results they obtained in \cite{JRW}.

BH would like to thank David Jekel and Jamie Gabe for insightful conversations related to this work.

AM would like to thank Mike Brannan and Jesse Peterson for supervision. AM would also like to thank Stefan Frunza for discussions about tracially complete $C^*$-algebras that was instrumental in developing the notion of a uniform free product. He would also like to thank David Gao for insightful conversations about relative selflessness that led to the development of the cocycle twist in our central extension theorem. He would also like to thank Cory Peters for insightful discussions about obstructions to strict comparison. Parts of this work were developed during visits to University of Ottawa, University of Berkeley, the Institut Henri Poincar\'e in Paris and the Lodha Mathematical Sciences Institute in Mumbai. AM thanks these institutes for hospitality and cultivating an environment that helped with the development of the ideas of this paper.

\subsection*{AI disclosure statement}
BH and CS declare no use of generative AI or LLM's. FF and AM used GPT Astra 6.0 to help them navigate the literature and summarize pre-existing results. None of these tools were used to conceive any of the mathematical content present in this manuscript. Every word in this manuscript was written by its authors.

\tableofcontents

\section{Preliminaries}

\subsection{Terminology and notation}
For $r\in \bN$, we set $[r]=\{1,\cdots,r\}$. For a set $\Omega$, a function $j\colon [r]\to \Omega$ is \emph{alternating} if $j(i)\ne j(i+1)$ for all $i\in [r-1]$. We use $\bC^{*}\ip{T_{1},\cdots,T_{r}}$ for the $*$-algebra of noncommutative $*$-polynomials in abstract variables $\{T_{1},\cdots,T_{r}\}$, which one may think of as the free unital $*$-algebra on the set $[r]$. Given a unital $*$-algebra $A$, a tuple $a=(a_{1},\cdots,a_{r})\in A^{r}$, and $P\in \bC^{*}\ip{T_{1},\cdots,T_{r}}$, we use $P(a)$ for the image of $P$ under the unique unital $*$-homomorphism $\bC^{*}\ip{T_{1},\cdots,T_{r}}\to A$ which sends $T_{i}$ to $a_{i}$ for $i \in [r]$. 
For every $P\in \bC^{*}\ip{T_{1},\cdots,T_{r}}$ and $R\in [0,+\infty)$, we may find $L\geq 0$ so that if $A$ is any unital $C^{*}$-algebra and $a,b\in (R\Ball(A))^{r}$, then 
\[\|P(a)-P(b)\|\leq L\|a-b\|,\]
(e.g., by the triangle inequality, this reduces to the case of monomials, where it is proved by induction on degree). We call $\|P\|_{R,Lip,\infty}$ the minimal such $L$. More generally, if $J$ is any set, we use $\bC^{*}\ip{(T_{j})_{j\in J}}$ for the $*$-algebra of noncommutative $*$-polynomials in variables indexed by $J$ (which may be thought of as the free unital $*$-algebra on the set $J$). 

We will frequently reference $C^{*}$-probability spaces. Our convention is that a \emph{$C^{*}$-probability space} is, by definition, a pair $(A,\varphi)$ where $A$ is a $C^{*}$-algebra and $\varphi$ is a state on $A$ with a faithful GNS representation. A \emph{tracial $C^{*}$-probability space} is a $C^{*}$-probability space $(A,\tau)$ with $\tau$ a tracial state (and thus $\tau$ is faithful). For a group $G$, we use $C^{*}_{\lambda}(G)$ for its reduced $C^{*}$-algebra, and $\tau_{G}\in \cT(C^{*}_{\lambda}(G))$ is given by $\tau_{G}(x)=\ip{x \delta_{e},\delta_{e}}$. Define $d\mu_{sc}=\frac{1}{2\pi}\sqrt{4-t^{2}}1_{[-2,2]}(t)\,dt$; then we define $(\mathcal{C},\tau_\mathcal{C}):= (C[-2,2], d\mu_{sc})$. We will denote the identity function in this algebra by $s$ and call it a \emph{semicircular}.

We use $\bK$ for the compact operators on $\ell^{2}(\bN)$, and $\Tr\colon \bK\to [0,+\infty)$ for the unique semifinite trace on $\bK$ which takes the value $1$ on every minimal nonzero projection. We define $\tr\colon \bM_{n}(\bC)\to\bC$ by $\tr=\frac{1}{n}\Tr$. 
Let $A$ be a $C^{*}$-algebra, and $\tau$ a lower semicontinuous $2$-quasitrace on $A$. Being a quasitrace on $A$, it is a positive, linear functional on (the positive part of) each abelian $C^{*}$-subalgebra. Hence if $a\in (\bK\otimes A)_{+}$, then there is a unique Borel measure $\mu_{a,\Tr\otimes\tau}$ on $\Spec(a)$ so that 
\[(\Tr\otimes \tau) (f(a))=\int f\,d\mu_{a,\Tr\otimes \tau} \textnormal{ for all $f\in C_{0}(\Spec(a))$.}\]

Given a collection $(A_{i})_{i\in I}$ of $C^{*}$-algebras, we let $\prod_{i\in I} A_{i}$ be their product in the category of $C^{*}$-algebras (i.e., the $\ell^{\infty}$ direct sum). 
Given a cofinal ultrafilter $\mathcal{U}$ on a directed set $\Xi$, and given $C^{*}$-algebras $(A_{k})_{k\in \Xi}$ we let 
\[\prod_{k\to\mathcal{U}}A_{k}:=\frac{\prod_{k}A_{k}}{\{(a_{k})_{k}\in \prod_{k}A_{k}:\lim_{k\to\mathcal{U}}\|a_{k}\|=0\}}\]
be the $C^{*}$-algebraic ultraproduct.
Given $(a_{k})_{k}\in \prod_{k}A_{k},$ we let $(a_{k})_{k\to\mathcal{U}}$ be its image inside $\prod_{k\to\mathcal{U}}A_{k}$.
If $A$ is a $C^{*}$-algebra with $A_{k}=A$ for all $k$, then we use $A_\mathcal{U}$. 

Let $K$ be a set of traces on $A$, then we will define the tracial ultrapower of $A$ as
\[(A,K)^\mathcal{U}:= A_\mathcal{U}/\Big\{ (a_k) \in \prod_k : \lim_{k\to \mathcal{U}} \tau_k (a_k^*a_k)=0\,\,\forall (\tau_k)\in K^\Xi\Big\}.\]
We can define the uniform $2$-norm 
\[\norm{a}_{2,K} := \lim_{k\to \mathcal{U}} \sup_{\tau \in K}  \tau(a_k^*a_k)\]
on $(A,K)^\mathcal{U}$. The closure of $A$ in $(A,K)^\mathcal{U}$ in this norm called he \emph{uniform tracial completion} of $A$ with respect to $K$.  We will use several times that trace preserving maps between $\norm{-}_{2,K}$ dense $*$-subalgebras of uniformly tracially complete $C^*$-algebras are automatically continuous \cite[Corollary 3.29(iii)]{TraciallyComplete}.

We will frequently have to reference the set theory product of various objects with respect to arbitrary index sets. While the set theoretic product of $C^{*}$-algebras is not the same as the product in the category of $C^{*}$-algebras, it should be clear from context which one we mean.

\subsection{Free probability}
We recall some important concepts from Voiculescu's free probability theory.

Recall that a \emph{pointed Hilbert space} is a pair $(\cH,\xi)$ where $\cH$ is a Hilbert space and $\xi\in \cH$ satisfies $\|\xi\|=1$. We set $\cH^{o}=\cH\ominus \bC \xi$. Given two pointed Hilbert spaces, $(\cH_{j},\xi_{j})_{j=1,2}$, their \emph{free product} $(\cH_{1},\xi_{1})*(\cH_{2},\xi_{2})$ is the pointed Hilbert space $(\cH,\xi)$ where
\[\cH=\bC\xi\oplus \bigoplus_{n\geq 1}\bigoplus_{\substack{j\colon [n]\to \{1,2\},\\ j \text{ is alternating}}}\bigotimes_{i=1}^{n}\cH_{j(i)}^{o}.\]
By \cite{AvitzourFree, voiculescu1985symmetries}, we have  isometric $*$-homomorphisms $\upsilon_{j}\colon B(\cH_{j})\to B(\cH)$ for $j=1,2$ defined densely by
\[\upsilon_{1}(T)\xi=\ip{T\xi_{1},\xi_{1}}\xi+(T\xi_{1}-\ip{T\xi_{1},\xi_{1}}\xi_{1}),\]
and given $j\colon [n]\to \{1,2\}$ alternating and $\zeta_{i}\in \cH_{j(i)}^{o}$ for $i=1,\cdots,n$
\[\upsilon_{1}(T)(\zeta_{1}\otimes \cdots \otimes \zeta_{n})=\begin{cases}
\ip{T\zeta_{1},\xi_{1}}\zeta_{2}\otimes \cdots \otimes \zeta_{n}+(T\zeta_{1}-\ip{T\zeta_{1},\xi_{1}}\xi_{1})\otimes \zeta_{2}\otimes \cdots \otimes \zeta_{n}),& \text{ if $j(1)=1$}\\
 \ip{T\xi_{1},\xi_{1}}(\zeta_{1}\otimes \cdots \otimes \zeta_{n}))+(T\xi_{1}-\ip{T\xi_{1},\xi_{1}}\xi_{1})\otimes \zeta_{1}\otimes \cdots \otimes \zeta_{n}),&\text{ if $j(1)=2$},
\end{cases}\]
with analogous formulae for $\upsilon_{2}$. 

Suppose $(A_{j},\varphi_{j}),j=1,2$ are unital $C^{*}$-probability spaces.  In this case, we set $(\cH,\Omega)=(L^{2}(A,\varphi_{1}),1_{\varphi_{1}})*(L^{2}(A_{2},\varphi_{2}),1_{\varphi_{2}})$.
Their reduced free product is, by definition, $C^{*}(\upsilon_{1}(\pi_{\varphi_{1}}(A_{1}))\cup \upsilon_{2}(\pi_{\varphi_{2}}(A_{2})))$, which is a $C^*$-probability space with the state $\phi_1 \ast \phi_2$ given by the vector state associated to $1_{\varphi_1} \ast 1_{\varphi_2}$.

Free independence can also be defined via alternating centered moments.  If $A$ is an algebra and $S_{1},\cdots,S_{r}\subseteq A$ an \emph{alternating word} in $(S_{1},\cdots,S_{n})$ is, by definition,  a product of form $a_{1}\cdots a_{r}$ where $a_{i}\in S_{j(i)}$ and $j\colon [r]\to [n]$ is alternating. Note that, in general, an element may not have a unique representation as an alternating word. If $(A_{j},\varphi_{j})$, $j\in [r]$, are unital $C^{*}$-probability spaces, we may alternatively characterize their free product $(A_{1},\varphi_{1})*\cdots*(A_{r},\varphi_{r})$ as the unique $C^{*}$-probability space $(A,\varphi)$ which is generated by unital copies of $A_{1},\cdots,A_{r}$ and which has the property that if $a$ is an alternating word in $(A_{1}\cap \ker(\varphi_{1}),\cdots,A_{r}\cap \ker(\varphi_{r}))$, then $\varphi(a)=0$.

\subsection{Toeplitz algebra}
We recall the definition of the Toeplitz-Pimsner algebra corresponding to a ucp map, as introduced in \cite{PimsnerToep}.
\begin{defn}
    Let $\phi\colon A\to A$ be a cp map. Then we define the Toeplitz-Pimsner algebra as the universal $C^*$-algebra:
    \[\mathcal{T}(\phi):= C^*\langle A,T: T^*aT=\phi(a)\rangle\]
\end{defn}
Note that when $\phi$ is unital, this is a special case of the Toeplitz-Pimsner algebra of a correspondence (see \cite[Example: 4.6.11]{BrownOzawa2008}). The following remarkable theorem will be used several times:
\begin{thm}[{Gauge invariant uniqueness theorem, see \cite[Theorem 3.4]{PimsnerToep}, \cite[Theorem 4.6.18]{BrownOzawa2008}, \cite{FMR}, or \cite[Section 2]{ShlyToep})}]\label{thm: gauge}
    Let $A$ and $B$ be a unital $C^*$-algebras, let $\phi:A\to A$ be a ucp map, let $\pi:A\to B$ be a unital, faithful $*$-homomorphism, and suppose there is an isometry $T \in B$ with $T^*\pi(a)T= \pi(\phi(a))$ and 
    \[\pi(A)\cap \overline{\Span}(\{\pi(a)T\pi(b)T^*\pi(c): a,b,c\in A\}) = 0.\]
    Also suppose that there is an action of $\mathbb{T}$ on $B$ so that $\lambda\in \mathbb{T}$ acts by $T\mapsto \lambda T$. Then there is a unital, faithful $*$-homomorphism $\tilde{\pi}: \mathcal{T}(\phi)\to B$ that extends $\pi$ and sends the generating isometry to $T$.
\end{thm}
See \cite[Theorem 4.6.18]{BrownOzawa2008} for a proof.

Next, we recall the notion of a group having a Pisier-Haagerup-Powers (PHP) decomposition.
\begin{defn}[Ozawa {\cite{ozawa2025proximalityselflessnessgroupcalgebras}}]\label{defn:php}
We say that a group $G$ has \emph{property PHP} if 
for every finite subset $F\subset G$ and $\varepsilon>0$, 
there is $N\in\mathbb{N}$ such that for every $n\geq N$, 
there are 
$t_i\in G$ and $C_i\subset D_i\subset G$ for 
$1\le i \le n$ satisfying that 
the members of 
\[
\{aC_i : a\in F,\, i=1,\ldots,n\}\cup\{ bt_j^{-1}(G\setminus D_j) : b\in F,\, j=1,\ldots,n\}
\] 
are mutually disjoint and that 
\[
\sup_{x\in G} |\{ i : x\in D_i \} \cup \{ j : x \in t_j^{-1} (G\setminus C_j)\}| \le \varepsilon n^{1/2}.
\]
\end{defn}

\subsection{Continuous $C^*$-bundles}
Let $K$ be a compact Hausdorf space and $A$ a $C^*$-algebra. We say $A$ is a $C(K)$ algebra if there is an unital embedding of $C(K)$ into the center $Z(A)$. For $x\in K$, we define the ideal $I_x\subset A$ as 
\[I_x:= \overline{\operatorname{Span}}\{ fa: f\in C(K),\, f(x)=0,\, a\in A\}.\] We will define the fiber $A_x$ for $x\in K$ as $A/I_x$. Let $q_x: A\to A_x$ be the quotient map.

\begin{defn}
    We say $A$ is a continuous bundle over $C(K)$ if for each $a\in A$ we have
    \[x\mapsto \norm{q_x(a)}_{A_x}\]
    is continuous.
\end{defn}

This is a well-studied object, (see e.g \cite[Section 10]{DixmierC*} or \cite{KW95}). We will give the definition in a special case that will hold in many of our situation.

\begin{defn}\label{defn: continuous tracial C*-bundle}
A \emph{continuous tracial $C^{*}$-bundle} is a triple $(A,\bE,K)$ where $A$ is a unital $C^{*}$-algebra, $C(K)$ is unitally embedded in $Z(A)$, and $\bE\colon A\to C(K)$ is a faithful, tracial conditional expectation so that for every $a\in A$ the map 
\[x\mapsto \|\pi_{\delta_{x}\circ \mathbb{E}}(a)\|\]
is continuous.
\end{defn}

If $K$ is specified in advance we will often call $A$ a ``continuous tracial $C^{*}$-bundle over $K$'' and say, e.g., ``let $(A,\bE)$ be a continuous tracial $C^{*}$-bundle over $K$''.

\section{Uniform Selflessness}

\begin{defn}\label{defn:main defn}
Let $A$ be a unital $C^{*}$-algebra and $K$ a weak$^{*}$-compact, faithful set of traces on $A$. For each $\tau\in K$, we use $v$ for the generator of $C^{*}_{\lambda}(\bZ)$ inside $(\pi_{\tau}(A),\tau)*(C^{*}_{\lambda}(\bZ),\tau_{\bZ})$.
We say that $A$ is \emph{uniformly selfless with respect to $K$} (or that $(A,K)$ is \emph{uniformly selfless}) if there is a net $(u_{k})_{k\in \Xi}$ in $\cU(A)$ such that for every $b\in A^{\ell}$ and every noncommutative $*$-polynomial $P$ in $(\ell+1)$-variables, we have
\[\lim_{k}\sup_{\tau\in K}|\tau(P(b,u_{k}))-(\tau*\tau_{C^{*}_{\lambda}(\bZ)})(P(\pi_{\tau}(b),v))|=0,\]
\[\lim_{k}\sup_{\tau\in K}\big|\|P(\pi_{\tau}(b),\pi_{\tau}(u_{k}))\|-\|P(\pi_{\tau}(b),v)\|_{\pi_{\tau}(A)*C^{*}_{\lambda}(\bZ)}\big|=0.\]
If $B\subseteq A$ is a unital $C^{*}$-subalgebra, then we say that the inclusion $B\subseteq A$ is \emph{uniformly selfless with respect to $K$} if we may choose $(u_{k})_{k\in \Xi}$ as above with $u_{k}\in \cU(B)$. 
\end{defn}

It is an exercise to give the following local reformulation.

\begin{prop}\label{prop: finitary and small numbers refomrulation_2}
Let $A$ be a unital $C^{*}$-algebra and $K$ a weak$^{*}$-compact, faithful family of traces on $A$. Then the following are equivalent:
\begin{enumerate}[(i)]
\item $(A,K)$ is uniformly selfless,
\item  for every $b_{1},\cdots,b_{k}\in A$, every finite $F\subseteq \bC^{*}\ip{T_{1},\cdots,T_{k+1}}$, and every $\varepsilon>0$, there is $u\in \cU(A)$ so that:
\[\sup_{P\in F,\tau\in K}|\tau(P(b_{1},\cdots,b_{k},u))-(\tau*\tau_{C^{*}_{\lambda}(\bZ)})(P(\pi_{\tau}(b_{1}),\cdots,\pi_{\tau}(b_{k}),v))|<\varepsilon,\]
\[\sup_{P\in F,\tau\in K}|\|P(\pi_{\tau}(b_{1}),\cdots,\pi_{\tau}(b_{k}),\pi_{\tau}(u))\|-\|P(\pi_{\tau}(b_{1}),\cdots,\pi_{\tau}(b_{k}),v))\||<\varepsilon,\]
where $v$ is the generator of $C^{*}_{\lambda}(\bZ)$ inside $(\pi_{\tau}(A),\tau)*(C^{*}_{\lambda}(\bZ),\tau_{\bZ})$. 
\end{enumerate}
\end{prop}

It is not hard to show that uniform selflessness with respect to a family of traces passes to inductive limits and implies the existence of ``enough'' separable subalgebras that are uniformly selfless.  This shows that uniform selflessness is a separably inheritable property in the sense of Blackadar \cite[Section II.8.5]{Blackadar:Encyclopedia}.

\begin{prop}\label{prop: separable descent}
Let $A$ be a unital $C^{*}$-algebra and $K\subseteq \cT(A)$ be weak$^{*}$-compact and faithful. 
\begin{enumerate}[(i)]
\item If $(A,K)$ is uniformly selfless and $B_{0}\subseteq A$ is a separable $C^{*}$-subalgebra, then there is a unital, separable $C^{*}$-subalgebra $B\subseteq A$ with $B\supseteq B_{0}$ and such that $(B,K)$ is uniformly selfless. \label{item: separable descent selfless}
\item Suppose that $\Xi$ is a directed set and that $(B_{k})_{k\in \Xi}$ is an inductive family of unital $C^{*}$-subalgebras of $A$ such that $A=\overline{\bigcup_{k}B_{k}}$. If $(B_{k},K)$ is uniformly selfless for all $k$, then $(A, K)$ is uniformly selfless. \label{item: inductive limits} 
\end{enumerate}
\end{prop}

\begin{proof}

(\ref{item: inductive limits}):
Fix $a_{1},\cdots,a_{\ell}\in A$, $\varepsilon\in (0,1)$, and a finite $F\subseteq \bC^{*}\ip{T_{1},\cdots,T_{\ell+1}}$. Set $R=1+\max_{j}\|a_{j}\|$, and set $L=\max_{P\in F}\|P\|_{R,Lip,\infty}$. 
We may then choose a $k\in \Xi$ and $b_{1},\cdots,b_{\ell}\in B_{k}$ with $\|a_{i}-b_{i}\|<\frac{\varepsilon}{L+1}$ for all $i \in [\ell]$. 
Since $B_{k}$ is selfless, we may find $u\in \cU(B_{k})$ so that 
\[\sup_{\tau\in K,P\in F}|\tau(P(b_{1},\cdots,b_{\ell},u))-(\tau*\tau_{C^{*}_{\lambda}(\bZ)})(P(\pi_{\tau}(b_{1}),\cdots,\pi_{\tau}(b_{\ell}),v))|<\varepsilon,\]
\[\sup_{\tau\in K,P\in F}|\|P(\pi_{\tau}(b_{1}),\cdots,\pi_{\tau}(b_{\ell}),\pi_{\tau}(u))\|-\|P(\pi_{\tau}(b_{1}),\cdots,\pi_{\tau}(b_{\ell}),v)\||<\varepsilon,\]
where $v$ is the generator of $C^{*}_{\lambda}(\bZ)$ inside $(\pi_{\tau}(A),\tau)*(C^{*}_{\lambda}(\bZ),\tau_{\bZ})$.  
Then, by the choice of $k$, $b_{1},\cdots,b_{\ell}$ we have
\[\sup_{\tau\in K,P\in F}|\tau(P(a_{1},\cdots,a_{\ell},u))-(\tau*\tau_{C^{*}_{\lambda}(\bZ)})(P(\pi_{\tau}(a_{1}),\cdots,\pi_{\tau}(a_{\ell}),v))|<3\varepsilon,\]
\[\sup_{\tau\in K,P\in F}|\|P(a_{1},\cdots,a_{\ell},u))\|-\|P(\pi_{\tau}(a_{1}),\cdots,\pi_{\tau}(a_{\ell}),v)\||<3\varepsilon.\]
We conclude by applying Proposition \ref{prop: finitary and small numbers refomrulation_2}.

(\ref{item: separable descent selfless}): 
Throughout, we use $v$ for the generator of $C^{*}_{\lambda}(\bZ)$ inside $(\pi_{\tau}(A),\tau)*(C^{*}_{\lambda}(\bZ),\tau_{\bZ})$. 
By separability of $B_{0}$, we may choose a sequence $(u_{k,0})_{k=1}^{\infty}\in \cU(A)^{\bN}$ so that for all $b_{1},\cdots,b_{\ell}\in B_{0}$ and every noncommutative $*$-polynomial $P$ in $\ell+1$ variables we have:\[\lim_{k}\sup_{\tau\in K}|\tau(P(b_{1},\cdots,b_{\ell},u_{k,0}))-(\tau*\tau_{C^{*}_{\lambda}(\bZ)})(P(b_{1},\cdots,b_{\ell},v))=0,\]
\[\lim_{k}\sup_{\tau\in K}|\|P(\pi_{\tau}(b_{1}),\cdots,\pi_{\tau}(b_{\ell}),\pi_{\tau}(u_{k,0}))\|-\|P(b_{1},\cdots,b_{\ell},v)\||=0.\]
Suppose we have constructed  $C^{*}$-subalgebras  $B_{0}\subseteq B_{1}\subseteq \cdots \subseteq B_{m-1}$ and $(u_{k,j})_{k=1}^{\infty}\in \cU(B_{j+1})^{\bN}$ for $j=0,\cdots,m-2$ satisfying that 
that for all $b_{1},\cdots,b_{\ell}\in B_{j}$ and every noncommutative $*$-polynomial $P$ in $\ell+1$ variables we have
\[\lim_{k}\sup_{\tau\in K}|\tau(P(b_{1},\cdots,b_{\ell},u_{k,j}))-(\tau*\tau_{C^{*}_{\lambda}(\bZ)})(P(b_{1},\cdots,b_{\ell},v))=0,\]
\[\lim_{k}\sup_{\tau\in K}|\|P(\pi_{\tau}(b_{1}),\cdots,\pi_{\tau}(b_{\ell}),\pi_{\tau}(u_{k,j}))\|-\|P(b_{1},\cdots,b_{\ell},v)\||=0.\]
We may then choose $(u_{k,m-1})_{k=1}^{\infty}\in \cU(A)^{\bN}$ satisfying 
that for all $b_{1},\cdots,b_{\ell}\in B_{m-1}$ and every noncommutative $*$-polynomial $P$ in $\ell+1$ variables we have
\[\lim_{k}\sup_{\tau\in K}|\tau(P(b_{1},\cdots,b_{\ell},u_{k,m-1}))-(\tau*\tau_{C^{*}_{\lambda}(\bZ)})(P(b_{1},\cdots,b_{\ell},v))=0,\]
\[\lim_{k}\sup_{\tau\in K}|\|P(\pi_{\tau}(b_{1}),\cdots,\pi_{\tau}(b_{\ell}),\pi_{\tau}(u_{k,m-1}))\|-\|P(b_{1},\cdots,b_{\ell},v)\||=0.\]
Set $B_{m}=C^{*}(B_{m-1},\{u_{k,m-1}\}_{k=1}^{\infty})$, so that $B_{m}$ is separable.
This allows us to recursively define $(B_{j})_{j=0}^{\infty}$ and $(u_{k,j})_{k=1}^{\infty}$ for $j\in \bN\cup\{0\}$. We then set $B=\overline{\bigcup_{j=1}^{\infty}B_{j}}$. 
Running the argument in (\ref{item: inductive limits}) with $(u_{k})_{k\in \Xi}$ replaced  with $(u_{k,j})_{k,j}$  allows us to show that $(B,K)$ is selfless. 
\end{proof}

\subsection{Alternate formulations and some basic permanence properties}

It will helpful to introduce the following terminology.

\begin{defn}
Let $A$ be a unital $C^{*}$-algebra and $K\subseteq \cT(A)$ weak$^{*}$-compact and faithful. Given a bounded net $(a_{k})_{k}$ in $A^{J}$ for some index set $J$, let $\widetilde{a}_{k,\tau}$ be the copy of $\pi_{\tau}(a_{k})$ in the second factor of $(\pi_{\tau}(A),\tau)*(C^{*}(\pi_{\tau}(a_{k})),\tau)$ for all $\tau\in K$. 
we say  $(a_{k})_{k}$ is
\begin{itemize}
    \item \emph{weakly asymptotically free of $A$ uniformly on $K$} if for all $b\in A^{\ell}$ and  $P\in \bC^{*}\ip{(T_{i})_{i=1}^{\ell},(T_{j})_{j\in J}}$,
    \[\lim_{k}\sup_{\tau\in K}|\tau(P(b,a_{k}))-(\tau*\tau)(P(b,\widetilde{a}_{k,\tau}))|=0,\]
    \item \emph{strongly asymptotically free of $A$ uniformly on $K$} if it is weakly asymptotically free of $A$ uniformly on $K$ and for all $b\in A^{\ell}$ and $P\in \bC^{*}\ip{(T_{i})_{i=1}^{\ell},(T_{j})_{j\in J}}$,
    \[\lim_{k}\sup_{\tau\in K}\big|\|P(\pi_{\tau}(b),\pi_{\tau}(a_{k}))\|-\|P(\pi_{\tau}(b),\widetilde{a}_{k,\tau})\|_{\pi_{\tau}(A) * C^{*}(\pi_{\tau}(a_{k}))}\big|=0.\]
\end{itemize}
\end{defn}

We will often drop the ``uniformly on $K$'' if it is clear from the context. 
The following technical modification states that in Definition \ref{defn:main defn}, we do not really need to require that for all $b\in A^{\ell}$, we have that the law of $(b,u_{k})$ is  strongly close to that of $(\pi_{\tau}(b),v)$ uniformly in $\tau$, but instead, we can require that $b$ and $u_{k}$ are uniformly strongly asymptotically free and that the spectral measure of $u_{k}$ is uniformly close in the weak$^{*}$ topology to the Lebesgue measure on the circle. 

\begin{prop}\label{prop:technical reduction}
Let $A$ be a unital $C^{*}$-algebra and let $K\subseteq \cT(A)$ be weak$^{*}$-compact and faithful. Suppose $\Xi$ is a directed set and $(u_{k})_{k\in \Xi}\in \cU(A)^{\Xi}$. Then the following are equivalent:
\begin{enumerate}[(i)]
\item \label{item: og selfless defn technical} \[\lim_{k}\sup_{\tau\in K}|\tau(P(b,u_{k}))-(\tau*\tau_{C^{*}_{\lambda}(\bZ)})(P(\pi_{\tau}(b),v))|=0,\]
\[\lim_{k}\sup_{\tau\in K}\big|\|P(\pi_{\tau}(b),\pi_{\tau}(u_{k}))\|-\|P(\pi_{\tau}(b),v)\|_{\pi_{\tau}(A)*C^{*}_{\lambda}(\bZ)}\big|=0,\]
where $v$ is the generator of $C^*_\lambda(\mathbb Z)$ inside $(\pi_\tau(A), \tau) \ast (C^*_\lambda(\mathbb Z), \tau_\mathbb Z)$,
\item \label{item: new selfless defn technical} $(u_{k})_{k \in \Xi}$ is strongly asymptotically free of $A$ uniformly on $K$ and 
\[\lim_{k}\sup_{\tau\in K}|\tau(u_{k}^{\ell})|=0\text{ for all $\ell\in \bZ\setminus\{0\}$.}\]

\end{enumerate}
\end{prop}

\begin{proof}

For $\tau\in K$, let $\widetilde{u}_{k,\tau}$ correspond to the identity function on $\supp(\mu_{k,\tau})$ in $(\pi_{\tau}(A),\tau)*(C(\supp (\mu_{u_{k}),\tau}),\mu_{u_{k},\tau})$. 

(\ref{item: og selfless defn technical}) implies (\ref{item: new selfless defn technical}): The last item of (\ref{item: new selfless defn technical}) is direct to show. 
To show the first two items, it suffices to show that 
\begin{equation}\label{eqn: things to show first technical}
\lim_{k}\sup_{\tau\in K}|(\tau*\tau_{\bZ})(P(\pi_{\tau}(b),v))-(\tau*\mu_{u_{k}})(P(\pi_{\tau}(b),\widetilde{u}_{k,\tau}))|=0,
\end{equation}
\begin{equation}\label{eqn: things to show second technical}
\lim_{k}\sup_{\tau\in K}\big|\|P(\pi_{\tau}(b),v)\|_{\pi_{\tau}(A)*C^{*}_{\lambda}(\bZ)}-\|P(\pi_{\tau}(b),\widetilde{u}_{k, \tau})\|_{\pi_{\tau}(A)*C^{*}(\widetilde{u}_{k,\tau})}\big|=0.
\end{equation}
The hypotheses of (\ref{item: og selfless defn technical}) imply that $\mu_{u_{k},\tau}\to m$ weak$^{*}$ uniformly for $\tau\in K$, where $m$ is Lebesgue measure on the circle, and that $\|P(\pi_{\tau}(u_{k}))\|\to\sup_{z\in S^{1}}|P(z)|$ for every Laurent polynomial $P\in \bC[\bZ]$; i.e., we have strong convergence of  $\mu_{u_{k},\tau}$ to $m$ uniformly for $\tau\in K$. Thus (\ref{eqn: things to show first technical}) and (\ref{eqn: things to show second technical}) follow from \cite[Theorem 1.1]{hayes2026jointuniformcontinuityreduced}.

(\ref{item: new selfless defn technical}) implies (\ref{item: og selfless defn technical}):
Note that   
\[\lim_{k}\sup_{\tau\in K}|\tau(u_{k}^{\ell})|=0 \text{ for all $\ell\in \bZ\setminus\{0\}$}\]
implies that 
\begin{equation}\label{eqn: unif weak conv circle}
\lim_{k}\sup_{\tau\in K}\left|\tau(f(u_{k}))-\int_{0}^{1}f(e^{2\pi i t})\,dt\right|=0 \text{ for all $f\in C(S^{1})$}
\end{equation}
by the Stone-Weierstrass theorem.
This in turn implies that 
\begin{equation}\label{eqn: asymptotic strong convergence}\lim_{k}\|f(\pi_{\tau}(u_{k}))\|=\sup_{z\in S^{1}}|f(z)| \text{ for every $f\in C(S^{1})$.} \end{equation}
Indeed, via compactness it suffices to show that for every $z\in S^{1}$ and $\delta>0$, the $\delta$-ball centered at $z$ in $S^{1}$ has nonempty intersection with $\supp(\mu_{u_{k},\tau})$ for every $\tau\in K$. However, if $f\in C(S^{1})$ has $1_{\{z\}}\leq f\leq 1_{B_{\delta}(z)\cap S^{1}}$, then (\ref{eqn: unif weak conv circle}) implies that 
\[\liminf_{k} \inf_{\tau\in K}\tau(f(u_{k}))>0,\]
and thus for all sufficiently large $k$, we have that the support of $\mu_{u_{k},\tau}$ is not disjoint from $B_{\delta}(z)\cap S^{1}$ for all $\tau\in K$. In conclusion, we once again have that $\mu_{u_{k},\tau}\to m$ strongly uniformly over $\tau\in K$. As in the proof of (\ref{item: og selfless defn technical}) implies (\ref{item: new selfless defn technical}), we may use \cite[Theorem 1.1]{hayes2026jointuniformcontinuityreduced} to see that
\[
\lim_{k}\sup_{\tau\in K}|(\tau*\tau_{\bZ})(P(\pi_{\tau}(b),v))-(\tau*\mu_{u_{k}})(P(\pi_{\tau}(b),\widetilde{u}_{k,\tau}))|=0,\]
\[
\lim_{k}\sup_{\tau\in K}\big|\|P(\pi_{\tau}(b),\pi_{\tau},v)\|_{\pi_{\tau}(A)*C^{*}_{\lambda}(\bZ)}-\|P(\pi_{\tau}(b),\widetilde{u}_{k,\tau})\|_{\pi_{\tau}(A)*C^{*}(\widetilde{u}_{k,\tau})}\big|=0,\]
which is enough to imply (\ref{item: og selfless defn technical}).
\end{proof}

In some arguments, it will also be useful to replace the assumption of the existence of a strongly asymptotically free Haar unitary with the assumption of  strongly asymptotically free self-adjoint elements whose spectral measures uniformly tend to the spectral measure of some atomless measure on $\bR$ (e.g., the semicircular measure). For this, we note the following.

\begin{prop}\label{prop: reduce to atomless measures on R}
Let $A$ be a unital $C^{*}$-algebra and $K\subseteq \cT(A)$  weak$^{*}$-compact and faithful. Fix a compactly supported, atomless Borel probability measure $\mu$ on $\bR$ with connected support.
The following are equivalent.
\begin{enumerate}[(i)]
\item $(A,K)$ is uniformly selfless. \label{item: unif selfless TFAE 1}
\item  Let $x$ correspond to the identity function in $C(\supp(\mu))$ inside $(\pi_{\tau}(A),\tau)*(C(\supp \mu),\mu)$ for $\tau\in K$.
Then there is a bounded net $(a_{k})_k \subseteq A_{s.a.}$ such that for all $b\in A^{\ell}$ and all $P\in \bC^{*}\ip{T_{1},\cdots,T_{\ell+1}}$, we have 
\[\lim_{k} \sup_{\tau\in K}|\tau(P(b,a_{k}))-(\tau*\mu)(P(\pi_{\tau}(b),x))|=0,\]
\[\lim_{k}\sup_{\tau\in K}\big|\|P(\pi_{\tau}(b),\pi_{\tau}(a_{k}))\|-\|P(\pi_{\tau}(b),x)\|_{\pi_{\tau}(A)*C(\supp(\mu))}\big|=0.\]\label{item: unif selfless wrt other diffuse meas}
\item There is a bounded net $(a_{k})_k\subseteq A_{s.a.}$ that is strongly asymptotically free of $A$ uniformly on $K$ and satisfies that for all $n\in \bN\cup\{0\}$ and all $Q\in \bC[t]$
\[\lim_{k}\sup_{\tau\in K}\Big|\tau(a_{k}^{n})-\int t^{n}\,d\mu(t)\Big|=0,\]
\[\lim_{k}\sup_{\tau\in K}\big|\|Q(a_{k})\|-\sup_{t\in \supp(\mu)}|Q(t)|\big|=0.\]
\label{item: unif selfless wrt strong asy free TFAE}
\end{enumerate}

\end{prop}

\begin{proof}
The equivalence of (\ref{item: unif selfless wrt other diffuse meas}) and (\ref{item: unif selfless wrt strong asy free TFAE}) follows exactly as in Proposition \ref{prop:technical reduction}.

To show that (\ref{item: unif selfless TFAE 1}) implies (\ref{item: unif selfless wrt other diffuse meas}), let $(u_{k})_{k\in \Xi}$ be as  Definition \ref{defn:main defn}.
We claim that for all $f\in C(S^{1})$, all $b\in A^{\ell}$ and all $P\in \bC^{*}\ip{T_{1},\cdots,T_{\ell+1}}$ we have that 
\[\lim_{k}\sup_{\tau\in K}|\tau(P(b,f(u_{k})))-(\tau*\tau_{\bZ})(P(\pi_{\tau}(b),f(v))|=0,\]
\[\lim_{k}\sup_{\tau\in K}|\|P(\pi_{\tau}(b),\pi_{\tau}(f(u_{k})))||-\|\pi_{\tau}(b),f(v))\|_{\pi_{\tau}(A)*C^{*}_{\lambda}(\bZ)}|=0.\]
Indeed, the set of $f\in C(S^{1})$ for which this is true is directly seen to be a closed subset of $C(S^{1})$, and by assumption it contains all Laurent polynomials. Hence, the claim follows by the Stone-Weierstrass theorem. 

Since $\supp(\mu)$ is an interval and $\mu$ is atomless, we may choose $g\in C([-1,1],\supp(\mu))$ with $(g\circ \text{Re})_{*}(m)=\mu$ where $m$ is Lebesgue measure on the circle. Then, by the above observation, $a_{k}=g\left(\frac{u_{k}+u_{k}^{*}}{2}\right)$ has the desired properties. 

(\ref{item: unif selfless wrt other diffuse meas}) implies (\ref{item: unif selfless TFAE 1}): Since $\mu$ is atomless and $\supp(\mu)$ is an interval, we may choose $h\in C(\supp(\mu),[0,1])$ so that $h_{*}(\mu)=\mathrm{Leb}_{[0,1]}$. Then, as in the proof of (\ref{item: unif selfless TFAE 1}) implies (\ref{item: unif selfless wrt other diffuse meas}), $u_{k}=e^{2\pi i h(a_{k})}$ witnesses that $(A,K)$ is uniformly selfless. 
\end{proof}

It will frequently be helpful to iterate strong asymptotic freeness to get sequences of the form $(a_{1,k},\ldots,a_{r,k})$ where each $a_{i,k}$ is strongly asymptotically free of $A$ and all of them are strongly asymptotically free from each other. For this, we note the following.

\begin{prop}\label{prop: iterating strong asy free}
Let $A$ be a unital $C^{*}$-algebra and $K\subseteq \cT(A)$  weak$^{*}$-compact and faithful. Suppose that $(a_{k})_{k}$ is a bounded net of normal elements of $A$ which is strongly asymptotically free of $A$. Suppose further that there is a compactly supported Borel probability measure $\mu$ on $\bC$ with 
\[\lim_{k}\sup_{\tau\in K}\left|\tau(a_{k}^{n}a_{k}^{*\ell})-\int z^{n}\overline{z}^{\ell}\,d\mu(z)\right|=0 \text{ for all $n,l\in \bN\cup\{0\}$},\]
\[\lim_{k}\sup_{\tau\in K}d_{\mathrm{Haus}}(\supp(\mu_{a_{k},\tau}),\supp(\mu))=0,\]
where $d_{\mathrm{Haus}}$ is the Hausdorff metric.
Set $R=\max_{k}\sup\|a_{k}\|$.
Then for every $r\in \bN$, we may find a net $y_{i}$ in $(R\Ball(A))^{r}$ with the following property. Let $x=(x_{1},\cdots,x_{r})$ be the $r$-tuple of copies of the identity function on $\supp(\mu)$ in the different free factors of $(\pi_{\tau}(A),\tau)*(C(\supp(\mu)),\mu)^{*r}$. Then for all $b\in A^{\ell}$ and all $P\in \bC^{*}\ip{T_{1},\cdots,T_{\ell},T_{\ell+1},\cdots,T_{\ell+r}}$ we have
\[\lim_{i}\sup_{\tau\in K}|\tau(P(b,y_{i}))-(\tau*\mu^{*r})(P(\pi_{\tau}(b),x))|=0,\]
\[\lim_{i}\sup_{\tau\in K}|\|P(\pi_{\tau}(b),\pi_{\tau}(y_{i}))\|-\|P(\pi_{\tau}(b),x)\|_{\pi_{\tau}(A) * C(\supp(\mu))^{*r}}|=0.\]
\end{prop}

\begin{proof}
Let us first note that as in the proof of Proposition \ref{prop:technical reduction}, we have for all $b\in A^{\ell}$ and all $P\in \bC^{*}\ip{T_{1},\cdots,T_{\ell+1}}$ 
\[\lim_{k}\sup_{\tau\in K}|\tau(P(b,a_{k}))-(\tau*\mu)(P(\pi_{\tau}(b),x_{1}))|=0,\]
\[\lim_{k}\sup_{\tau\in K}\big|\|P(\pi_{\tau}(b),\pi_{\tau}(a_{k}))\|-\|P(\pi_{\tau}(b),x_{1})\|_{\pi_{\tau}(A)*C(\supp(\mu))}\big|=0.\]

We prove the proposition by induction on $r$, the case $r=1$ being a consequence of \cite[Theorem 1.1]{hayes2026jointuniformcontinuityreduced} as in Proposition \ref{prop:technical reduction}.
Assume the result is true for $r$, and let us now prove the result for $r+1$. Given $b\in A^{\ell}$, a finite $F\subseteq \bC^{*}\ip{T_{1},\cdots,T_{\ell+r+1}}$, and $\varepsilon>0$, it suffices to find an $y\in (R\Ball(A))^{r+1}$ with 
\[\sup_{\tau\in K,Q\in F}|\tau(Q(b,y))-(\tau*\mu^{*r})(Q(\pi_{\tau}(b),x))|<\varepsilon,\]
\[\sup_{\tau\in K,Q\in F}|\|Q(\pi_{\tau}(b),\pi_{\tau}(y))\|-\|Q(\pi_{\tau}(b),x)\|_{\pi_{\tau}(A)*C(\supp(\mu))^{*r}}|<\varepsilon.\]
Set $\widetilde{R}=\max(R,\|b\|)$.
By of \cite[Theorem 1.1]{hayes2026jointuniformcontinuityreduced}, we may find $\delta>0$ and finite sets $E_{1}\subseteq \bC^{*}\ip{T_{1},\cdots,T_{\ell+r}}$ and $E_{2}\subseteq \bC^{*}\ip{T}$ with the following property: if $(B,\tau_{B})$, $(B',\tau_{B}')$, $(C,\tau_{C})$, and $(C',\tau_{C}')$ are any unital, tracial $C^{*}$-probability spaces and $y\in (\widetilde{R}\Ball(B))^{\ell+r}$, $y'\in (\widetilde{R}\Ball(B))^{\ell+r}$, $c\in \widetilde{R}\Ball(C)$, and $c'\in \widetilde{R}\Ball(C)$ satisfy that 
\[\max_{P\in E_{1}}\max(|\tau_{B}(P(y))-\tau_{B}'(P(y'))|, |\|P(y)\|-\|P(y')\||)<\delta,\]
\[\max_{P\in E_{2}}\max(|\tau_{C}(P(c))-\tau_{C}'(P(c'))|, |\|P(c)\|-\|P(c')\||)<\delta,\]
then
\[\max_{Q\in F}\max(|(\tau_{B}*\tau_{C})(Q(y,c))-(\tau_{B'}*\tau_{C'})(Q(y',c'))|, |\|Q(y,c)\|_{B*C}-\|Q(y',c')\|_{B'*C'}|)<\varepsilon.\]

By the inductive hypothesis, we may find $a=(a_{1},\cdots,a_{r})\in (R\Ball(A))^{r}$ so that 
\[\sup_{\tau\in K,P\in E_{1}}|\tau(P(b,a))-(\tau*\mu^{*r})(P(\pi_{\tau}(b),x_{1},\cdots,x_{r}))|<\delta,\]
\[\sup_{\tau\in K,P\in E_{1}}|\|P(\pi_{\tau}(b),\pi_{\tau}(a))\|-\|P(\pi_{\tau}(a),(x_{1},\cdots,x_{r}))\|_{\pi_{\tau}(A)*C(\supp(\mu))^{*r}}|<\delta.\]

We may choose $k$ sufficiently large so that
\[\sup_{\tau\in K,P\in E_{2}}\Big|\tau(P(a_{k}))-\int P(z,\overline{z})\,d\mu(z)\Big|<\delta,\]
\[\sup_{\tau\in K,P\in E_{2}}\big|\|P(\pi_{\tau}(a_{k}))\|-\sup_{z\in \supp(\mu)}|P(z)|\big|<\delta,\]
\[\sup_{\tau\in K,Q\in F}|\tau(Q(b,a,a_{k}))-(\tau*\mu)(Q(\pi_{\tau}(b),\pi_{\tau}(a),x_{r+1}))|<\varepsilon,\]
\[\sup_{\tau\in K,Q\in F}|\|Q(\pi_{\tau}(b),\pi_{\tau}(a),\pi_{\tau}(a_{k}))\|-\|P(\pi_{\tau}(b),\pi_{\tau}(a),x_{r+1})\|_{\pi_{\tau}(A)*C(\supp(\mu))}|<\varepsilon.\]
Thus by our choice of $\delta$, $E_{1}$, and $E_{2}$ it follows that 
\[\sup_{\tau\in K,Q\in F}|\tau(Q(b,a,a_{k}))-(\tau*\mu^{*r})(Q(\pi_{\tau}(b),x_{1},\cdots,x_{r+1}))|< 2\varepsilon,\]
\[\sup_{\tau\in K,Q\in F}|\|Q(\pi_{\tau}(b),\pi_{\tau}(a),\pi_{\tau}(a_{k}))\|-\|Q(\pi_{\tau}(b),x_{1},\cdots,x_{r+1})\|_{\pi_{\tau}(A)*C(\supp(\mu))^{*r}}|<2\varepsilon.\]
Since $\varepsilon>0$ was arbitrary, this proves the inductive step. 
\end{proof}

We will often be interested in properties of the  (uncompleted) Cuntz semigroup $W(A)$ of a $C^{*}$-algebra $A$, whose elements are equivalence classes of elements of $\bM_{n}(A)_{+}$. In order to simplify arguments (typically on a notational level, but occasionally  even on a technical level), it will be helpful to note that uniform selflessness passes to matrix amplifications. 

\begin{thm}\label{thm: matricial reduction}
Let $A$ be a unital $C^{*}$-algebra and $K\subseteq \cT(A)$ weak$^{*}$-compact and faithful.  If $(A,K)$ is uniformly selfless, then so is $(\bM_{n}(A),\tr\otimes K)$ where $\tr\otimes K:=\{\tr\otimes \tau:\tau\in K\}$.   
\end{thm}

\begin{proof}
Let $s$ be the semicircular in the second factor of $(\bM_{n}(\pi_{\tau}(A)),\tr\otimes \tau)*(\mathcal{C},\tau_\mathcal{C})$. 
Fix $b\in \bM_{n}(A)^{\ell}$, a finite set $F\subseteq \bC^{*}\ip{T_{1},\cdots,T_{\ell+1}}$, and $\varepsilon>0$. It then suffices to find $y\in \bM_{n}(A)_{s.a.}$ with $\|y\|\leq 2$ satisfying
\[\sup_{\tau\in K,P\in F}|(\tr\otimes \tau)(P(b,y))-((\tr\otimes \tau)*\tau_\mathcal{C})(P(\pi_{\tau}(b),s))|<\varepsilon,\]
\[\sup_{\tau\in K,P\in F}|\|P(\pi_{\tau}(b),\pi_{\tau}(y))\|-\|P(\pi_{\tau}(b),s)\|_{\bM_{n}(\pi_{\tau}(A))*\mathcal{C}}|<\varepsilon.\]

Let $(s_{ij})_{1\leq i\leq j\leq n}$ be a family of freely independent semicirculars with mean zero and variance one which are all freely independent of $\bM_{n}(\pi_{\tau}(A))$ for every $\tau\in K$ . Set $B=C^{*}(\{s_{ij}\}_{1\leq i,j\leq n})$. Define 
\[\widetilde{s}=\frac{1}{\sqrt{n}}\Big(\sum_{j=1}^{n}E_{jj}\otimes s_{jj}+\sum_{1\leq i<j\leq n}E_{ij}\otimes s_{ij}+E_{ji}\otimes s_{ij}\Big)\in \bM_{n}(B).\]
By \cite[Proposition 3.5]{DykemaFree}  (see also \cite[Proposition 2.8]{VoicCirc}, \cite[Propostion 3.3]{DykemaRordamI}, \cite[Theorem 2.1]{DykemaRordamII}) we have that $\mu_{\widetilde{s},\tr\otimes \tau_{B}}=\tau_\mathcal{C}$ and $\widetilde{s}$ is freely independent of $\bM_{n}(\pi_{\tau}(A))$ with respect to $\tr\otimes \tau$ for every $\tau\in K$.

For all $P\in F$, $\alpha,\beta\in \in [n]$, we may find $P_{\alpha,\beta}\in \bC^{*}\ip{(T_{p,rt})_{1\leq p\leq \ell,1\leq r,t\leq n},(T_{ij})_{1\leq i\leq j\leq n}}$ so that for every $y\in A_{s.a.}$ we have
\[P(b,y)=\sum_{\alpha,\beta}E_{\alpha\beta}\otimes P_{\alpha\beta}((b_{p,rt})_{1\leq p\leq \ell,1\leq r,t\leq n},(y_{ij})_{1\leq i,j\leq n})\]
with similar formulas for $P(\pi_{\tau}(b),\widetilde{s})$.
Hence by \cite[Lemma 3.5]{hayes2026jointuniformcontinuityreduced} we may choose  $\delta>0$ and a  finite set $E\subseteq \bC^{*}\ip{(T_{p,r,t})_{1\leq p\leq \ell,1\leq r,t\leq n}\cup\{T_{ij}\}_{1\leq i,j\leq n}}$  so that if $\{x_{ij}\}_{1\leq i\leq j\leq n}$ are elements of $2\Ball(A_{s.a.})$ and 
\begin{equation}\label{eqn: matrix closenss traces}\sup_{\tau\in K,Q\in E}|\tau(Q((b_{p,rt})_{1\leq p\leq \ell,1\leq r,t\leq n},(x_{ij})_{1\leq i\leq j\leq n}))-(\tau*\tau_{B})(Q((b_{p,rt})_{1\leq p\leq \ell,1\leq r,t\leq n},(s_{ij})_{1\leq i\leq j\leq n}))|<\delta, 
\end{equation}
\begin{equation}\label{eqn: matrix closeness norms}\sup_{\tau\in K,Q\in E}|\|Q((\pi_{\tau}(b_{p,rt}))_{1\leq p\leq \ell,1\leq s,t\leq n},(\pi_{\tau}(x_{ij}))_{1\leq i\leq j\leq n})\|-\|Q((\pi_{\tau}(b_{p,rt}))_{1\leq p\leq \ell,1\leq s,t\leq n},(s_{ij})_{1\leq i,j\leq n})\||<\delta, 
\end{equation}
then setting 
\[x=\frac{1}{\sqrt{n}}\Big(\sum_{j=1}^{n}E_{jj}\otimes x_{jj}+\sum_{1\leq i<j\leq n}E_{jj}\otimes x_{ij}+E_{ji}\otimes x_{ij}\Big)\]
we have 
\[\sup_{\tau\in K,P\in F}|(\tr\otimes \tau)(P(b,x))-(\tr\otimes (\tau*\tau_{B}))(P(\pi_{\tau}(b),\widetilde{s}))|<\varepsilon,\]
\[\sup_{\tau\in K,P\in F}|\|P(\pi_{\tau}(b),\pi_{\tau}(x))\|-\|P(\pi_{\tau}(b),\widetilde{s}))\|_{\bM_{n}(\pi_{\tau}(A)*B)}|<\varepsilon.\]
By Proposition \ref{prop: iterating strong asy free}, we may find $\{x_{ij}\}_{1\leq i\leq j\leq n}$ in $2\Ball(A)_{s.a.}$ satisfying (\ref{eqn: matrix closenss traces}) and (\ref{eqn: matrix closeness norms}). We thus conclude the result using the isomorphism
\[(C^{*}(\bM_{n}(\pi_{\tau}(A)),\widetilde{s}), \mathrm{tr} \otimes (\tau * \tau_B))\cong (\bM_{n}(\pi_{\tau}(A)),\mathrm{tr} \otimes \tau)*(\mathcal{C},\tau_\mathcal{C}),\]
which is guaranteed from the fact that $\widetilde{s}$ has spectral measure $\tau_\mathcal{C}$ and is freely independent of $\bM_{n}(\pi_{\tau}(A))$. 
\end{proof}

We close this  section by noting
 further reductions of uniform selflessness, similar to Robert's \cite[Theorem 2.6(iii)]{robert2023selfless}.

\begin{prop}\label{prop: uaf fix supprt measure}
Let $A$ be a unital $C^{*}$-algebra and $K\subseteq \cT(A)$ weak$^{*}$-compact and faithful. Suppose that there is a compactly supported Borel probability measures $\mu$ on $\bR$ which is not a Dirac mass and a bounded net $(a_{k})_{k}$ in $A_{s.a.}$ which is strongly asymptotically free of $A$ uniformly on $K$. Suppose in addition that 
\[\lim_{k}\sup_{\tau\in K}\Big|\tau(a_{k}^{n})-\int t^{n}\,d\mu(t)\Big|=0 \text{ for all $n\in \bN\cup\{0\}$,}\]
\[\lim_{k}\sup_{\tau\in K}d_{\mathrm{Haus}}(\supp(\mu_{a_{k},\tau}),\supp(\mu))=0,\]
where $d_{\mathrm{Haus}}$ is the Hausdorff metric. Then $(A,K)$ is uniformly selfless.
\end{prop}

\begin{proof}
Let $(x_{j})_{j=1}^{\infty}$ be a freely independent sequence which is free from $(\pi_{\tau}(A),\tau)$ for all $\tau\in K$ and with $\mu_{x_{j}}=\mu$ for all $j$. Set $B=C^{*}(\{x_{j}\})$.  By \cite[Proposition 8]{BVSuperConv}, for sufficiently large $r$, we have that $\mu_{x}$ is an atomless probability measure where $x=\sum_{j=1}^{r}x_{j}$, and the support  of $\mu_{x}$ is an interval. Thus by Proposition \ref{prop: iterating strong asy free}, we may find a net $x_{k}\in A$ with
\[\lim_{k}\sup_{\tau\in K}|\tau(P(b,x_{k})-(\tau*\tau_{B}))(P(\pi_{\tau}(b),x))|=0,\]
\[\lim_{k}\sup_{\tau\in K}|\|P(b,x_{k}))\|-\|P(\pi_{\tau}(b),x))\|_{\pi_{\tau}(A)*B}|=0.\]
We now conclude by applying Proposition \ref{prop: reduce to atomless measures on R}.
\end{proof} 

More generally, we can simply say that uniform selflessness is implied by the existence of uniformly strongly asymptotically free sequences which are uniformly nontrivial. For this, we use the following definition.

\begin{defn}
 Let $A$ be a unital $C^{*}$-algebra and $K\subseteq \cT(A)$ be weak$^{*}$-compact and faithful. We say that a net $a_{n}\in A$ is \emph{nowhere trivial} if 
 \[\liminf_{n}\inf_{\tau\in K}\|a_{n}-\tau(a_{n})\|_{L^{2}(\tau)}>0.\]
\end{defn}

Let us note that have a nowhere trivial sequence of self-adjoints implies that there is nowhere trivial sequence of unitaries. 

\begin{prop}\label{prop: log to the resuce}
   Let $A$ be a unital $C^{*}$-algebra and $K\subseteq \cT(A)$ be weak$^{*}$-compact and faithful. Suppose $a_{n}$ is a net of nowhere trivial self-adjoints in $A,$ then $u_{n}=e^{\pi i \|a_{n}\|}$ is a net of nowhere trivial unitaries in $A$.
\end{prop}

\begin{proof}
Note that the $u_{n}$'s have spectrum inside the upper half-plane.
We may define an analytic logarithm $f\colon \bC\setminus \{-iy:y\in [0,\infty)\}\to \bC$ so that $f(re^{it})=\log r+it$ for all $r\in (0,+\infty)$ and $-\frac{\pi}{2}<t<\frac{3\pi}{2}$. Let $L$ be a Lipschitz constant for $f$ on $\{z\in \bC:\Im(z)\geq -1/2,2/3\leq |z|\leq 1\}$.

Set $c_{n,\tau}=\tau(u_{n})$. If $|c_{n,\tau}|\leq 2/3$, then
\[\|u_{n}-c_{n,\tau}\|_{2}^{2}=1-|c_{n,\tau}|^{2}\geq 1/9,\]
If $\Im(c_{n,\tau})\leq -1/2$, then since $\mu_{u_{n},\tau}$ is supported in the upper  half-plane,
\[1/2\leq \int \Im(z-c_{n,\tau})\,d\mu_{u_{n},\tau}\leq \|u_{n}-c_{n,\tau}\|_{2}.\]
If $\Im(z)\geq -1/2$ and $2/3\leq |c_{n,\tau}|$, set $t_{n,\tau}=-\frac{i}{\pi}\log(c_{n,\tau})$. Since $\tau$ is the orthogonal projection onto the scalars, 
\[\|a_{n}-\tau(a_{n})\|_{L^{2}(\tau)}\leq \|a_{n}-t_{n,\tau}\|_{L^{2}(\tau)}\leq \frac{L}{\pi}\|u_{n}-c_{n,\tau}\|_{L^{2}(\tau)}.\]
Combining all cases, we see that $u_{n}$ is nowhere trivial.  
\end{proof}

Because of the above result, we may focus on the case where there exists a nowhere trivial net of unitaries which are uniformly strongly asymptotically free.

\begin{lem}\label{lem: shrinking the freeness to small trace}
   Let $A$ be a unital $C^{*}$-algebra and $K\subseteq \cT(A)$ be weak$^{*}$-compact and faithful. Suppose that $A$ has a net $(u_{n})_{n}$ of unitaries which is nowhere trivial, and which is strongly asymptotically free of $A$ uniformly on $K$. Then we may find a net of unitaries $(w_{n})_{n}$ in $A$ which is nowhere trivial, is strongly asymptotically free of $A$ uniformly on $K$ and which satisfies that 
   \[\lim_{n\to\infty}\sup_{\tau\in K}|\tau(w_{n})|=0.\]
\end{lem}

\begin{proof}
Passing to a subnet, if necessary, we may assume that there is some $c\in [0,1)$ with $\sup_{\tau\in K}|\tau(u_{n})|<c$ for all $n$. 

Let $\varepsilon>0$, $b\in A^{\ell}$ and a finite $F\subseteq \bC^{*}\ip{T_{1},\cdots,T_{r+1}}$ be given. It suffices to find a $w\in \cU(A)$ so that 
\[\sup_{\tau\in K}|\tau(w)|<\varepsilon,\]
\[\sup_{\tau\in K,P\in F}|\tau(P(b,w))-(\tau*\tau)(P(b,\widetilde{w}_{\tau}))|<\varepsilon,\]
\[\sup_{\tau\in K,P\in F}|\|P(\pi_{\tau}(b),\pi_{\tau}(w))\|-\|P(\pi_{\tau}(b),\widetilde{w}_{\tau}))\|_{\pi_{\tau}(A)*\pi_{\tau}(A)}|<\varepsilon,\]
where we use $\widetilde{w}_{\tau}$ for the copy of $\pi_{\tau}(w)$ in the second factor of $(\pi_{\tau}(A),\tau)*(\pi_{\tau}(A),\tau)$. 
Choose an integer $k$ with $c^{k}<\varepsilon$. 
As in the proof of Proposition \ref{prop: iterating strong asy free}, we may apply \cite[Theorem 1.1]{hayes2026jointuniformcontinuityreduced} to find a net $x_{n}=(u_{n,j})\in \cU(A)^{k}$ which is strongly asymptotically free of $A$ uniformly on $K$ and with
\[\lim_{n\to\infty}\sup_{\tau\in K,1\leq j\leq k}|\tau(x_{n,j})|<c.\]
Set $\widetilde{x}_{n,\tau}=(\widetilde{x}_{n,j,\tau})_{j=1}^{k}$ and $\widetilde{x}_{n,j,\tau}$ is the copy of $x_{n,j}$ in the $j+1^{st}$ factor of $(\pi_{\tau}(A),\tau)*(\pi_{\tau}(A),\tau)^{*k}$. Set $w_{n}=x_{n,1}\cdots x_{n,k}$. By free independence, for all $\tau\in K$, $|\tau^{*k}(\widetilde{x}_{n,1,\tau}\cdots \widetilde{x}_{n,k,\tau})|=\prod_{j=1}^{k} |\tau(x_{n,j})|$. Thus for sufficiently large $n$, we have that $\sup_{\tau\in K}|w_{n}|<\varepsilon$. Since $w_{n}$ is strongly asymptotically free of $A$ uniformly on $K$, we have  
\[\sup_{\tau\in K,P\in F}|\tau(P(b,w_{n}))-(\tau*\tau)(P(b,\widetilde{w}_{n,\tau}))|<\varepsilon,\]
\[\sup_{\tau\in K,P\in F}|\|P(\pi_{\tau}(b),\pi_{\tau}(w_{n}))\|-\|P(\pi_{\tau}(b),\widetilde{w}_{n,\tau}))\|_{\pi_{\tau}(A)*\pi_{\tau}(A)}|<\varepsilon,\]
    for all sufficiently large $n$. 
\end{proof}

With this in hand, we give another reduction of uniform selflessness analogous to \cite[Theorem 2.6(iii)]{robert2023selfless}. Instead of demanding as in Proposition \ref{prop: uaf fix supprt measure} a net which is uniformly strongly asymptotically free and whose spectral measures uniformly strongly tend to some fixed measure, we just need a net (of self-adjoints or unitaries) which is uniformly strongly asymptotically free and which is nowhere trivial (in particular, it may be the case that for some traces in the family the corresponding net of spectral measures do not have a cluster point in the strong topology). 

\begin{prop}
Let $A$ be a unital $C^{*}$-algebra and $K\subseteq \cT(A)$  weak$^{*}$-compact and faithful.   Suppose that $A$ either has a net $a_{n}\in A_{s.a.}$ which is nowhere trivial and strongly asymptotically free of $A$ uniformly on $K$, or that $A$ has  a net $(u_{n})$ of unitaries in $A$ which are nowhere trivial and strongly asymptotically free of $A$ uniformly on $K$. Then $(A,K)$ is uniformly selfless.  
\end{prop}

\begin{proof}
By Proposition \ref{prop: log to the resuce} it suffices to handle the case of unitaries. 
  By Proposition \ref{prop:technical reduction} it suffices to find a net $u_{n}\in \cU(A)$ which is strongly asymptotically free of $A$ uniformly on $K$ and satisfies that
\[\lim_{n\to\infty}\sup_{\tau\in K}|\tau(u_{n}^{k})|=0, \text{ for all $k\in \bZ\setminus\{0\}$.}\]
We may argue as in Proposition \ref{prop:technical reduction} and apply  \cite[Theorem 1.1]{hayes2026jointuniformcontinuityreduced} together with Lemma \ref{lem: shrinking the freeness to small trace} to find a net $w_{n}\in\cU(A)^{2}$ which is strongly asymptotically free of $A$ uniformly on $K$ and which satisfies that 
\[\lim_{n}\sup_{\tau\in K}|\tau(w_{n,j})|=0, \text{ for all $j=1,2$},\]
\[\lim_{n}\sup_{\tau\in K}|\tau(P(w_{n}))-\tau^{*2}(P(\widetilde{w}_{n,\tau}))|=0,\text{ for all $P\in \bC^{*}\ip{T_{1},T_{2}}$,}\]
where $w_{n}=(w_{n,1},w_{n,2})$ and where $\widetilde{w}_{n,j,\tau},j=1,2$ is the copy of $\pi_{\tau}(w_{n,j})$ in the $j^{th}$ factor of $\pi_{\tau}(A)*\pi_{\tau}(A)$ (in particular, $\widetilde{w}_{n,1,\tau},\widetilde{w}_{n,2,\tau}$ are freely independent). Set $u_{n}=w_{n,1}w_{n,2}$, then $u_{n}$ is strongly asymptotically free of $A$ uniformly on $K$. For $j=1,2$, set $\widetilde{w}_{n,j,\tau}^{o}=\widetilde{w}_{n,j,\tau}-\tau(\widetilde{w}_{n,j,\tau})$. Since $\tau(w_{n})\to 0$ uniformly on $K$, we have for all $k\in \bZ\setminus\{0\}$, 
\[\lim_{n}\sup_{\tau\in K}|\tau(u_{n}^{k})|=\lim_{n}\sup_{\tau\in K}|\tau^{*2}((\widetilde{w}_{n,1,\tau}^{o}\widetilde{w}_{n,2,\tau}^{o})^{k})|=0,\]
since free independence forces $\tau^{*2}((\widetilde{w}_{n,1,\tau}^{o}\widetilde{w}_{n,2,\tau}^{o})^{k})=0$ for all $\tau\in K$.    
\end{proof}

\section{Selflessness with respect to a family of traces}
    Throughout this section, we will consider pairs $(A,K)$ consisting of a unital $C^*$-algebra $A$ with a faithful set of traces $K \subseteq \cT(A)$.  We now introduce a weaker notion of selflessness here.

\begin{defn}\label{defn: uniform free product}
    Let $A$ and $B$ be unital $C^*$-algebras and let $K_A \subseteq \cT(A)$ and $K_B \subseteq T(B)$ be faithful sets of traces.  We define the \emph{uniform free product of $(A,K_A)$ and $(B,K_B)$} as the closure of the algebraic free product $A\ast B$ with respect to the norm
    \[\norm{x}_{K_A\ast K_B} := \sup_{\tau\in K_A,\tau'\in K_B} \norm{\pi_{\tau\ast \tau'}(x)}\]
    where $\pi_{\rho}$ is the GNS representation associated with the trace $\rho$.  Let $K_A \ast K_B$ denote the set of traces of the form $\tau_A \ast \tau_B \in T(A \ast B)$ for $\tau_A \in K_A$ and $\tau_B \in K_B$.  Then we identify $(A, K_A) \ast (B, K_B)$ with the pair $(A \ast B, K_A \ast K_B)$.
\end{defn}

For unital $C^*$-algebras $A$ and $B$ with faithful sets of traces $K_A$ and $K_B$, a map $\phi:(A,K_A)\to (B,K_B)$ is a $*$-homomorphism with $\phi^*(K_B)= K_A$, where $\phi^*(\tau) := \tau \circ \phi$ for all $\tau \in T(B)$. That is, every trace in $K_A$ is a restriction of one from $K_B$. We now record some basic facts:
\begin{prop}
    Let $A_1$, $A_2$, $A$, $B$, and $C$ be unital $C^*$-algebras with faithful sets of traces $K_1$, $K_2$, $K_A$, $K_B$, and $K_C$, respectively.
    \begin{enumerate}[(i)]
        \item If $\phi: (A_1,K_1)\to (A_2,K_2)$ is a map preserving the set of traces, then there is an extension $\tilde{\phi}: (A_1,K_1)\ast (B,K_B)\to (A_2,K_2)\ast (B,K_B)$ that restricts to $\phi$ on $A_1$ and identity on $B$.
        \item Tracial free products are associative; i.e.,
        \[((A,K_A)\ast (B,K_B))\ast (C,K_C) \cong (A,K_A)\ast ((B,K_B))\ast (C,K_C))\]
        in a natural trace-preserving manner. 
    \end{enumerate}
\end{prop}

Define the ultrapower $(A,K)_\mathcal{U}$ as $(A_\mathcal{U},K_\mathcal{U})$, where $K_\mathcal{U}$ is the set of all limit traces. That is, a $\tau\in K_\mathcal{U}$ sends the sequence $(a_n)$ to $\lim_{\mathcal{U}} \tau_n(a_n)$ for some sequence of $(\tau_n)$ from $K$. Note that $(A_\mathcal{U},K_\mathcal{U})$ is not actually an element of our category, as $K_\mathcal{U}$ is not necessarily faithful on $A$.

\begin{defn}\label{defn:plain selflessness}
    Let $A$ be a unital $C^*$-algebra and let $K$ be a faithful set of traces on $A$.  We say $A$ is \emph{selfless with respect to $K$} if there is a free ultrafilter $\mathcal U$ on some index set and an embedding from $ \phi \colon (A,K)\ast (C_\lambda^*(\mathbb{Z}),\tau_\mathbb{Z})\to (A,K)_\mathcal{U}$ preserving the diagonal embedding of $(A,K)$.  That is, $\phi$ is a $^*$-homomorphism with $\phi(a) = a$ for all $a \in A$ and $\tau \circ \phi \in K \ast \{\tau_\mathbb Z\}$ for all $\tau \in K_\mathcal U$.

    If $(B,K|_B)\subseteq (A,K)$ is a unital subalgebra and we can choose the range of $\phi$ to belong to the subalgebra $B_\mathcal U \subseteq A_\mathcal U$, then we say $B\subseteq A$ is selfless with respect to $K$, or that $B\subseteq A$ is a selfless inclusion with respect to $K$.
\end{defn}

\begin{rem}
    It is clear that if $(B,K|_B)\subseteq (A,K)$ is selfless, then for any intermediate unital subalgebra $B\subseteq C\subseteq A$ we have $(B,K|_B)\subseteq (C,K|_C)$ selfless.
\end{rem}

The advantage of this definition is that $(A,K)\ast (C_\lambda^*(\mathbb{Z}),\tau_\mathbb{Z})$ has multiple traces by construction, so an existential embedding will not force $A$ to be monotracial. Note that if $K$ were a singleton, then this definition would reduce to the ordinary notion of selflessness, as introduced by Robert \cite{robert2023selfless}. In any case, this notion of selflessness still imposes restrictions on what the trace space can be:

\begin{rem}
    Let $A$ be a unital $C^*$-algebra and let $K$ be a faithful set of traces on $A$ such that $(A, K)$ is selfless.  If $\tau_1,\tau_2\in K$ with $\tau_1 \neq \tau_2$, then $\frac{1}{2} (\tau_1+\tau_2)$ cannot be in $K$. Indeed, suppose $\chi=\frac{1}{2}(\tau_{1}+\tau_{2})\in K$. Choose a Haar unitary $u \in A_\mathcal U$  free from $A$ with respect to $\tau_{1},\tau_{2}$. Then for any $a\in A$ we have $\tau_i(uau^*a) = \tau_i(a)^2$ for $i \in [2]$, and similarly $\chi(uau^{*}a)=\chi(a)^{2}.$ 
    Choose positive $a \in A$ with $\tau_1(a) \neq \tau_2(a)$.  Then
    \[\chi(uau^{*}a)=\frac{1}{2}(\tau_1+\tau_2)(uau^*a) =\frac{1}{2}(\tau_1(a)^2+\tau_2(a)^2)\neq \Big(\frac{1}{2}\tau_{1}(a)+\frac{1}{2}\tau_{2}(a)\Big)^{2}=\chi(a)^{2}, \]
    which contradicts our choice of $u$.
    
    This suggests that $K$ can only contain extreme points, which indeed we prove in Theorem \ref{cor: bundle cor} (\ref{item: cor Bauer}).
\end{rem}

\begin{rem}
    Note that the weak convergence condition that $\tau\circ \phi\in K *\{\tau_{\bZ}\}$ for every $\tau\in K_{\cU}$ forces every $\tau\in K_\mathcal{U}$ to restrict to some trace in $K$. This means every trace $\lim_\mathcal{U} \tau_n$ should belong to $K$; i.e., $K$ is closed.
\end{rem}

We can also reformulate these conditions more quantitatively. The following characterization should be compared with the definition of uniform selflessness.
\begin{prop}\label{prop: finitary and small numbers refomrulation}
Let $(A,K)$ be a unital $C^*$-algebra with a weak$^{*}$-compact, faithful set of traces. Then the following are equivalent:
\begin{enumerate}[(i)]
\item $(A,K)$ is  selfless,
\item  for every $b_{1},\cdots,b_{\ell}\in A$, every finite $F\subseteq \bC^{*}\ip{T_{1},\cdots,T_{\ell+1}}$, and every $\varepsilon>0$, there is a $u\in \cU(A)$ so that:
\[\sup_{P\in F,\tau\in K}|\tau(P(b_{1},\cdots,b_{\ell},u))-(\tau*\tau_{C^{*}_{\lambda}(\bZ)})(P(\pi_{\tau}(b_{1}),\cdots,\pi_{\tau}(b_{\ell}),v))|<\varepsilon,\]
\[\sup_{P\in F}|\sup_{\tau \in K}\|P(\pi_{\tau}(b_{1}),\cdots,\pi_{\tau}(b_{\ell}),\pi_{\tau}(u))\|-\sup_{\tau\in K}\|P(\pi_{\tau}(b_{1}),\cdots,\pi_{\tau}(b_{\ell}),v))\||<\varepsilon,\]
where $v$ is the generator of $C^{*}_{\lambda}(\bZ)$ inside $(\pi_{\tau}(A),\tau)*(C^{*}_{\lambda}(\bZ),\tau_{\bZ})$. 
\item\label{prop: finitary and small numbers refomrulation; nets} there is a net $(u_{k})_{k\in \Xi}$ in $\cU(A)$ so that for every $b\in A^{\ell}$ and every noncommutative $*$-polynomial $P$ in $(\ell+1)$-variables we have:
\[\lim_{k}\sup_{\tau\in K}|\tau(P(b,u_{k}))-(\tau*\tau_{C^{*}_{\lambda}(\bZ)})(P(\pi_{\tau}(b),v))|=0,\]
\[\lim_{k}\left|\sup_{\tau\in K}\|P(\pi_{\tau}(b),\pi_{\tau}(u_{k}))\|-\sup_{\tau\in K}\|P(\pi_{\tau}(b),v)\|_{\pi_{\tau}(A)*C^{*}_{\lambda}(\bZ)}\right|=0,\]
where $v$ is the generator of $C^{*}_{\lambda}(\bZ)$ inside $(\pi_{\tau}(A),\tau)*(C^{*}_{\lambda}(\bZ),\tau_{\bZ})$. 
\end{enumerate}
\end{prop}
\begin{proof}
    This is an exercise in unwinding the definition of ultraproducts.
\end{proof}

\subsection{Relating uniform selflessness and selflessness}

Note that the quantitative formulation implies that finding a free Haar unitary in some ultrapower means one exists in every ultrapower with respect to a free ultrafilter. Also note now that it is clear that:
\begin{prop}\label{prop: uniform selfless implies selfless}
    Let $(A,K)$ be a unital $C^*$-algebra with a faithful set of traces. If $(A,K)$ is uniformly selfless, then $(A,K)$ is selfless.
\end{prop}

There is one special case (which will hold in many of our examples) where selflessness is equivalent to uniform selflessness. That is the case of a continuous tracial $C^{*}$-bundle over $K$ (Definition~\ref{defn: continuous tracial C*-bundle}).

\begin{prop}\label{prop: Bundle uniform selfless}
Suppose that $(A,\bE,K)$ is a continuous tracial $C^{*}$-bundle. Then $(A,K)$ is selfless if and only if $(A,K)$ is uniformly selfless. 
\end{prop}

\begin{proof}
We always have that uniform selfless implies selfless.

Suppose that $(A,K)$ is selfless. Choose a net $(u_{k})_{k\in \Xi}$ of unitaries satisfying Proposition~\ref{prop: finitary and small numbers refomrulation}(\ref{prop: finitary and small numbers refomrulation; nets}).
Use $v$ for the generator of $C^{*}_{\lambda}(\bZ)$ inside $(\pi_{\tau}(A),\tau)*(C^{*}_{\lambda}(\bZ),\tau_{\bZ})$ for $\tau\in K$.
Assume, for the sake of contradiction, that we may find  $b\in A^{\ell}$ and a $P\in \bC^{*}\ip{T_{1},\cdots,T_{\ell+1}}$ so that 
\[\limsup_{k} \sup_{\tau\in K}|\|P(\pi_{\tau}(b),\pi_{\tau}(u_{k})\|-\|P(\pi_{\tau}(b),v)\||>0.\]
Passing to a subnet, we may find $\tau_{k}\in K$ for $k\in \Xi$ and an $\varepsilon>0$ so that 
\begin{equation}\label{eqn: asymptotic separation}|\|P(\pi_{\tau_{k}}(b),\pi_{\tau_{k}}(u_{k})\|-\|P(\pi_{\tau_{k}}(b),v)\||\geq \varepsilon.
\end{equation}
By the compactness of $K$, we may pass to a further subnet and assume that $\tau_{k}\to \tau$ in the weak$^{*}$-topology. This further implies that $\tau_{k}*\tau_{\bZ}\to \tau*\tau_{\bZ}$ in the weak$^{*}$-topology (here we regard $\tau_{k}*\tau_{\bZ},\tau*\tau_{\bZ}$ as traces on the universal free product $A*_{u}C^{*}_{\lambda}(\bZ)$). Thus by the first part of Proposition~\ref{prop: finitary and small numbers refomrulation}(\ref{prop: finitary and small numbers refomrulation; nets}), 
\[\tau_{k}(Q(a,u_{k}))\to (\tau*\tau_{\bZ})(Q(\pi_{\tau}(a),v))\]
for all $a\in A^{s}$ and all noncommutative $*$-polynomials $Q\in \bC^{*}\ip{T_{1},\cdots,T_{s+1}}$. In particular, \[\mu_{P(b,u_{k})^{*}P(b,u_{k}),\tau_{k}}\to \mu_{P(\pi_{\tau}(b),v)^{*}P(\pi_{\tau}(b),v),\tau*\tau_{\bZ}}, \]
and so 
\begin{equation}\label{eqn:liminf bound}\|P(\pi_{\tau}(b),v)\|\leq \liminf_{k} \|P(\pi_{\tau_{k}(b)},\pi_{\tau_{k}}(u_{k}))\|.
\end{equation}

Since $(A,\bE,K)$ is a continuous tracial $C^{*}$-bundle, the maps $\chi\mapsto \|Q(\pi_{\chi}(a))\|$ and $\chi\mapsto \chi(Q(a))$ are continuous functions of $\chi\in K$ for all $a\in A^{s}$ and all $Q\in \bC^{*}\ip{T_{1},\cdots,T_{s+1}}$. Hence by \cite{Skoufranis, PisierStrongConv} it follows that $\chi \mapsto \|P(\pi_{\chi}(a),v)\|$ is continuous on $K$. Thus $U=\{\chi\in V:\|P(\pi_{\chi}(b),v)\|+\varepsilon/2>\|P(\pi_{\tau}(b),v)\|\}$
is an open neighborhood of $\tau$.  Choose a compact neighborhood of $V$ of $\tau$ with $V\subseteq U$, and let $f\in C(K)$ with $1_{V}\leq f\leq 1_{U}$.
Then for all sufficiently large $k$, we have that $f(\tau_{k})=1$, since $\tau_{k}\to \tau$ and $f=1$ in a neighborhood of $\tau$. Because $u_{k}$ satisfies the conditions of Proposition \ref{prop: finitary and small numbers refomrulation}(\ref{prop: finitary and small numbers refomrulation; nets}), we have
\begin{align*}\limsup_{k}\|P(\pi_{\tau_{k}}(b),\pi_{\tau_{k}}(u_{k})\|\leq \lim \sup_{\chi\in K}|f(\chi)|\|P(\pi_{\chi}(b),\pi_{\chi}(u_{k}))\|&=\sup_{\chi\in K}|f(\chi)|\|P(\pi_{\chi}(b),v)\|\\
&\leq\varepsilon/2+\|P(\pi_{\tau}(b),v)\|,
\end{align*}
where throughout we use that $f\in C(K)\subseteq A$ satisfies $\pi_{\tau}(f)=f(\tau)$ and where
the last inequality follows as $f\leq 1_{U}$. The above inequality combined with (\ref{eqn:liminf bound}) contradicts (\ref{eqn: asymptotic separation}).
\end{proof}

We show later (see Theorem \ref{cor: bundle cor}(\ref{item: center-valued trace}) that if $(A,K)$ is selfless, then we have a unique identification $\phi\colon C(K)\to Z(A)$ with $\tau(\phi(f))=f(\tau)$ for all $f\in C(K)$, and that there is a faithful, tracial conditional expectation $\bE\colon A\to C(K)$ given by $\bE(a)(\tau)=\tau(a)$. So the main extra hypothesis needed in Proposition \ref{prop: Bundle uniform selfless} to guarantee that selfless and uniform selfless coincide is that $\tau\mapsto \|\pi_{\tau}(a)\|$ is continuous for all $a\in A$.

We use the uniform free product construction defined above to give a permanence property of uniform selflessness, analogous to \cite[Theorem 4.2]{robert2023selfless}. 

\begin{prop}\label{prop: unif seflessness closed under free prod}
 Suppose $(A_1, K_1)$ and $(A_2, K_2)$ are unital $C^{*}$-algebras with faithful weak $^{*}$-compact families of traces. If $(A_{1},K_{1})$ is uniformly selfless, then so is $(A_{1},K_{1})*(A_{2},K_{2})$.    
\end{prop}

\begin{proof}
Fix $b_{i}\in A_{i}^{\ell_{i}},i=1,2$, $\varepsilon>0$,and  finite $F\subseteq \bC^{*}\ip{T_{1},\cdots,T_{\ell_{1}+\ell_{2}+1}}$. Set $R=1+\max(\|b_{1}\|,\|b_{2}\|)$. By  \cite[Theorem 1.1]{hayes2026jointuniformcontinuityreduced}, we may find a $\delta>0$ and finite $E_{1}\subseteq \bC^{*}\ip{T_{1},\cdots,T_{\ell_{1}+1}},E_{2}\subseteq \bC^{*}\ip{T_{1},\cdots,T_{\ell_{2}}}$ so that if $(B_{j},\tau_{j}),(B_{j}',\tau_{j}'),j=1,2$ are two pairs of tracial $C^{*}$-probability spaces and $x_{1}\in(R\Ball(B_{1}))^{\ell_{1}+1},x_{1}'\in (R\Ball(B_{1}'))^{\ell_{1}+2},$ $x_{2}\in (R\Ball(B_{2}))^{\ell_{2}},x_{2}'\in (R\Ball(B_{2}'))^{\ell_{2}'}$ have
\[\max_{P\in E_{1}}(|\tau_{1}(P(x_{1}))-\tau_{1}'(P(x_{1}'))|,|\|P(x_{1})\|-\|P(x_{1}')\||)<\delta,\]
\[\max_{P\in E_{2}}(|\tau_{2}(P(x_{2}))-\tau_{2}'(P(x_{2}'))|,|\|P(x_{2})\|-\|P(x_{2}')\||)<\delta,\]
then
\[\max_{Q\in F}(|(\tau_{1}*\tau_{2})(Q(x_{1},x_{2}))-(\tau_{1}'*\tau_{2}')(Q(x_{1},x_{2}))|,|\|Q(x_{1},x_{2})\|_{B_{1}*B_{2}}-\|Q(x_{1},x_{2})\|_{B_{1}'*B_{2}'}|)<\varepsilon.\]
By the uniform selflessness of $(A_{1},K_{1})$, we may choose $u\in \cU(A)$ so that 
\[\sup_{\tau\in K,P\in E_{1}}|\tau(P(b_{1},u))-(\tau*\tau_{\bZ})(P(\pi_{\tau}(b_{1}),v))|<\delta,\]
\[\sup_{\tau\in K,P\in E_{1}}|\|P(\pi_{\tau}(b_{1}),\pi_{\tau}(u))\|-\|P(\pi_{\tau}(b_{1}),v))\|_{\pi_{\tau}(A)*C^{*}_{\lambda}(\bZ)}|<\delta,\]
where $v$ is the generator of $C^{*}_{\lambda}(\bZ)$ in $\pi_{\tau}(A)*C^{*}_{\lambda}(\bZ).$ Our choice of $E_{1},E_{2},\delta$ then imply that 
\[\sup_{Q\in F,\tau_{1}\in K_{1},\tau_{2}\in K_{2}}|(\tau_{1}*\tau_{2})(Q(b_{1},u,b_{2}))-(\tau_{1}*\tau_{\bZ}*\tau_{2})(Q(\pi_{\tau_{1}}(b_{1}),v,\pi_{\tau_{2}}(x_{2})))|<\varepsilon,\]
\[\sup_{Q\in F,\tau_{1}\in K_{1},\tau_{2}\in K_{2}}|\|Q(\pi_{\tau_{1}}(b_{1}),\pi_{\tau_{1}}(u),\pi_{\tau_{2}}(b_{2}))\|_{\pi_{\tau_{1}}(A_{1})*\pi_{\tau_{2}}(A_{2})}-\|Q(\pi_{\tau_{1}}(b_{1}),v,\pi_{\tau}(b_{2}))\|_{\pi_{\tau}(A_{1})*C^{*}_{\lambda}(\bZ)*\pi_{\tau_{2}}(A_{2})}|<\varepsilon.\]
We now conclude using the canonical isomorphism $\pi_{\tau}(A_{1})*C^{*}_{\lambda}(\bZ)*\pi_{\tau_{2}}(A_{2})\cong \pi_{\tau}(A_{1})*\pi_{\tau_{2}}(A_{2})*C^{*}_{\lambda}(\bZ).$
\end{proof}

\subsection{Toeplitz algebras}\label{subsec: toepltiz}
Let $A$ be a unital $C^*$-algebra and $K \subseteq \cT(A)$ a weak$^*$-compact and faithful.  Let $H_\tau$ be the GNS Hilbert space for $\tau\in K$. Let $F_\tau$ be the Fock space of $H_\tau$. 
Let $\mathcal T$ denote the Toeplitz algebra, generated by an isometry $T$, and let $\Omega$ be the vacuum state on $\cT$ (i.e., the unique state satisfying $\Omega(T^{k}(T^{*})^{m})=0$ if $k,m\geq 0$ and $k+m\geq 1$).
Note $B:= (A,K)\ast (\mathcal{T},\Omega)$ is represented faithfully on $H:= \bigoplus_{\tau\in K} F_\tau$. Indeed, $A$ acts diagonally via the individual GNS representations, and the generating isometry $T\in \mathcal{T}$ acts by $\oplus_{\tau\in K} T_\tau$, the direct sum of each canonical creation operators. The norms agree as, by definition, the norm on $B$ is the supremum of the individual free product norms.

We will now set up the technology to use Toeplitz-Pimsner algebras from \cite{PimsnerToep} in this setting. 

\begin{lem}\label{lem: free product= toeplitz}
    Let $A$ be a unital $C^*$-algebra, let $\mathbb{E}\colon A\to Z(A)$ be a faithful center-valued trace, and let $K:=\{\chi\circ \mathbb{E}\}_{\chi\in \operatorname{Spec}(Z(A))}$. Then
    \[(A,K)\ast (\mathcal{T},\Omega)\cong  \langle A,T: T^*aT=\mathbb{E}(a)\rangle\cong (A,\mathbb{E})\ast_{C(K)} (\mathcal{T}\otimes C(K), \Omega\otimes \operatorname{id}).\]
    In particular, by restricting to the algebra generated by $A$ and $T+T^*$ in each of these, we get
    \[(A,K)\ast (\mathcal{C},\tau_\mathcal{C})\cong (A,\mathbb{E})\otimes_{Z(A)} (Z(A)\otimes \mathcal{C}, \id \otimes \tau_\mathcal{C}).\]
    Moreover, if $\tilde{\mathbb{E}}\colon (A,K)\ast (\mathcal{T},\Omega) \to Z(A)$ satisfies $\tilde{\mathbb{E}}|_A = \mathbb{E}$ and $\tilde{\mathbb{E}}(aTT^*a)=0$ for each $a\in A$, then $\tilde{\mathbb{E}}$ is the amalgamated free product expectation.
\end{lem}
\begin{proof}
    The second algebra is the Toeplitz-Pimsner algebra of the expectation $\mathbb{E}$, so we will denote it by $\mathcal{T}(\mathbb{E})$. This $C^*$-algebra is known to be isomorphic to the third algebra; see, for example, \cite[Theorem 2.2]{gao2026newsourcepurelyfinite}
    Let $T\in \mathcal{T}$ be the creation operator; then we have $T^*aT$ act on $(\xi_\tau)\in \bigoplus \mathcal{F}_\tau$ by sending it to $(\tau(a)\xi_\tau)$. So $T^*aT=\mathbb{E}(a)$, and we get a map $\mathcal{T}(\mathbb{E})\to (A,T)\ast (\mathcal{T},\Omega)$.

    We now need to prove faithfulness, which we will obtain from an application of the gauge invariant uniqueness theorem. Let $P$ be the projection onto $\bigoplus H_\tau$; then $PxP \in \bigoplus_\tau \pi_\tau(A)''$, which in particular contains $A$. But now for $a\in A$, we have $PTaT^*P = 0$, as this is true for each individual reduced free product. Hence, we have $A\cap \overline{\Span}(aTbT^*c)=0$. Note also there is a Gauge action that acts only on the $\mathcal{T}$ part. so the gauge invariant uniqueness theorem applies.

    The gauge invariant uniqueness theorem also implies (see \cite[Theorem 4.6.6(2)]{BrownOzawa2008}) that there is a unique conditional expectation $\mathbb{E}_{A}\colon \cT(\mathbb{E})\to A$ satisfying that we have for all integers $k,\ell\geq 0$ with $k+\ell\geq 1$ and for all $a,b,c\in A$, $x_{1},\cdots,x_{k}\in A$, and $y_{1},\cdots,y_{\ell}\in A$,
    \begin{equation}\label{eqn: uniqueness characterization}\mathbb{E}(aTx_{1}Tx_{2}T\cdots x_{\ell}TbT^{*}y_{1}T^{*}y_{2}\cdots T^{*}y_{k}T^{*}c)=0.
    \end{equation}
We then obtain a conditional expectation $\bE_{C(K)}\colon \cT(\mathbb E)\to C(K)$ by $\bE_{C(K)}=\bE\circ \bE_{A}$. By another application of \cite[Theorem 4.6.6(2)]{BrownOzawa2008}, we may characterize $\bE_{C(K)}$ as the unique conditional expectation $\cT(\mathbb E)\to C(K)$ satisfying (\ref{eqn: uniqueness characterization}) and with $\bE_{C(K)}|_{A}=\bE$.

Let $\widetilde{\mathbb{E}}$ be any conditional expectation with $\widetilde{\mathbb{E}}(aTT^{*}a^{*})=0$ for all $a\in A$ and with $\widetilde{\bE}|_{A}=\bE$. We show that it satisfies the above.  Fix $a, b, c, x_{i}, y_{j} \in A$ as above. Since $\widetilde{\mathbb{E}}(t^{*})=\widetilde{\mathbb{E}}(t)^{*}$ for all $t$ and $k+\ell\geq 1$, we may assume that $k\geq 1$. Then, using the Kadison-Schwarz inequality:
\[\|\widetilde{\mathbb{E}}(aTx_{1}Tx_{2}T\cdots x_{\ell}TbT^{*}y_{1}T^{*}y_{2}\cdots T^{*}y_{k}T^{*}c)\|\leq \]\[\|\widetilde{\mathbb{E}}(aTT^{*}a^{*})\|^{1/2}\|\widetilde{\mathbb{E}}(|x_{1}T\cdots x_{\ell}TbT^{*}y_{1}T^{*}y_{2}\cdots T^{*}y_{k}T^{*}c|^{2})\|^{1/2}=0.\]

To show that $\widetilde{\mathbb{E}}$ agrees with the amalgamated free product expectation, by the above uniqueness, it suffices to show that if $\mathbb{E}'$ is the amalgamated free product expectation, then $\mathbb{E}'|_{A}=\bE$ and  $\mathbb{E}'(aTT^*a)=0$ for all $a\in A$. That $\bE'|_{A}=\bE$ is true by definition.
The other condition is direct: let $a^{o}=a-\mathbb{E}(a)$, then
\[aTT^{*}a=a^{o}TT^{*}\mathbb{E}(a)+\mathbb{E}(a)TT^{*}a^{o}+\mathbb{E}(a)TT^{*}\mathbb{E}(a)+a^{o}TT^{*}a^{o}.\]
Since $TT^{*}$ has state $0$, all of these have expectation zero from the definition of the amalgamated free product expectation. 
\end{proof}

Using this we can see:
\begin{lem}\label{lem: Free product= AFP}
    Let $A_1$ and $A_2$ be $C^*$-algebras with faithful center-valued traces 
    $\mathbb{E}_i:A_i\to Z(A_i)$, and define $K_i= \{\chi\circ\mathbb{E}_i\}_{\chi\in \operatorname{Spec}(Z(A_i))}$. Then
    \[(A_1,K_1)\ast (A_2,K_2) \cong (A_1\otimes Z(A_2), \mathbb{E}_1\otimes \operatorname{id})\ast_{Z(A_1)\otimes Z(A_2)} (Z(A_1)\otimes A_2, \operatorname{id}\otimes \mathbb{E}_2)\]
    preserving the copies of $A_1, A_2$ and the center-valued trace onto $Z(A_1)\otimes Z(A_2)$.
\end{lem}
\begin{proof}
    First, let $B:= A_1\otimes A_2$ and $\mathbb{E}_B\colon B\to Z(A_1)\otimes Z(A_2)$ be the tensor expectation. We will look at 
    \[\mathcal{T}(\mathbb{E}_B)\cong (B,\mathbb{E}_B)\ast_{Z(A_1)\otimes Z(A_2)} (Z(A_1)\otimes Z(A_2)\otimes  \mathcal{T}, \operatorname{id}\otimes \Omega).\] By Lemma~\ref{lem: free product= toeplitz}, this is isomorphic to $(B,K_1\times K_2)\ast (\mathcal{T},\Omega)$. Let $u\in C^*(T+T^*)\subseteq \mathcal{T}(\mathbb{E}_B)$ be a Haar unitary; then $A_1$ and $uA_2u^*$ generate a copy of the desired amalgamated free product. On the other hand, its image inside $(B,K_1\times K_2)\ast (\mathcal{T},\Omega)$ will be $(A_1,K_1)\ast (A_2,K_2)$. Indeed, for a polynomial $P$, elements $x_1\dots x_n\in A_1$ and $y_1\dots y_m\in A_2$, we have
    \[\begin{aligned}
    &\norm{P(x_1\dots x_n, uy_1u^*\dots uy_mu^*)}_{(B,K_1\times K_2)\ast (\mathcal{T},\Omega)} \\&= \sup_{\tau,\tau'} \norm{P(\pi_\tau(x_1)\dots \pi_\tau(x_n),u\pi_{\tau'}(y_1)u^*\dots u\pi_{\tau'}(y_1)u^*}_{(\pi_{\tau\otimes \tau'}(B). \tau\otimes \tau') \ast (\mathcal{T},\Omega)}\\
   & = \sup_{\tau,\tau'} \norm{P(\pi_\tau(x_1)\dots \pi_\tau(x_n),\pi_{\tau'}(y_1)\dots \pi_{\tau'}(y_1)}_{(\pi_\tau(A_1),\tau)\ast (\pi_{\tau'}(A_2),\tau')}\\
   & =\norm{P(x_1\dots y_m)}_{(A_1,K_1)\ast (A_2,K_2)}
    \end{aligned}\]
    So the image of $(A_1\otimes Z(A_2))\ast_{Z(A_1)\otimes Z(A_2)} (Z(A_1)\otimes A_2)$ is $(A_1,K_1)\ast (A_2,K_2)$, proving the lemma.
\end{proof}
These prove our notions agree with the notion of selflessness of the center-valued trace in the sense of \cite{gao2026selflessccorrespondencesoperatorvalued}:
\begin{defn}\label{rem: GJKERP}
    We say a ucp map $\phi:A\to A$ is selfless if the algebra $\mathcal{S}(\phi):= C^*(A,T+T^*)\subseteq \mathcal{T}(\phi)$ has an embedding into $A_\mathcal{U}$ that preserves the diagonal, and $\phi_\mathcal{U}$ restricts to the canonical extension of $\phi$ on $\mathcal{S}(\phi)$.
\end{defn}

So we can now prove a version of Ozawa's criterion for complete selflessness \cite{ozawa2025proximalityselflessnessgroupcalgebras} (cf.\ \cite[Proposition 5.8]{gao2026selflessccorrespondencesoperatorvalued}):
\begin{thm}\label{thm: PHP multiple traces}
    Let $A$ be a unital $C^*$-algebra with a faithful center-valued trace $\mathbb{E}:A\to Z(A)$. Let $B\supset A$ be a unital $C^*$-algebra and suppose there is an isometry $T=(T_n)\in B_\mathcal{U}$ with $T^*aT=\mathbb{E}(a)$ for each $a\in A$ . Also, suppose $\mathbb{E}$ extends to an expectation $\widetilde{\mathbb{E}}:B\to Z(A)$ with $\widetilde{\mathbb{E}}^{\cU}(aTT^*a^*)=0$. Let $K:=\{\chi\circ \mathbb{E}\}_{\chi\in \operatorname{Spec}(Z(A))}$. Then 
    there is a diagonal preserving embedding
    \[(A,K)\ast (C_\lambda^*(\mathbb{Z}),\tau_{\bZ})\to C^*(A, T+T^*) \subseteq B_\mathcal U.\]
    In particular, if $T+T^*\in A_\mathcal{U}$, then
    $(A,K)$ is selfless.
\end{thm}
\begin{proof}
    By Lemma~\ref{lem: free product= toeplitz}, we immediately get a map from \[(A,K)*(\mathcal{T},\Omega)\cong \mathcal{T}(\mathbb{E})\to B_\mathcal{U}\]
 that sends $(A,K)*(\mathcal{C},\tau_\mathcal{C})$ into $C^*(A_\mathcal{U},T+T^*)$, all while preserving the diagonal. Note that the semicircular actually lands in $C^*(T_n+T_n^*)_\mathcal{U}$. We also get that $\mathbb{E}^\mathcal{U}|_{(A,K)*(\mathcal{T},\Omega)}$ is the canonical expectation $(A,K)*(\mathcal{T},\Omega)\to C(K)$. This, in particular, implies that each trace $(\tau_n)$ restricts as $(\lim_\mathcal{U} \tau_n)\ast \Omega)$, i.e., weak convergence. This gives us a trace preserving map from $(A,K)\ast (\mathcal{C},\tau_\mathcal{C})$ to the tracial ultraproduct $(A,K)^\mathcal{U}$. Since the norm of an element in the latter algebra is at most the norm in $(A,K)_\mathcal{U}$, injectivity follows.    
\end{proof}
We recall the free exactness of Pisier \cite{PisierStrongConv} (also a corollary of Toeplitz exactness \cite{gao2026toeplitz}):
\begin{thm}\cite[Remark 3.3, Corollary 1.2]{gao2026toeplitz}
    Let $I$ be some index set, let $\mathcal U$ be a free ultrafilter on $\mathbb N$, and let $A_i^k$ be a unital $C^*$-algebra for each $i \in I$ and $k \in \mathbb N \cup \{\infty\}$. Let $D^k\subseteq A_i^k$ be a common unital $C^*$-subalgebra with expectation $\mathbb{E}_i^k$ $i\in I,\, k\in \mathbb{N}\cup \{\infty\}$ . Suppose for each $i \in I$, we have a unital $^*$-homomorphism
    \[\pi_i\colon  A^\infty_i \to \prod_{k \to \mathcal U} A_i^k\]
    such that
    \begin{enumerate}
        \item for each $a\in A^\infty_i$, if $\pi_i(a)= (a^k)$, then $\pi_i(\mathbb{E}_i^\infty(a)) = (\mathbb{E}_i^k(a^k))$, and
        \item for $d\in D^\infty$ and $i_1,i_2\in I$, we have $\pi_{i_1}(d_{i_1})=\pi_{i_2}(d_{i_2})$.
    \end{enumerate}
    Then there is a unital $^*$-homomorphism
    \[\pi\colon \bigast_{ D} (A_i^\infty,E_i^\infty) \to \prod_\mathcal{U} \bigast_{D}(A_i^k,E_i^k)\] extending the $\pi_i$ and satisfying that if $\pi(x)=(x^k)$, then $\mathbb{E}^\infty(\pi(x))= (\mathbb{E}^k(x^k))$ and . Here $\mathbb{E}^k$ is the conditional expectation from $\bigast_{i\in I}A_i^k$ onto $D^{k}$.
\end{thm}

This immediately gives the following example, parallel to Proposition \ref{prop: unif seflessness closed under free prod} and \cite[Theorem 4.2]{robert2023selfless}.
\begin{thm}\label{free product of selfless and arbritary thing}
    Let $A$ be unital $C^*$-algebras, let $K_A \subseteq \cT(A)$ be weak$^*$-compact and faithful, and assume $(A, K_A)$ is selfless.  Further, let $B$ be a unital $C^*$-algebra with a faithful center-valued trace $\mathbb E_B \colon B \rightarrow Z(B)$ and define $K_B := \{\chi \circ \mathbb E_B \}_{\chi \in \mathrm{Spec}(B)}$.  Then $(A,K_A)\ast (B,K_B)$ is selfless. In particular, there is an embedding
    \[(A,K_{A})\ast (C_{\lambda}^*(\mathbb{F}_\infty),\tau_\mathbb{F_\infty})\to (A,K_{A})_\mathcal{U}\]
    preserving the diagonal.
\end{thm}

\begin{proof}
    We will repeatedly identify tracial free products with amalgamated free products by Lemma \ref{lem: Free product= AFP}. We will prove later in Theorem \ref{cor: bundle cor}(\ref{item: center-valued trace}) that since $A$ is selfless, there is a faithful center-valued trace $\mathbb{E}_A: A\to Z(A)\cong C(K_A)$. Note that the proof of Theorem \ref{cor: bundle cor}(\ref{item: center-valued trace}) only uses Dixmier averaging, which is proven directly from definition of selfless without requiring anything in this subsection.
    
    Take the map \[\pi_1 : Z(B)\otimes((A,\mathbb{E}_A)\ast_{C(K_{A})} (C(K_{A})\otimes C_\lambda^*(\mathbb{Z}), \operatorname{id}\otimes \tau_\mathbb{Z}))\cong Z(B)\otimes((A,K_A)\ast (C_\lambda^*(\mathbb{Z}),\tau_\mathbb{Z})\to (Z(B)\otimes (A,K_A))_\mathcal{U}\]
    and the diagonal map $\pi_2: B \otimes C(K_{A})\to (B\otimes C(K_{A}))_\mathcal{U}$.
    Note this clearly satisfies the conditions of Toeplitz exactness above as selflessness preserves expectation of $(A,\mathbb{E}_A)\ast_{C(K_{A})} (C(K_{A})\otimes C_\lambda^*(\mathbb{Z}), \operatorname{id}\otimes \tau_\mathbb{Z})$ in the ultrapower. Hence we get a map from
    \[((A\ast_{C(K_A)}(C(K_A)\otimes C_\lambda^*(\mathbb{Z})))\otimes Z(B))\ast_{C(K_A)\otimes Z(B)} (C(K_A)\otimes B)\cong (A,K_A)\ast (C_\lambda^*(\mathbb{Z}),\tau_\mathbb{Z})\ast (B,K_B)\]
    into the ultrapower of
    \[(A\otimes Z(B),\mathbb{E}_A\otimes \operatorname{id})\ast_{C(K_A)\otimes Z(B)} (C(K_A)\otimes B, \operatorname{id}\otimes A)\cong (A,K_A)\ast (B,K_B)\]
    preserving expectations. This proves the theorem.

    For the last part, composing the map
    \[(A,K_{A})\ast (C_\lambda^*(\mathbb{Z}),\tau_\mathbb{Z})\to (A,K_{A})\ast (C_{\lambda}^*(\mathbb{F}_2),\tau_\mathbb{F})\to ((A,K_{A})\ast (C_\lambda^*(\mathbb{Z}),\tau_\mathbb{Z}))_\mathcal{V}\]
    we get from selflessness of $(A,K_{A})\ast (C_\lambda^*(\mathbb{Z}),\tau_\mathbb{Z})$ with the map
    \[(A,K_{A})_\mathcal{V}\to ((A,K_{A})\ast (C_\lambda^*(\mathbb{Z}),\tau_\mathbb{Z}))_\mathcal{V}\to (A,K_{A})_{\mathcal{U}\times \mathcal{V}}\]
    coming from the selflessness of $(A,K_{A})$ gives the result.
\end{proof}

Here is an immediate application to the $\mathcal{Z}$-stable case. We use $1$-subexponential $C^*$-algebra in the sense of Pisier \cite{PisierSubExp}, which is a strictly larger class of $C^*$-algebras than exact $C^*$-algebras. Compare with \cite[Theorem 3]{ozawa2025proximalityselflessnessgroupcalgebras}
\begin{thm}\label{Z-stable}
    Let $A$ be a unital $C^*$-algebra, $\mathbb{E}:A\to Z(A)$ a center-valued trace with uniform Dixmier averaging, and also suppose $A$ is $\mathcal{Z}$-stable and 1-subexponential. Then $A$ is selfless with respect to $\{\chi\circ \mathbb{E}: \chi \in \operatorname{Spec}(Z(A))\}$.
\end{thm}
\begin{proof}
    Pick  symmetric subsets $F_n\subseteq U(A)$ with \[\frac{1}{|F_n|}\sum_{u\in F_n}uau^*\to \mathbb{E}(a) \,\forall a\in A.\]
    enumerate each $F_n= \{u_1\dots u_{k_n}\}$. Let
    \[T_n:= \frac{1}{\sqrt{2|F_n|}}\sum_{i\leq |F_n|} (u_i\otimes \lambda_i+u_i^*\otimes \lambda_i^*)\otimes \ell_i \in A\otimes C_{\lambda}^*(\mathbb{F}_\infty)\otimes \mathcal{O}_\infty .\]
    Here $\lambda_i$ are the canonical generators of $C_{\lambda}^*(\mathbb{F}_\infty)$ and $\ell_i$ the generating orthogonal isometries of $\mathcal{O}_\infty$.

    Note that
    \[\begin{aligned}
    \|T_n^*aT_n-\mathbb{E}(a)\| &= \Big\|\frac{1}{2|F_n|}\sum_{i\leq |F_n|} ((u_i^*au_i+u_iau_i^*)\otimes 1\otimes 1 + u_iau_i\otimes (\lambda_i^2+\lambda_i^{2*})\otimes 1)-\mathbb{E}(a)\Big\|\\
    &\leq \frac{1}{|F_n|}\Big(\Big\|\sum_{i\leq |F_n|} (u_i^*au_i-\mathbb{E}(a))\Big\| + \Big\|\sum_{i\leq |F_n|} u_iau_i\otimes \lambda_i^2\Big\|\Big).
    \end{aligned}\]
    The first sum tends to $0$ by Dixmier averaging. The second sum is bounded by $\norm{a}|F_n|^{-1/2}$ by \cite[Proposition 1.1(2)]{HPKhintchine} (see also \cite{Voiculescu1998, JungeKhintchine, KhinRX}). So, in total, this tends to $0$. 

    Let $\Omega$ be the canonical state on $\mathcal{O}_\infty$ coming from its Fock space representation, which satisfies that $\Omega(\ell_i\ell_j^*)=0$. Then for \[\tilde{\mathbb{E}}:=\mathbb{E}\otimes \tau_\mathbb{F}\otimes \Omega: A\otimes C_{\lambda}^*(\mathbb{F}_\infty )\otimes \mathcal{O}_\infty\to A\]
    we have $\tilde{\mathbb{E}}(aT_nT_n^*a^*)=0$ if $a\in A$.

    Finally note that 
    \[T_n^*+T_n =\frac{1}{\sqrt{2|F_n|}}\sum_{i\leq |F_n|} (u_i\otimes \lambda_i+u_i^*\otimes \lambda_i^*)\otimes (\ell_i+\ell_i^*) \in A\otimes C_{\lambda}^*(\mathbb{F}_\infty)\otimes \mathcal{C}_\infty\]
    where we use that $\ell_i+\ell_i^*$ are free semicirculars with respect to $\Omega$. So we get a copy of 
    \[(A,K)\ast (C_\lambda^*(\mathbb{Z}),\tau_\mathbb{Z}) \to (A\otimes C_{\lambda}^*(\mathbb{F}_\infty)\otimes \mathcal{C}_\infty)_\mathcal{U}\]
    preserving the diagonal by Theorem \ref{thm: PHP multiple traces}
    
    Now by \cite[Theorem 4.2]{Ozawa2023Amenability}, we have an embedding $C_{\lambda}^*(\mathbb{F}_\infty)\otimes \mathcal{C}_\infty \to \mathcal{Z}_\mathcal{U'}$. If $A$ were exact, this would give an embedding
    \[A\otimes C_{\lambda}^*(\mathbb{F}_\infty)\otimes \mathcal{C}_\infty \to (A\otimes\mathcal{Z})_\mathcal{U'}.\]
    To get this for the larger class of 1-subexponential, random matrix theory is needed. Essentially, the embedding of $\mathcal{C}_\infty \to \mathcal{Z}_\mathcal{U}$ is using random matrices and going through the embedding $\mathcal{C}_\infty\to \prod_\mathcal{U} M_n(\mathbb{C})$. Using the observation that $\mathcal{C}_\infty\otimes A\to \prod_\mathcal{U} (M_n(\mathbb{C})\otimes A)$ holds for 1-subexponential $C^*$-algebras due to the fast convergence of Gaussian matrices \cite[Corollary 1.2]{chen2024newapproachstrongconvergence}.
    
    We also have a diagonal preserving embedding $A\otimes \mathcal{Z}\to A_\mathcal{U''}$ by the definition of $\mathcal{Z}$-stability. Hence by combining all of these, we get a unital $^*$-homomorphism
    \[(A,K)\ast (C_\lambda^*(\mathbb{Z}),\tau_\mathbb{Z}) \to A_{\mathcal{U}\times \mathcal{U}'\times \mathcal{U}''} \]
    preserving traces and extending the diagonal embedding.
    \end{proof}

\section{Examples} \label{sec:examples}

The purpose of this section is to provide many naturally occurring examples of selflessness with respect to multiple traces. In Section \ref{subsec: cont bund}, we prove uniform selflessness for some continuous $C^*$-bundles with monotracial selfless fibers. In Section \ref{subsec: toepltiz}, we develop some Toeplitz machinery, \`a la Ozawa \cite{ozawa2025proximalityselflessnessgroupcalgebras}, but adapted to our setting, and use it to extend some known results. More concretely, in Section \ref{subsec: central ext}, we use the Toeplitz machinery to prove that the reduced group $C^*$-algebras associated with certain central extensions of groups are selfless. In Section \ref{subsec: AFP}, we use Toeplitz machinery to prove that certain amalgamated free products of abstract $C^*$-algebras are selfless. In Section \ref{sec: flexible construction}, we give a flexible family of examples of uniform selfless algebras to test our theory against.
\subsection{Continuous $C^*$-bundles}\label{subsec: cont bund}
Recently, it was proven that $C(X)\otimes A$ is pure when $X$ is compact and $A$ is simple and pure \cite{SethVilalta2026}. This result was reproven in \cite{GouldRobert2026}, under the extra assumptions that $A$ is also infinite dimensional, monotracial, and has strict comparison with respect to its unique trace. We give yet another proof:
\begin{thm}\label{thm: trivial bundles}
    Let $A$ be a unital $C^*$-algebra with a unique trace $\tau$ and such that $(A,\tau)$ is selfless, and let $X$ be a compact Hausdorff space. Then the inclusion $(A, \{\tau\})\subseteq (C(X)\otimes A, \{\delta_x\otimes \tau\}_{x\in X})$ is selfless. Furthermore, $(C(X)\otimes A, \{\delta_x\otimes \tau\}_{x\in X})$ is uniformly selfless.
\end{thm}
\begin{proof}
    Note that $C(X)$ and the image of $A*_{\text{alg}}C^{*}_{\lambda}(\bZ)$ commute in $(C(X)\otimes A,\{\delta_{x}\otimes\tau\})*(C^{*}_{\lambda}(\bZ),\tau_{\bZ})$ (indeed this is true for each GNS representation defining the uniform free product). So we may regard $(C(X)\otimes A,\{\delta_{x}\otimes\tau\})*(C^{*}_{\lambda}(\bZ),\tau_{\bZ})$ as a separation/completion of $C(X)\otimes_{\text{alg}}A*_{\text{alg}}C^{*}_{\lambda}(\bZ)$. Further, for $f_{1},\cdots,f_{n}\in C(X)$ and $x_{1},\cdots,x_{n}\in A*_{\text{alg}}C^{*}_{\lambda}(\bZ)$, we have 
    \[\Big\|\sum_{j=1}^{n}f_{j}\otimes x_{j}\Big\|_{\{\delta_{x}\otimes \tau\}_{x\in K}*\{\tau_{\bZ}\}}=\sup_{p\in X}\Big\|\sum_{j=1}^{n}f_{j}(p)x_{j}\Big\|_{(A,\tau)*(C^{*}_{\lambda}(\bZ),\tau_{\bZ})}.\]
    Thus we have a canonical identification
    \[(C(X)\otimes A,\{\delta_{x}\otimes\tau\})*(C^{*}_{\lambda}(\bZ),\tau_{\bZ})\cong C(X)\otimes ((A,\tau)*(C^{*}_{\lambda}(\bZ),\tau_{\bZ}).\]
    
    Hence, by tensoring $C(X)$ with the diagonal-preserving embedding $(A,\tau)\ast (C_\lambda^*(\mathbb{Z}),\tau_\mathbb{Z})\to A_\mathcal{U}$, we obtain selflessness. We can upgrade to uniform selflessness by Proposition \ref{prop: Bundle uniform selfless}. Also, note that the Haar unitary is $1\otimes u$, which belongs to $1\otimes A$, so the inclusion $(A, \{\tau\})\subseteq (C(X)\otimes A, \{\delta_x\otimes \tau\}_{x\in X})$ is selfless, as desired.
\end{proof}
\begin{thm}\label{thm: locally trivial}
    Let $A$ be a unital $C^*$-algebra with unique trace $\tau$ such that $(A,\tau)$ is selfless, and let $B$ a locally trivial continuous $C^*$-bundle over a compact Hausdorff space $X$ with fibers isomorphic to $A$. Let $q_x:B\to A_x$ be the fiber quotient maps. Then $(B, \{\tau\circ q_x\})$ is uniformly selfless.
\end{thm}

\begin{proof}
   We may write $X=V_1\cup\dots \cup V_n$ for open sets $V_i$ with isomorphisms $\pi_i: C_0(V_i)\otimes A\to B|_{V_i} $.

   Let $f_i$ be a partition of unity subordinate to $\{V_i\}$. 
   Consider the following diagram:
\[\begin{tikzcd}
	{(C_0(V_i)\otimes A)_{\mathcal{V}}} & {(B|_{V_i})_\mathcal{V}} \\
	{C_0(V_i)\otimes((A,\tau)^{\ast n})} \\
	{C_0(V_i)\otimes A} & {B|_{V_i}}
	\arrow["{\pi_i^\mathcal{V}}", from=1-1, to=1-2]
	\arrow["\Theta"', from=2-1, to=1-1]
	\arrow["{\operatorname{id}\otimes\iota_i}"', from=3-1, to=2-1]
	\arrow["{\pi_i}", from=3-1, to=3-2]
	\arrow[from=3-2, to=1-2]
\end{tikzcd}\]
Here $\iota_i$ is the $i$th factor inclusion of $A$ into $(A,\tau)^{*n}$, and $\Theta$ is a fixed map $(A,\tau)^{*n}\to A_\mathcal{V}$ that preserves the first factor embedding (which we know exists due to selflessness of $A$). Now let $S\in A_\mathcal{U}$ be a semicircular free from the diagonal copy of $A$. Define
\[s:= \sum_{i\leq n}\sqrt{f_i} (\pi_i^\mathcal{V}\circ \Theta\circ (\id \otimes \iota_i))^\mathcal{U}(1\otimes S)\]
Note that fiberwise, $s$ is the weighted sum of free semicirculars free from the fiber copy of $A$ with coefficients squared adding to 1, which makes it a semicircular free from the copy of $A$. This proves selflessness. As before, we can upgrade to uniform selflessness by Proposition \ref{prop: Bundle uniform selfless}.
\end{proof}

The main trick in the above theorem was putting two semicirculars in free position to each other. We will repeat this to prove results about bundles of selfless algebras over a finite dimensional base.

We need the following lemma.
\begin{lem}\label{lem: induction on [0,1]}
Let $K$ be a compact Hausdorff space and $K_t\subset K$ be a (possibly empty) closed subspace for each $t\in [0,1]$. Suppose $A$ is a continuous $C^{*}$-bundle over $[0,1]$, and that for each $t\in [0,1]$, we have $A_{t}$ is a continuous tracial $C^{*}$-bundle over $K_t$ with center-valued trace $\bE_{t}\colon A_{t}\to C(K_t)$ when $K_t$ is non-empty, and $0$ otherwise. Let
\[K' := \{ (t,k)\in [0,1]\times K: k\in K_t\}.\]
Assume further that $K'$ is compact and that for every $a\in A$, the map $(t,x)\in K'\mapsto \|\pi_{\delta_{x}\circ \bE_{t}\circ q_{t}}(a)\|$ is continuous and that $(A_{t},\{\delta_{x}\circ \bE_{t}\}_{x\in K_t})$ is uniformly selfless for each $t\in [0,1]$. Then $(A|_{K'},\{\delta_{x}\circ \bE_{t}\circ q_{t}\}_{(t,x)\in K'})$ is selfless. 
\end{lem}
\begin{proof}
For $t\in [0,1],x\in K_t$, set $\tau_{t,x}=\delta_{x}\circ \bE_{t}\circ q_{t}$. 
Fix a semicircular $s$ with mean zero and variance one which is free from $(\pi_{\tau_{t,x}}(A),\tau_{t,x})$ for each $(t,x)\in K'$. Suppose we are given $\varepsilon>0$, $a\in A^{\ell}$ and a finite $F\subseteq \bC^{*}\ip{T_{1},\cdots,T_{\ell+1}}$. Set $R=2+\max_{1\leq i\leq \ell}\|a_{i}\|$.

By compactness of $[0,1]$ and \cite[Theorem 1.1]{hayes2026jointuniformcontinuityreduced}, we may choose a $\delta\in (0,\varepsilon)$, and a finite $E\subseteq \bC^{*}\ip{T_{1},\cdots,T_{\ell+2}}$ so that if 
$(B,\tau_{B})$ is any tracial $C^{*}$-probability space, $b\in (R\Ball(B))^{\ell}$,
$b_{1},b_{2}\in (2\Ball(A)_{s.a.})$, and 
\begin{equation}\label{eqn:traces close semicricular patching} \max_{Q\in E}|\tau_{B}(Q(b,b_{1},b_{2}))-(\tau_{B}*\tau_\mathcal{C}*\tau_\mathcal{C})(Q(a,s_{1},s_{2}))|<\delta,
\end{equation}
\begin{equation}\label{eqn:norms close semicircular patching}
    \max_{Q\in E}|\|\pi_{\tau_{B}}(Q(b,b_{1},b_{2}))\|-\|Q(\pi_{\tau_{B}}(b),s_{1},s_{2})\|_{B*C^{*}(s_{1},s_{2})}|<\delta,
\end{equation}
then setting $b_{\lambda}=\sqrt{1-\lambda}b_{1}+\sqrt{\lambda}b_{2}$ we have:
\[\sup_{P\in F,\lambda\in [0,1]}|\tau_{B}(P(b,b_{\lambda}))-(\tau_{B}*\tau_\mathcal{C})(P(a,s))|<\varepsilon\]
\[\sup_{P\in F,\lambda\in [0,1]}|\|\pi_{\tau_{B}}(P(b,b_{\lambda}))\|-\|P(\pi_{\tau_{B}}(b),s)\|_{B*C^{*}(s)}|<\varepsilon.\]
Applying \cite[Theorem 1.1]{hayes2026jointuniformcontinuityreduced} again, we may find $\kappa\in (0,\delta/2)$ and a finite $G\subseteq \bC^{*}\ip{T_{1},\cdots,T_{\ell+1}}$, so that if $(B,\tau_{B})$ is any tracial $C^{*}$-probability space $b\in (R\Ball(B))^{\ell+1}$ and $x\in 2\Ball(B)_{s.a.}$ with
\[\max_{P\in G}\max(|\tau_{B}(P(b,x))-(\tau_{B}*\tau_\mathcal{C})(P(b,s))|,|\|P(b,x)\|-\|P(b,s_{1})\|_{B*C^{*}(s_{1})}|)<\kappa,\]
then 
\[\max_{Q\in E}|(\tau_{B}*\tau_\mathcal{C}^{*2})(P(b,s_{1},s_{2}))-(\tau_{B}*\tau_\mathcal{C})(P(b,x,s_{2}))|<\delta/2,\]\[\max_{Q\in E}|\|P(b,s_{1},s_{2})\|_{B*C^{*}(s_{1},s_{2})}-\|P(b,x,s_{2})\|_{B*C^{*}(s_{2})}|<\delta/2.\]
where $s_{1},s_{2}$ are freely independent semicirculars with mean zero and variance one and which are free from $(B,\tau_{B})$.

For a $t\in [0,1]$ with $K_t\neq \varnothing$ using selflessness of $A_{t}$, we may find a $s_{t}\in 2\Ball((A_{t})_{s.a.})$ with
\[\sup_{x\in X,P\in G\cup F}|\tau_{x}(Q(a,s_{t}))-(\tau_{x}*\tau_\mathcal{C})(Q(\pi_{\tau_{x}}(q_{t}(a)),s_{1}))|<\kappa,\]\[\sup_{x\in X,P\in G\cup F}|\|Q(\pi_{\tau_{x}}(q_{t}(a)),\pi_{\tau}(s_{t}))\|-\|Q(\pi_{\tau_{x}}(a),s_{1})\|_{\pi_{\tau_{x}}(A_{t})*C^{*}(s_{1})}|<\kappa,\]
where $s_{1},s_{2}$ are freely independent semicirculars with mean zero and variance one and which are free from $(\pi_{\tau_{t,x}}(A),\tau_{t,x})$ for all $(t,x)\in K'$.

Choose a $\widetilde{s}_{t,1}\in (2\Ball(A)_{s.a.})^{2}$ with $q_{t}(\widetilde{s}_{t,1})=s_{t,1}$. By assumptions on $A$ as well as \cite[Theorem 1.1]{hayes2026jointuniformcontinuityreduced} we have that $(t,x)\mapsto \tau_{x}(Q(a,\widetilde{s}_{t,1}))-(\tau_{x}*\tau_\mathcal{C})(Q(\pi_{\tau_{x}}(q_{t}(a)),s_{1}))$ and $(t,x)\mapsto \|Q(\pi_{\tau_{x}}(a),\pi_{\tau}(\widetilde{s}_{t,1}))\|-\|P(\pi_{\tau_{x}}(a),s_{1})\|_{\pi_{\tau_{x}}(A_{t})*C^{*}(s_{1})}$ are uniformly continuous functions. Hence we may choose a neighborhood $U_{t}$ so that 
\[\sup_{x\in X,Q\in G\cup F,r\in U_{t}}|\tau_{r,x}(Q(a,\widetilde{s}_{t,1}))-(\tau_{x}*\tau_\mathcal{C})(Q(\pi_{\tau_{r,x}}(a)),s_{1}))|<\kappa,\]
\[\sup_{x\in X,Q\in G\cup F,r\in U_{t}}|\|Q(\pi_{\tau_{r,x}}(a),\pi_{\tau_{r,x}}(\widetilde{s}_{t,1}))\|-\|Q(\pi_{\tau_{r,x}}(a),s_{1})\|_{\pi_{\tau_{x}}(A_{r})*C^{*}(s_{1})}|<\kappa.\]
If $K_{t'}=\varnothing$ and $t'\in U_t$ for some $t$, then define $U_{t'}:= U_t$. By assumption, the set of $t$ so that $K_t\neq \varnothing$ is compact. Let $t'\not\in \bigcup_t U_t$, then since $[0,1]$ is compact Hausdorf we can find a neighborhood $U_{t'}$ of $t'$ that is disjoint from $\{t: K_t\neq \varnothing\}$. 

Let $\eta>0$ be a Lebesgue number for the cover $
\{U_{t}:t\in [0,1]\}$. Let $0<x_{1}<x_{2}<\cdots<x_{n}=1$ with $x_{i+1}-x_{i}<\frac{\eta}{(2026)!}$. For each $i\in \{1,\cdots,n\}$ choose a $t_{i}$ with $[x_{i-1},x_{i}]\subseteq U_{t_{i}}$. 
When $K_{t_{i}}\neq \varnothing,$ we need to find a free semicircular in the, and we only need to patch when consecutive $K_{t_i}$ have $K_{t_i}\neq \varnothing$. So now we will assume this for all $t_n$, as the general case follows by partitioning into parts where $K_{t_i}\neq \varnothing$ and parts where $K_{t_i}=\varnothing$.

Applying uniform selflessness of $A_{x_{i}}$, we may find an $\widetilde{s}_{x_{i},2}\in 2\Ball(A)_{s.a.}$ so that 
\[\sup_{r\in \{t_{j},t_{j+1}\},x\in X,Q\in E}|\tau_{x_{i},x}(P(a,\widetilde{s}_{r,1},\widetilde{s}_{x_{i},2}))-(\tau_{x_{i},x}*\tau_\mathcal{C})(P(\pi_{\tau_{x_{i},x}}(a),\pi_{\tau_{x_{i},x}}(\widetilde{s}_{r,1}),s_{2}))|<\delta/2 \]
\[\sup_{r\in \{t_{j},t_{j+1}\},x\in X,Q\in E}|\|\pi_{\tau_{x_{i},x}}(P(a,\widetilde{s}_{r,1},\widetilde{s}_{x_{i},2}))\|-\|P(\pi_{\tau_{x_{i},x}}(a),\pi_{\tau_{x_{i},x}}(\widetilde{s}_{r,1}),s_{2})\|_{\pi_{t_{i},x}(A)*C^{*}(s_{2})}|<\delta/2.\]
Again by continuity of the expressions involved, we can find some $0<\gamma<\max_{i}\frac{|x_{i+1}-x_{i}|}{(2026)!}$ so that for all $i=1,\cdots,n$ and all $t\in (x_{i}-\gamma,x_{i}+\gamma)$ we have 
\[\sup_{r\in \{t_{j},t_{j+1}\},x\in X,Q\in E}|\tau_{t,x}(P(a,\widetilde{s}_{r,1},\widetilde{s}_{x_{i},2}))-(\tau_{t,x}*\tau_\mathcal{C})(P(\pi_{\tau_{t,x}}(a),\pi_{\tau_{t,x}}(\widetilde{s}_{r,1}),s_{2})|<\delta/2 \]
\[\sup_{r\in \{t_{j},t_{j+1}\},x\in X,Q\in E}|\|\pi_{\tau_{t,x}}(P(a,\widetilde{s}_{r,1},\widetilde{s}_{x_{i},2}))\|-\|P(\pi_{\tau_{t,x}}(a),\pi_{\tau_{t,x}}(\widetilde{s}_{r,1}),s_{2})\|_{\pi_{t,x}(A)*C^{*}(s_{2})}|<\delta/2.\]
Choose $f_{1}\in C([0,1])$ with $0\leq f_{1}\leq 1$ and $f_{1}=1$ on $[0,x_{1}-\gamma]$, equal to $0$ on $[x_{1},1]$ and positive on $(x_{1}-\gamma,x_{1})$. For $i=2,\cdots,n-1$ choose $f_{i}\in C([0,1])$ with $0\leq f_{i}\leq 1$, $f_{i}=1$ on $[x_{i-1}+\gamma,x_{i}-\gamma]$, $0$ on $[0,x_{i-1}]\cup [x_{i},1]$ and positive on $(x_{i}-\gamma,x_{i})\cup (x_{i-1},x_{i-1}+\gamma)$. Choose $f_{n}\in C([0,1])$ with $0\leq f_{n}\leq 1$ with $f_{n}=1$ on $[x_{n-1}+\gamma,x_{n}]$, zero on $[0,x_{n-1}]$ and positive on $(x_{n-1},x_{n-1}+\gamma)$. 
Finally, for $i=1,\cdots,n-1$ choose $g_{i}\in C([0,1]))_{+}$ with support in $[x_{i}-\gamma,x_{i}+\gamma]$ and so that 
\[f_{i-1}(t)+g_{i}(t)+f_{i}(t)=1 \text{ for all $t\in [x_{i}-\gamma,x_{i}+\gamma]$}\]
(in particular $g_{i}(x_{i}-\gamma)=0=g_{i}(x_{i}+\gamma))$. 
Now consider 
\[\widetilde{s}=\sum_{i=1}^{n}f_{i}^{1/2}\widetilde{s}_{t_{i},1}+\sum_{i=0}^{n-1}g_{i}^{1/2}\widetilde{s}_{t_{i},2}.\]
Then for all $t\in [0,x_{1}-\gamma]\cup \bigcup_{i=2}^{n-1}[x_{i-1}-\gamma,x_{i}-\gamma]\cup [x_{n-1}+\gamma,x_{n}]$
we have $\widetilde{s}_{t}=s_{t_{i},1}$ and $t\in U_{t_{i}}$ so:
\[\sup_{(t,x)\in K'K,P\in F}|\tau_{t,x}(P(a,\widetilde{s}))-(\tau_{t,x}*\tau_\mathcal{C})(P(a,s))|\leq \varepsilon,\]
\[\sup_{x\in K,P\in F}|\|\pi_{\tau_{t,x}}(P(a,\widetilde{s}))\|-\|P(\pi_{\tau_{t,x}}(a),s))\||\leq \varepsilon.\]
If $t\in [x_{i}-\gamma,x_{i}]$, then
\[\widetilde{s}_{t}=\sqrt{f_{i}(t)}q_{t}(\widetilde{s}_{t_{i}1,})+\sqrt{g_{i}(t)}q_{t}(\widetilde{s}_{x_{i},2})\]
and our choices force (\ref{eqn:traces close semicricular patching}), (\ref{eqn:norms close semicircular patching}) to hold with $b=\pi_{\tau_{t,x}}(a),b_{j}=\pi_{\tau_{t,x}}(\widetilde{s}_{t_{i},j})$, and thus we conclude 
\[\sup_{x\in K,P\in F}|\tau_{t,x}(P(a,\widetilde{s}))-(\tau_{t,x}*\tau_\mathcal{C})(P(a,s))|\leq \varepsilon,\]
\[\sup_{x\in K,P\in F}|\|\pi_{\tau_{t,x}}(P(a,\widetilde{s}))\|-\|P(\pi_{\tau_{t,x}}(a),s))\||\leq \varepsilon.\]
When $t\in [t_{i},t_{i}+\gamma]$, then 
\[\widetilde{s}_{t}=\sqrt{f_{i+1}(t)}q_{t}(\widetilde{s}_{t_{i+1},1})+\sqrt{g_{i}(t)}q_{t}(\widetilde{s}_{x_{i},2})\]
and a similar argument to above shows that 
\[\sup_{x\in K,P\in F}|\tau_{t,x}(P(a,\widetilde{s})-(\tau_{t,x}*\tau_\mathcal{C}))(P(a,s))|\leq \varepsilon,\]
\[\sup_{x\in K,P\in F}|\|\pi_{\tau_{t,x}}(P(a,\widetilde{s}))\|-\|P(\pi_{\tau_{t,x}}(a),s))\||\leq \varepsilon.\]
This shows that 
\[\sup_{(t,x)\in K',P\in F}|\tau_{t,x}(P(b,\widetilde{s}))-(\tau_{t,x}*\tau_\mathcal{C})(P(a,s))|\leq \varepsilon,\]
\[\sup_{(t,x)\in K',P\in F}|\|\pi_{\tau_{t,x}}((P(b,\widetilde{s}))\|-\|P(\pi_{\tau_{t,x}}(a),s))\||\leq \varepsilon.\]
completing the proof.
\end{proof}

Compare the above lemma with \cite[Lemmas 4.4 and 4.5]{HirshbergRordamWinter2007}. They proved the analogue of the above lemma for $\mathcal{Z}$-stability, using approximate commutation with a copy of $\mathcal{Z}$. There they patched by putting two copies of $\mathcal{Z}$ coming from different neighborhoods in commuting position with each other, and using that there is a path of homomorphisms $\mathcal{Z}\to \mathcal{Z}\otimes \mathcal{Z}$ where the image transitions from $\mathcal{Z}\otimes 1$ to $1\otimes \mathcal{Z}$. Our free semicircular trick is the analogous technique for freeness. We note checking approximate commutation only asked for certain norms to be small, so actually upper-semicontinuity of the norms (which is automatic) sufficed for them. Approximate freeness requires us to make the difference of two norms small, so we need the stronger condition of $A$ being a continuous bundle. 

We prove the analogue of the main theorem from \cite{HirshbergRordamWinter2007} now:
\begin{thm}\label{thm: finite dim}
    Let $A$ be a continuous $C^*$-bundle over a finite dimensional, compact, metrizable space $K$ with monotracial selfless fibers. Let $q_x:A\to A_x$ be the fiber quotient maps and $\tau_x$ the unique trace on $A_x$.  Then $(A, \{\tau_x\circ q_x\}_{x\in K})$ is uniformly selfless.
\end{thm}
\begin{proof}
    First note that every such $K$ can be realized as a subspace of $[0,1]^{n}$ for some $n$, by \cite[Theorem 50.5]{Munkres}. So we prove by induction on $n$ that the conclusion holds if $K$ is a compact subspace of $[0,1]^{n}$. The above lemma handles the case of $n=1$. Assume the result is true for $n-1$. Suppose $K$ is a compact subspace of $[0,1]^{n}$ and $A$ is as in the theorem statement. For $t\in [0,1]$, let $K_{t}=\{x\in [0,1]^{n-1}:(x,t)\in K\}$. 
    By the inductive hypothesis each $A|_{K_t}$ is uniformly selfless. Now, by Lemma \ref{lem: induction on [0,1]}, we get $A$ is uniformly selfless.
\end{proof}


Note, however, that not all bundles of selfless $C^*$-algebras are selfless:
\begin{ex}
    There is a bundle over $(S^2)^\mathbb{N}$ with fibers isomorphic to $M_{2^\infty}$ that doesn't have strict comparison \cite[Example 4.8]{HirshbergRordamWinter2007}. We will later show that a selfless bundle has strict comparison  (Theorem~\ref{thm: finally we get strict comparsion}), and it follows that this bundle is not selfless. In the context of the above theorem, it is significant to note that $(S^{2})^{\bN}$ is infinite dimensional.
\end{ex}

\subsection{Reduced group $C^*$-algebras of central extensions}\label{subsec: central ext}

Recall that a $2$-cocycle on $G$ is an $H'$-valued map $\omega\colon G\times G\to H'$, where $H'$ is another group, and $\omega$ satisfies \begin{align*}
\omega(y,z)\omega(x,yz)&=\omega(x,y)\omega(xy,z),\\
\omega(x,1)&=\omega(1,y)=1,
\end{align*} 
for all $x,y,z\in G$. Here $1$ denotes both the unit of $G$ and $H'$. The set of all $H'$-valued $2$-cocycles is denoted $Z^2(G,H')$.

Given a $2$-cocycle $\omega \in Z^2(G,\mathbb T)$, we define the reduced twisted group $C^*$-algebra $C_\lambda^*(G,\omega)$ as the closed linear span of the operators $\{\lambda^{\omega}_g \mid g\in G\}\subseteq \mathbb B(\ell^2(G))$, which are defined by their action on the standard orthonormal basis of $\ell^2(G)$ by
$$
\lambda^{\omega}_g\delta_h=\omega(g,h)\delta_{gh}, \quad \quad\text{for all }g,h\in G.
$$
When the cocycle is trivial (i.e., $\omega= 1$), one recovers the reduced group $C^*$-algebra $C_\lambda^*(G)$ of $G$.

Note that when $H\leq G$ is a subgroup, there is a natural injection $C_\lambda^*(H,\omega|_H)\subseteq C_\lambda^*(G,\omega)$. Furthermore, there is a conditional expectation $\mathbb{E}_{H} \colon C_{\lambda}^*(G,\omega)\to C_{\lambda}^*(H,\omega|_{H})$ defined by
    \[\mathbb{E}_{H}(\lambda_g^\omega):= \begin{cases}\lambda_g^\omega, & g\in H,\\ 0,&\text{otherwise.}\end{cases}.\]

We wish to dynamically decompose reduced twisted group $C^*$-algebras, so it is convenient to introduce \emph{(reduced) twisted crossed products}. Indeed, we consider a twisted action of $G$ on a unital $C^*$-algebra $A$, which is nothing more than a pair $(\alpha, \frak{u})$ consisting of maps $\alpha \colon G \to \mathrm{Aut}(A)$ and $\frak{u} \colon G \times G \to {U}(A)$ satisfying
\[
\alpha_1 = \operatorname{id}_A, \qquad \alpha_s \circ \alpha_t = \operatorname{Ad}(\frak{u}_{s,t}) \circ \alpha_{st}
\]
and
\[
\frak{u}_{s,1} = \frak{u}_{1,s} = 1, \qquad \alpha_r(\frak{u}_{s,t}) \frak{u}_{r,st} = \frak{u}_{r,s} \frak{u}_{rs,t}
\]
for all $r, s, t \in G$. 

Given a twisted action as above, we can form the crossed product $A\rtimes_{\alpha, \mathfrak{u},r} G$, which is generated by an isomorphic copy of $A$ and unitaries $\lambda_g^{\frak{u}}$ satisfying 
\[
\lambda_g^{\frak{u}} a (\lambda_g^{\frak{u}})^* = \alpha_g(a), \qquad \lambda_g^{\frak{u}}\lambda_h^{\frak{u}}= \frak{u}_{g,h}\lambda_{gh}^{\frak{u}}
\]
for all $a\in A$ and $g,h\in G$.

Let $N\subset G$ be a normal subgroup, and let $s_N:G/N\to G$ be a section sending the identity to the identity. Let $c_N(t,t'):= s_N(t)s_N(t')s_N(tt')^{-1}\in N$. Then 
\[C_\lambda^*(G,\omega) \cong C_\lambda^*(N,\omega|_N)\rtimes_{\alpha,\mathfrak{u},r} G/N,\]
with $\alpha_t$ given by conjugation with $\lambda_{s_N(t)}^\omega$ and $\mathfrak{u}(t,t') = \frac{\omega(s_N(t),s_N(t'))}{\omega(c_N(t,t'),s_N(tt'))}\lambda_{c_N(t,t')}^\omega$.

 Define $\beta_\omega(g,h) = \omega(g,h)\overline{\omega(h,g)}$. 
We will often consider the central subgroup
\[R_\omega:= \{g\in Z(G): \beta_\omega(g,h)=1 \,\,\forall h\in G\}\]
Note that $R_\omega$ is the whole center when $\omega$ is trivial. Moreover, we also note that $C_\lambda^*(R_\omega, \omega|_{R_\omega})$ is commutative and central in $C_\lambda^*(G,\omega)$.
 Also, there is a cocycle $\sigma \in Z^2(G/R_\omega,\mathbb{T})$ whose inflation to $G$ is cohomologous to $\omega$ \cite[Proposition A2]{PackerRaeburn1992}. Since $C_\lambda^*(G,\omega)$ depends only on the cohomology class of $\omega$, we will henceforth assume that $\omega$ is the inflation of $\sigma$. This implies that $\omega|_{R_\omega}$ is trivial.

Throughout, we fix a section $s_{R_\omega}\colon G/R_\omega\to G$ that preserves identity. Let $c_{R_\omega}(g,h):= s_{R_\omega}(g)s_{R_\omega}(h)s_{R_\omega}(gh)^{-1}$. Furthermore, we denote the Pontryagin dual of $R_\omega$ by $\Spec(R_\omega)$. In this way, $C^*_\lambda(G, \omega)$ is a $C(\Spec(R_\omega))$-algebra with conditional expectation $\mathbb E_{R_\omega}$.

Furthermore, each trace of the form $\chi \in \Spec(R_\omega)$ is the pullback of the canonical trace through a $*$-homomorphism $C_{\lambda}^*(G,\omega)\to C_{\lambda}^*(G/R_\omega, (\chi \circ c_{R_\omega})\sigma)$ sending $\lambda_{k s_{R_\omega}(h)}^\omega$ to $\chi(k)\lambda_{h}^{(\chi\circ c_{R_\omega})\sigma}$. In fact, one can deduce this from Rieffel's induction of representations \cite[Example 4.21]{MR353003}.

When $G/Z(G)$ is exact, this makes $C_{\lambda}^*(G,\omega)$ a continuous $C^*$-bundle over $C(\Spec(R_\omega))$ with the fiber over $\chi \in \Spec(R_\omega)$ isomorphic to $C_{\lambda}^*(G/R_\omega,(\chi\circ c_{R_\omega})\sigma)$. See \cite[Theorem 7.9(ii)]{BussEchterhoff2025}.

Now it is natural to investigate the selflessness of central extensions when $C_{\lambda}^*(G/Z(G),\omega)$ is selfless. We will do this when $G/Z(G)$ has PHP (see Definition \ref{defn:php}):
\begin{lem}\label{central-ext}
  Retaining the notation above, assume also $G$ is countable and $G/Z(G)$ is a PHP group. Then there is a ucp map
  \[\phi: C_\lambda^*(G,\omega)\to C_\lambda^*(Z(G),\omega|_{Z(G)})\]
  that satisfies $\mathbb{E}_{R_\omega} \phi = \phi \mathbb{E}_{R_\omega} =\mathbb{E}_{R_\omega}$ for $\mathbb{E}_{R_\omega}$ and $\phi$ is selfless in the sense of \cite{gao2026selflessccorrespondencesoperatorvalued}.
\end{lem}

\begin{proof}
    Let $s_{Z(G)}: G/Z(G)\to G$ be a section sending the identity to the identity. We write $C_\lambda^*(G,\omega)$ as the twisted crossed product
    $C_\lambda^*(Z(G),\omega|_{Z(G)})\rtimes_{\alpha,\mathfrak{u},r} G/Z(G)$, 
    where $\alpha_g = \mathrm{ad}(\lambda_{s_{Z(G)}}(g))$,
    \[ c_{Z(G)}(g, h) = s_{Z(G)}(g) s_{Z(G)}(h) s_{Z(G)}(gh)^{-1}, \]
    and 
    \[ \mathfrak{u}(g, h) = \frac{\omega(s_{Z(G)}(g),s_{Z(G)}(h))}{\omega(c_{Z(G)}(g,h),s_{Z(G)}(gh))}\lambda_{c_{Z(G)}(g, h)}^\omega. \] 
    For a finite set $F\subset G/Z(G)$, $N\in \mathbb{N}$, and $\varepsilon>0$, let $G/Z(G)$ satisfy PHP with sets $C_i,D_i$ and elements $t_i$ indexed by $i=1\dots n$ with $n>N$. Order the triples $(N,F,\varepsilon)$ where $N\in \bN$, $F\subseteq G$ is finite, and $\varepsilon>0$ by saying that $(F,N,\varepsilon)\leq (F',N',\varepsilon')$ if $F\subseteq F'$, $N\leq N'$, $\varepsilon'\leq\varepsilon$. Let $\mathcal{U}$ be a cofinal ultrafilter on the set of tuples of $(F,N,\epsilon)$. We will define
    \[\phi(\lambda_g^{\omega}):=\begin{cases}
        0 & g\not\in Z(G)\\
        \lambda_g^{\omega}\lim_{\mathcal U} \frac{1}{n} \sum_{i\leq n} \operatorname{Re}(\beta(t_i,g)) & g\in Z(G)
    \end{cases}\]   
    We will prove $\phi$ is ucp and selfless. It satisfies $\phi \mathbb{E}_R=\mathbb{E}_R\phi= \mathbb{E}_R$, as $\beta(t_i,g)=1$ on $R_\omega$.
    
    Let $P_i$ and $Q_i$ be the projections in $B(\ell^2(G))$ corresponding to the subsets $\pi^{-1}(C_i)$ and $\pi^{-1}(D_i)$. Define
    \[T_{N,F,\epsilon} = \frac{1}{\sqrt{2n}} \sum_{i\leq n} (P_i\lambda_{s_{Z(G)}(t_i)}^\omega + (\lambda_{s_{Z(G)}(t_i)}^{\omega } )^*(1-Q_i)).\]
    Imitating the proof of \cite[Theorem 1.4]{flores2026purenessstablerankreduced}, we see that 
     \[ \Big\|T_{N,F,\epsilon}+T_{N,F,\epsilon}^* -\frac{1}{\sqrt{2n}} \sum_{i\leq n} (\lambda_{s_{Z(G)}(t_i)}^\omega + (\lambda_{s_{Z(G)}(t_i)}^{\omega })^* )\Big\|\le \sqrt{2}\epsilon.\]

    Then, following the calculations for twisted crossed products in \cite[Proof of theorem 1.4]{flores2026purenessstablerankreduced}, we have $T_{N,F,\epsilon}^* \lambda_{a s_{Z(G)}(h)}^\omega T_{N,F,\epsilon} = 0$ when $h\in F-\{e\}\in G/Z(G)$ and $a\in Z(G)$.  Also note  that it was proven in that theorem that for $a\in Z(G)$:
    \[\Big\|T_{N,F,\epsilon}^*\lambda_a^\omega  T_{N,F,\epsilon}-\frac{1}{2n}\sum_{i\leq n} (\alpha_{t_i}(\lambda_a^\omega)+\alpha_{t_i}^{-1}(\lambda_a^\omega))\Big\|\leq \epsilon n^{-1/2}\]
    In particular, since $a\in Z(G)$, then $\alpha_{t_i}(\lambda_a^\omega) = \beta(t_i,a)\lambda_a^\omega$ and $\alpha_{t_i}^{-1}(\lambda_a^\omega) = \overline{\beta(t_i,a)}\lambda_a^\omega$. So by taking  $T=(T_{N,F,\epsilon})\in B(\ell^2(G))_\mathcal{U}$ we get $T^* aT= \phi(a)$ for $a\in C_\lambda^*(G,\omega)$. In particular, $\phi$ is ucp.

    Recall we can do the KSGNS construction for ucp maps, i.e., for $\phi:A\to A$ there is a $A-A$ $C^*$-correspondence $L^2(A,\phi)$ such that $A$ is represented as adjointable operators, and there is a vector $\xi_\phi$ with $\phi(a)= \ip{\xi_\phi,a\xi_\phi}$. We can also consider any Hilbert space as a $A-A$ correspondence with trivial representations. Hence for any Hilbert space, it makes sense to talk about the $A-A$ correspondence $L^2(A,\phi)\otimes \mathcal{H}$.
    
     Now include \[C^*(C_\lambda^*(G,\omega),T_{n,F,\epsilon})\subset B(L^2(C_\lambda^*(Z(G),\omega|_{Z(G)}), \phi) \otimes \ell^2(G/Z(G)))\]
        in the obvious way. Define the ucp map $\tilde{\phi}$ on the adjointable part of $B(L^2(C_\lambda^*(Z(G),\omega|_{Z(G)}), \phi) \otimes \ell^2(G/Z(G))$ by taking the inner product against $\xi_\phi\otimes \delta_e$, this extends $\phi$.
    
          We have by following the computations in the same theorem: 
        $\tilde{\phi}(aT_{N,F,\epsilon}T_{N,F,\epsilon}^*a)\leq \frac{L}{n}$ for $a$ in the algebraic twisted crossed product of $C_\lambda^*(Z(G),\omega|_{Z(G)})$ by $G/Z(G)$, whose contribution from $G/Z(G)$ is supported on a set of size $L$.
        
     We now use the version of our Theorem \ref{thm: PHP multiple traces} for ucp maps (see \cite[Proposition 5.8]{gao2026selflessccorrespondencesoperatorvalued})
    and get $\phi$ is selfless.
\end{proof}
Note that when $\omega$ is trivial, the above lemma already proves that central extensions of PHP groups are selfless. However, in order to add cocycle twists, we need to do extra work. Our next result moves in that direction.
\begin{lem}\label{lem: kleppner}
    Suppose $G$ has $G/Z(G)$ $C^*$-simple, then the center-valued trace $\mathbb{E}_R: C_\lambda^*(G,\omega)\to C(\Spec(R_\omega))$ has Powers averaging, i.e there is a net of finite subsets $F_n\subset G/R_\omega$ with
    \[\frac{1}{|F_n|} \sum_{t\in F_n} \lambda_{s_{R_\omega}(t_i)}^{\omega*} (x-\mathbb{E}_{R_\omega}(x))\lambda_{s_{R_\omega}(t_i)}^{\omega}\to 0.\]
\end{lem}
\begin{proof}
     We again write \[C_\lambda^*(G,\omega) \cong C_\lambda^*(Z(G),\omega|_{Z(G)})\rtimes_{\alpha, \mathfrak{u},r} G/Z(G).\]
    By \cite[Theorem 3.4]{BryderKennedy2018}, $\mathbb{E}_{Z(G)}: C_\lambda^*(G,\omega)\to C_\lambda^*(Z(G),\omega|_{Z(G)})$ has powers averaging, i.e there is a net of finite subsets $F_n\subset G/Z(G)$ with
    \[\frac{1}{|F_n|} \sum_{t\in F_n} \lambda_{s_{Z(G)}(t_i)}^{\omega*} (x-\mathbb{E}_{Z(G)}(x))\lambda_{s_{Z(G)}(t_i)}^{\omega}\to 0\]

    We modify the proof of \cite[Theorem 11.1.2]{NeshveyevStormer2006}, which proved simplicity of certain cocycle-twisted algebras of abelian groups. Note the family of characters $\beta(t,-)$ on $Z(G)$ for $t\in G/Z(G)$ has  annihilator $R_\omega$, so dualizing, this family is dense in $\Spec(Z(G)/R_\omega)$. Now note that $\tilde{\chi}:C_\lambda^*(Z(G),\omega|_{Z(G)})\to C_\lambda^*(Z(G),\omega|_{Z(G)})$  sends $\lambda_g^\omega \mapsto \chi(g)\lambda_g^\omega$ and satisfies
    \[\mathbb{E}_R(x) = \int_{\Spec(Z(G)/R_\omega)} \tilde{\chi}(x) \mathrm{d}\chi\]
   for each $x\in C_\lambda^*(Z(G),\omega|_{Z(G)})$. Since $\alpha_t(\lambda_g^\omega)=\beta(t,g)\lambda_g^\omega$ and the $\beta$ approximate $\chi$, we have $\tilde{\chi}$ is the limit of some net of convex combinations of $\alpha_t$ in point-norm. In particular, $\mathbb{E}_R|_{Z(G)}$ has Powers averaging by elements of $s_{Z(G)}(G/Z(G))$.
    
    We can compose the two Powers averaging to get the results as $\mathbb{E}_{R_\omega}= \mathbb{E}_{R_\omega} \circ \mathbb{E}_{Z(G)}$. Indeed, composing the two powers averaging and applying this to $x$ is the same as applying the powers averaging of $\mathbb{E}_R|_{Z(G)}$ to \[\frac{1}{|F_n|} \sum_{t\in F_n} \lambda_{s_{Z(G)}(t_i)}^{\omega*} \mathbb{E}_{Z(G)}(x)\lambda_{s_{Z(G)}(t_i)}^{\omega}\in C_\lambda^*(Z(G),\omega|_{Z(G)}).\]
 Crucially, note that applying $\mathbb{E}_R$ to this is the same as $\mathbb{E}_R(x)$, as the $\lambda^\omega$ commute with elements of $C_r^*(R_\omega,\omega|_R)$.
\end{proof}
With this, we can finally prove:
\begin{thm}\label{thm: cocycle-central-ext}
    Let $G$ be a countable discrete group such that $G/Z(G)$ has property PHP, and let $\omega \in Z^2(G,\mathbb{T})$. Then $ C_\lambda^*(G,\omega)$ is selfless with respect to $\{\tau_\chi\}_{\chi\in \Spec(R_\omega)}$.
\end{thm}
\begin{proof} 
    First, we use Dixmier averaging to find a net of symmetric finite sets $F_n\subset C_\lambda^*(G,\omega)$ with 
    \[\frac{1}{|F_n|}\sum_{u\in F_n} uxu^*\to E(x).\]
    Now using that 
    \[2(uxu^*+u^*xu) = (u+u^*) x(u+u^*) +(i(u-u^*)x(i(u-u^*))) \]
    we get $\mathbb{E}_R(x)$ is the limit of elements of the form $\sum h_i xh_i$ with $h_i$ self adjoint. Now, appealing to Lemma \ref{central-ext}, we recall that $\mathbb{E}_R= \phi\circ \mathbb{E}_R= \mathbb{E}_R\circ \phi$ and that $\phi$ is selfless. By \cite[Theorem 1.3 (ii)]{gao2026selflessccorrespondencesoperatorvalued}, the composition of two commuting maps is selfless whenever one of them is selfless and the other is approximately self-adjoint inner. We conclude that $\mathbb{E}_R$ is selfless.
\end{proof}

We will later show that if $(A,K)$ is a selfless pair, then $A$ has strict comparison (see Theorem \ref{thm: finally we get strict comparsion}). We conclude that these algebras have strict comparison by traces, and when $G/Z(G)$ is exact, we also obtain pureness by later work in this paper (Corollary \ref{cor:Pure}). These results provide a large, new class of twisted group algebras with strict comparison/pureness phenomena. Note that, if $R_\omega$ is trivial, these algebras are even monotracially selfless.

\begin{rem}
    It is tempting to try using the cocycle twist in our result above to obtain results about iterated central extensions of PHP groups. But unfortunately, selflessness will not generally hold for these, failing even for tensors of non-abelian nilpotent groups with PHP groups. Nevertheless, we include the cocycle twist in our results so that future developments can use it to prove pureness for certain classes of iterated central extensions.
\end{rem}

\subsection{Amalgamated free products}\label{subsec: AFP}
We will prove selflessness for amalgamated free products in this section. First, we need the following theorem, which is essential in many arguments regarding amalgamated free products:
\begin{thm}[{\cite[Theorem 4.8.2]{BrownOzawa2008}}]\label{Brown Ozawa 4.8.2}
    Let $A_1$ and $A_2$ be unital $C^*$-algebrbra with a common unital $C^*$-subalgebra $D$, and assume there are non-degenerate  conditional expectations $\mathbb E_i \colon A_i \rightarrow D$ for $i \in [2]$ (non-degenerate here means that for all $x\in A_{i}\setminus\{0\}$, there are $a,b\in A_{i}$ with $E_{i}(axb)\ne 0$).  Consider the inclusion $D \oplus D \subseteq A_1 \oplus A_2$ with the expectation $\mathbb{E}_1 \oplus\mathbb{E}_2: A_1 \oplus A_2 \to D \oplus D$. Let $\alpha: D\oplus D\to D\oplus D$ be the flip map, and let $T  \in \cT(\alpha\circ (\mathbb{E}_1 \oplus\mathbb{E}_2))$ be the canonical isometry generator.  Set $p = 1 - T^2(T^\ast)^2$ and $u = p(T + T^\ast)p$.  Consider the map
    \[
        \Psi: A_1 \ast_D A_2 \to p\cT(\alpha\circ (\mathbb{E}_1 \oplus\mathbb{E}_2))p
    \]
    defined by $\Psi(d) = \psi_1(d)$ where $d \in D$ and
    \[
        \Psi(a_1 \cdots a_n) = \psi_{j_1}(a_1) \cdots \psi_{j_n}(a_n)
    \]
    where $a_l \in A_{j_l} \ominus D$ and $j_1 \neq j_2 \neq \cdots \neq j_n$, and where
    \[
        \psi_j: A_j \to p\cT(\alpha\circ (\mathbb{E}_1 \oplus\mathbb{E}_2))p
    \]
    is defined by $\psi_i(a) = pap + uau$. Then there is a $*$-homomorphism
    \[\pi: C^*(\Psi(A_1 \ast_D A_2))\to A_1 \ast_D A_2\]
     with $\pi\circ \Psi=\operatorname{id}$. In particular, $\Psi$ is a well-defined unital complete order isomorphism.
\end{thm}
We remark that there is a typo in \cite{BrownOzawa2008}: the authors did not include the flip map in the theorem statement. We thank David Gao for pointing this out.
\begin{lem}\label{lem: fibers of AFP}
    Let $A_1$ and $A_2$ be unital $C^*$-algebras containing a common unital $C^*$-subalgebra $B$ with faithful expectations $\mathbb{E}_i:A_i\to B$. Let $\rho_i$ be faithful states on $A_i$ with $\rho_i\circ\mathbb{E}_i=\rho_i$ and $\rho_1|_B=\rho_2|_B=:\rho$. Then each $\mathbb{E}_i$ descends to an expectation on the image of the GNS representation:
    \[\mathbb{E}_i^\rho: \pi_{\rho_i}(A_i)\to \pi_{\rho}(B).\]
    Furthermore, there is a $*$-homomorphism
  \[ (A_1,\mathbb{E}_1) \ast_B (A_2,\mathbb{E}_2) \to (\pi_{\rho_1}(A_1),\mathbb{E}_{1}^{\rho})\ast_{\pi_\rho(B)}(\pi_{\rho_1}(A_2),\mathbb{E}_2^{\rho})\]
  pulling back the amalgamated free product expectation $\widetilde{\mathbb{E}}^\rho$ to the amalgamated free product expectation $\widetilde{\mathbb{E}}$.
\end{lem}
\begin{proof}
Note that the GNS maps on each $A_i$ induce a $*$-homomorphism 
\[
    \Phi \colon \cT(\alpha\circ (\mathbb{E}_1\oplus\mathbb{E}_2))\to \cT(\alpha\circ (\mathbb{E}_1^\rho\oplus\mathbb{E}_2^\rho))
\]
by the universal property of the Toeplitz-Pimsner algebras. Now consider the composition
\[
(A_1,\mathbb{E}_1) \ast_B (A_2,\mathbb{E}_2)\xrightarrow\Psi p\cT(\alpha\circ (\mathbb{E}_1\oplus\mathbb{E}_2))p\xrightarrow\Phi p\cT(\alpha\circ (\mathbb{E}_1^\rho\oplus\mathbb{E}_2^\rho))p,
\]
where $\Psi$ is the $^*$-homomorphism in Theorem~\ref{Brown Ozawa 4.8.2}.
Let \[\Psi_\rho: (\pi_{\rho_1}(A_1),\mathbb{E}_{1}^{\rho})\ast_{\pi_\rho(B)}(\pi_{\rho_2}(A_2),\mathbb{E}_{2}^{\rho})\to p\cT(\alpha\circ (\mathbb{E}_1^\rho\oplus\mathbb{E}_2^\rho))p\]
be the analogous maps on the GNS from Theorem \ref{Brown Ozawa 4.8.2}.
Note that the image of $\Phi \circ \Psi$ is contained in  $\Psi_\rho((\pi_{\rho_1}(A_1),\mathbb{E}_{1}^{\rho})\ast_{\pi_\rho(B)}(\pi_{\rho_1}(A_2),\mathbb{E}_{2}^{\rho}))$. So by further composing with the $*$-homomorphism section to $(\pi_{\rho_1}(A_1),\mathbb{E}_{1}^{\rho})\ast_{\pi_\rho(B)}(\pi_{\rho_1}(A_2),\mathbb{E}_{2}^{\rho})$ provided by Theorem \ref{Brown Ozawa 4.8.2}, we will obtain the desired $*$-homomorphism.
Indeed, since it restricts to the GNS maps on each $A_i$, this is a $*$-homomorphism when restricted to the algebraic amalgamated free product. Since all the maps in the composition are contractive, this extends to a $*$-homomorphism on $(A_1,\mathbb{E}_1) \ast_B (A_2,\mathbb{E}_2)$.
\end{proof}

Note that \cite{Blanchard2009} proved the following when $B=D$, also using a Toeplitz-Pimsner trick. They used an amalgamated tensor product for a common join, where you can get homomorphisms into the Toeplitz-Pimsner algebras on the nose. This, however, does not work beyond the case of the amalgam being commutative, as the amalgamated tensor is degenerate. This is why we instead use the direct sum and traded $*$-homomorphisms for complete order isomorphisms instead.

Let 
\[W:= \bigsqcup_{n\in \bN}\{i\colon [n]\to \{1,2\}: i \text{ is alternating }\}.\]
Given linear maps $\phi_{j}\colon A_{j}\to A_{j}$ for $j=1,2$, and $w\in W$, a word of type $w\in W$ with respect to  $\{\phi_j\}_{j=1,2}$ is a product of the form $a_{1}\dots a_{n}$ with $a_{k}\in \ker(\phi_{w(k)})$.
Let $x_{1},\cdots,x_{n}$ be the free generators of $\bF_{n}$.
For  $w\in \bF_{n}$ and $a_{1},\cdots,a_{n}\in \cU(A)$ we let $w(a_{1},\cdots,a_{n})$ be the image of $w$ under the unique homomorphism $\bF_{n}\to \cU(A)$ which sends $x_{i}$ to $a_{i}$. 

\begin{thm}\label{thm: AFP are selfless with avitzour}
    Let $A_1$ and $A_2$ be unital $C^*$-algebras with common unital $C^*$-subalgebras $B$ and $D$ such that $D \subseteq B$, and that $D$ is central in both $A_1$ and $A_2$. Let $\mathbb{E}_i:A_i\to B$ and $\mathbb{E}_B:B\to D$ be faithful tracial conditional expectations. Suppose these satisfy the Avitzour condition: i.e., there are unitaries $u\in A_1$ and $v_1,v_2\in A_2$ with 
    \[\mathbb{E}_1(u)=\mathbb{E}_2(v_1)=\mathbb{E}_2(v_2)=\mathbb{E}_2(v_1^*v_2)=0.\]
    Also suppose that $u^*Bu$ and $B$ are orthogonal with respect to $\mathbb{E}_B\circ\mathbb{E}_1$: i.e., \[(\mathbb{E}_B\circ\mathbb{E}_1)(u^*bub')=(\mathbb{E}_B\circ\mathbb{E}_1)(b)(\mathbb{E}_B\circ\mathbb{E}_1)(b')\] for $b,b'\in B$.
    Then the inclusion \[C^*(u,v_1,v_2)\subseteq (A_1\ast_B A_2,\{\chi\circ \mathbb{E}_B\circ \tilde{\mathbb{E}}\}_{\chi \in \operatorname{Spec}(D)})\]is selfless, where $\widetilde{\mathbb{E}}:A_1\ast_B A_2\to B$ is the extension to the amalgamated free product of $\mathbb{E}_i$. 
\end{thm}
\begin{proof}
    For $\chi \in \Spec(D)$, denote by $\rho_i^\chi$ the state on $A_i$ defined by $\chi\circ \mathbb{E}_B\circ\mathbb{E}_i$ and by $\pi_i^\chi$ the GNS representation of this. Note that the expectations $\mathbb{E}_i$ descend to faithful conditional expectations
    \[\mathbb{E}_i^\chi \colon \pi_i^\chi(A)\to \pi^\chi(B).\]
    Note that we also have that $\mathbb{E}_B$ descends down to the faithful expectation
    \[\mathbb{E}_B^\chi: \pi^\chi(B)\to \pi^\chi(D)\cong \mathbb{C}.\]
    Let $\widetilde{\mathbb{E}}$ and $\widetilde{\mathbb{E}}^\chi$ be the expectations onto $B$ and $\pi^\chi(B)$ for the respective amalgamated free products. By Lemma \ref{lem: fibers of AFP}, we get the GNS representation of $\tilde{\rho}^\chi:=\chi\circ \mathbb{E}_B\circ \widetilde{\mathbb{E}}$ comes from the map
     \[ (A_1,\mathbb{E}_1) \ast_B (A_2,\mathbb{E}_2) \to (\pi_{1}^\chi(A_1),\mathbb{E}_1^\chi)\ast_{\pi^\chi(B)}(\pi_{2}^\chi(A_2),\mathbb{E}_{2}^\chi)\]
     by pulling back $\mathbb{E}^\chi_B\circ \tilde{\mathbb{E}}^\chi$. Let $\mathcal{H}_\chi:= L^2((\pi_{1}^\chi(A_1),\mathbb{E}_1^\chi)\ast_{\pi^\chi(B)}(\pi_{2}^\chi(A_2),\mathbb{E}_{2}^\chi), \mathbb{E}^\chi_B\circ \tilde{\mathbb{E}}^\chi)$ and let $\pi^\chi$ be the corresponding representation of $(A_1,\mathbb{E}_1) \ast_B (A_2,\mathbb{E}_2)$.

     Note that 
     \[\mathbb{E}_1^\chi(\pi_1^\chi(u)) =\mathbb{E}_2^\chi(\pi_2(v_1))=\mathbb{E}_2^\chi(\pi_2(v_2))=\mathbb{E}_2^\chi(\pi_1(v_1)^*\pi_2(v_2))=0\]
     and $\pi_1^\chi(u)^*B\pi_1^\chi(u)$ is orthogonal to $B$ with respect to $\mathbb{E}^\chi_B\circ \tilde{\mathbb{E}}^\chi$. 

    Pick a finite subset $F\subseteq W$. By \cite[Proof of Theorem 3.1]{GaoKunnawalkamElayavalliPatchellTeryoshin2026}, for arbitrarily large $n$, there exist elements $T^{\chi}_{n, F}\in B(\mathcal{H}_\chi)$ with the following properties:
    \begin{itemize}
        \item There are words $w_{n,i,F}\in \mathbb{F}_3$ for $i\leq n$ such that
        \[T^\chi_{n,F} +(T^\chi_{n,F})^* = \frac{1}{\sqrt{2n}} \sum_{i\leq n}(w_{n,i,F}(\pi_\tau(u),\pi_\tau(v_1),\pi_\tau(v_2))+w_{n,i,F}(\pi_\tau(u),\pi_\tau(v_1),\pi_\tau(v_2))^*).\]
        Of importance is that $w_{n,i,F}$ has no dependence on the chosen unitaries; it will be the same word depending only on $n,i,F$. Indeed they construct these words for $n=3$, and then use \cite[Lemma 3.2]{HKEPR} to construct it iteratively for higher $n$. Crucially, the $w_{n^2-n,i,F}$ are constructed by pairwise conjugating the different $w_{n,i,F}$.
        \item $\norm{(T^\chi_{n,F})^*T^\chi_{n,F}-1}\leq \frac{1}{n}$.
        \item $(T^\chi_{n,F})^*aT^\chi_{n,F}=0$ if $a$ is a word of type  belonging in $ F\setminus\{e\}$ in $(\pi_{1}^\chi(A_1),\mathbb{E}_1^\chi)\ast_{\pi^\chi(B)}(\pi_{2}^\chi(A_2),\mathbb{E}_{2}^\chi)$ with respect to $\mathbb{E}^\chi_B\circ \tilde{\mathbb{E}}^\chi$.
        \item $(\mathbb{E}^\chi_B\circ \tilde{\mathbb{E}}^\chi)(aT^\chi_{n,F}(T^\chi_{n,F})^*a^*)=0$ whenever $a$ is a word of type  belonging in $ F$ in $(\pi_{1}^\chi(A_1),\mathbb{E}_1^\chi)\ast_{\pi^\chi(B)}(\pi_{2}^\chi(A_2),\mathbb{E}_{2}^\chi)$ with respect to $\mathbb{E}^\chi_B\circ \tilde{\mathbb{E}}^\chi$.
    \end{itemize}
    Define $T_{n,F}:=(T^\chi_{n,F})\in B(\bigoplus_{\chi \in \Spec(D)} \mathcal{H}_\chi)$. Note that 
    \[T_{n,F}+T_{n,F}^* = \frac{1}{\sqrt{2n}} \sum_{i\leq n} (w_{n,i,F}(u,v_1,v_2)+w_{n,i,F}(u,v_1,v_2)^*)\in A_1\ast_B A_2.\]

    The alternating centered words (with respect to $D$) with the copy of $D$ in the tracial free product linearly span $A_1\ast_B A_2$. Also note that since $\mathbb{E}_B\circ \tilde{\mathbb{E}}$ is fiberwise a free product of two traces, it disappears on alternating centered words. Hence $T_{n,F}^*aT_{n,F}=(\mathbb{E}_B\circ\widetilde{\mathbb{E}})(a)$ for $a$ of type in $F\setminus \{e\}$ in $A_1\ast_BA_2$ with respect to $\mathbb{E}_B\circ \widetilde{\mathbb{E}}$. By now taking an appropriate ultrafilter,  Theorem \ref{thm: PHP multiple traces} gives the result.
\end{proof}

We note that when $D=B$ and one of $A_1$ or $A_2$ is exact, and both $A_1$ and $A_2$ are continuous bundles over $D$, then $A_1\ast_D A_2$ is also a continuous bundle (See the main theorem of \cite{Blanchard2009}). So, in this case, we derive pureness from Corollary \ref{cor:Pure}.

\subsection{Examples of uniform selflessness outside the case of continuous $C^*$-bundles}\label{sec: flexible construction}
In this section, we provide a flexible construction that produces $C^*$-algebras that are uniformly selfless with respect to a family of traces and are not continuous $C^*$-bundles.
This allows ample access to non-simple $C^{*}$-algebras that have strict comparison, uniform Dixmier averaging, a Bauer simplex for a tracial state space, and where every nonzero quotient has a tracial state. 

Fix a sequence $(\varepsilon_{j})_{j=1}^{\infty}$ of positive real numbers tending to $0$. For $j\in \bN$, let $\Omega_{j}=\{z\in S^{1}:|z-1|\leq\varepsilon_{j}\}$, and let 
\[B_{0}=C^{*}_{\lambda}(\bF_{\infty})*_{\textnormal{full}} \bigast_{\textnormal{full},j\in \bN}C(\Omega_{j}),\]
where $*_{\text{full}}$ denotes the full free product of unital $C^{*}$-algebras. Then we may regard $B_{0}$ as the universal $C^{*}$-algebra generated by unitaries $(u_{j,0})_{j=1}^{\infty}$ and $(v_{j,0})_{j=1}^{\infty}$ that satisfy the relations 
\begin{itemize}
    \item $\|v_{j,0}-1\|\leq \varepsilon_{j}$,
    \item there is an isometric $*$-homomorphism $\iota\colon C^{*}_{\lambda}(\bF_{\infty})\to B_{0}$ such that $\iota(\lambda(a_{j}))=u_{j,0}$ for all $j\in \bN$ if $\bF_{\infty}$ is freely generated by $(a_{j})_{j=1}^{\infty}$.
\end{itemize}
Let $K_{0}$ be the set of traces $\tau_{0}\in \cT(B_{0})$ such that:
\begin{itemize}
\item for all $j\in \bN$, we have that $u_{j+1,0}$ is freely independent of $C^{*}(u_{1,0},\cdots,u_{j,0},v_{1,0},\cdots,v_{j,0})$ with respect to $\tau$. 
\end{itemize}

\begin{prop}
Adopt notation as above. Then $K_{0}$ is a weak$^{*}$-compact family of traces on $B_{0}$.    
\end{prop}
\begin{proof}
For $\ell\in \bN$, we set $u_{\leq \ell,0}=(u_{1,0},\cdots,u_{\ell,0})$ and similarly define $v_{\leq \ell,0}$.
Let $K_{j,0}$ be the set of tracial states $\tau$ on $B_{0}$ satisfying that $u_{j+1,0}$ is freely independent of the subalgebra $C^{*}(u_{\leq j,0},v_{\leq j,0})$ with respect to $\tau$.  Then $K=\bigcap_{j}K_{j,0}$. It suffices to show that each $K_{j,0}$ is weak$^{*}$-compact. Regard $\bF_{2j+1}$ as the free group on $2j+1$ variables $g_{1},\cdots,g_{j+1},h_{1},\cdots,h_{j}$,  and let $w\in \bF_{2j+1}$. We may then uniquely find an alternating function $\ell\colon [s]\to \{1,2\}$ and elements $w_{1},\cdots,w_{s}\in \bF_{2j+1}$ so that:
\begin{itemize}
\item  $w=w_{1}\cdots w_{s}$,
\item $w_{i}\in \ip{g_{1},\cdots,g_{j},h_{1},\cdots,h_{j}}$ if $\ell(i)=1$,
\item $w_{i}\in \ip{g_{j+1}}$ if $\ell(i)=2$. 
\end{itemize}
For $\tau\in \cT(A)$, we set
\[w_{\tau}^{0}(u_{\leq j+1,0},v_{1,0},\cdots,v_{j,0})=\prod_{i=1}^{s}[w_{i}(u_{\leq j+1,0},v_{\leq j,0})-\tau(w_{i}(u_{\leq j+1,0},v_{\leq j,0}))],\]
with the product read from left to right. We then have:
\[K_{j,0}=\bigcap_{w\in \bF_{j+1}}\{\tau\in \cT(A):\tau(w_{\tau}^{0}(u_{\leq j+1,0},v_{\leq j,0}))=0\},\]
which is weak$^{*}$-closed in $\cT(A)$, and hence weak$^{*}$-compact. 
\end{proof}

We let $B=B_{0}/\{x\in B_{0}:\tau_{0}(x^{*}x)=0 \text{ for all $\tau\in K_{0}$}\}$. Then each $\tau_{0}\in K_0$ induces a unique $\tau\in \cT(B)$ satisfying that $\tau(q(b))=\tau_{0}(b)$ for all $b\in B$, where $q\colon B_{0}\to B$ is the quotient map. Let $K$ be the set of such induced traces on $B$. The weak$^{*}$-compactness of $K_{0}$ implies weak$^{*}$-compactness of $K$. 
For $j\in \bN$, we set $u_{j}=q(u_{j,0}), v_{j}=q(v_{j,0})$.  Finally, we set $A=C^{*}(u_{j}v_{j}:j\in \bN)$. 
By construction, $K$ is a faithful family of traces on $B$. We show the following.

\begin{thm}
Adopt notation as above. Then $A$ and $B$ are selfless with respect to $K$. In fact, the inclusion $A\subseteq B$ is uniformly selfless with respect to $K$.    
\end{thm}

\begin{proof}

To ease notation, set  $u=(u_{i})_{i=1}^{\infty},v=(v_{i})_{i=1}^{\infty}$.  Fix $b_{1},\cdots,b_{\ell}\in B$, $P\in \bC^{*}\ip{T_{1},\cdots,T_{\ell+1}}$ and $\varepsilon\in (0,1)$. Set $R=1+\max_{j}\|b_{j}\|$ and $L=\|P\|_{R,Lip,\infty}$. 
Then we may find  $j_{0}\in \bN$ and $Q_{1},\cdots,Q_{\ell}\in \bC^{*}\ip{T_{1},\cdots,T_{j_{0}},S_{1},\cdots,S_{j_{0}}}$ so that $\|b_{i}-Q_{i}(u,v)\|<\frac{\varepsilon}{L+1}$. Fix an integer $J\geq j_{0}+1$ with $\varepsilon_{j}<\frac{\varepsilon}{L+1}$ for all $j\geq J$. 
Then for any $\tau\in C^{*}_{\lambda}(\bZ)$ and any $j\geq J$ we have:
\[\|P(b_{1},\cdots,b_{\ell},u_{j}v_{j})-P(Q_{1}(u,v),\cdots,Q_{\ell}(u,v),u_{j})\|\leq \frac{\varepsilon}{L+1} \max_{i}\|b_{i}-Q_{i}(u,v)\|\leq \varepsilon.\]
A fortiori:
\[|\tau(P(b_{1},\cdots,b_{\ell},u_{j}v_{j}))-\tau(P(Q_{1}(u,v),\cdots,Q_{\ell}(u,v),u_{j}))|\leq\varepsilon.\]
For $j\geq J$, we have that $u_{j}$ is freely independent of $Q_{i}(u,v)$ for $i=1,\cdots,\ell$ for every $\tau\in K$. Hence, using $w$ for the generator of $C^{*}_{\lambda}(\bZ)$ in $(\pi_{\tau}(A),\tau)*(C^{*}_{\lambda}(\bZ),\tau_{\bZ})$, we have, for every $\tau\in K$:
\[\tau(P(Q_{1}(u,v),\cdots,Q_{\ell}(u,v),u_{j})))=\tau(P(Q_{1}(u,v),\cdots,Q_{\ell}(u,v),w)),\]
\[\|P(\pi_{\tau}(Q_{1}(u,v)),\cdots,\pi_{\tau}(Q_{\ell}(u,v)),\pi_{\tau}(u_{j}))\|=\|P(\pi_{\tau}(Q_{1}(u,v)),\cdots,\pi_{\tau}(Q_{\ell}(u,v)),w)\|.\]
In manner similar to above we have, for every $\tau\in K$:
\[\|P(\pi_{\tau}(b_{1}),\cdots,\pi_{\tau}(b_{\ell}),w)-P(\pi_{\tau}(Q_{1}(u,v)),\cdots,\pi_{\tau}(Q_{\ell}(u,v)),w)\|\leq \varepsilon,\]
\[|\tau(P(\pi_{\tau}(b_{1}),\cdots,\pi_{\tau}(b_{\ell}),w))-(\tau*\tau_{\bZ})(P(\pi_{\tau}(Q_{1}(u,v)),\cdots,\pi_{\tau}(Q_{\ell}(u,v)),w))|\leq\varepsilon.\]
This shows that for all $j\geq J$:
\[\sup_{\tau\in K}|\|P(\pi_{\tau}(b_{1}),\cdots,\pi_{\tau}(b_{\ell}),\pi_{\tau}(u_{j}v_{j}))\|-\|P(\pi_{\tau}(b_{1}),\cdots,\pi_{\tau}(b_{\ell}),w)\||\leq 2\varepsilon\]
\[\sup_{\tau\in K}|\tau(P(b_{1},\cdots,b_{\ell},u_{j}v_{j}))-(\tau*\tau_{C^{*}_{\lambda}(\bZ)})(P(\pi_{\tau}(b_{1}),\cdots,\pi_{\tau}(b_{\ell}),w))|\leq 2\varepsilon. \qedhere\]
\end{proof}

To illustrate that this is far from the case where $K$ is a point, we show that both $K$ and $K|_{A}:=\{\tau|_{A}:\tau\in K\}$ do not have isolated points, and are thus of cardinality continuum.

\begin{prop}
Adopt notation as above. Then both $K$ and $K|_{A}$ have no isolated points.
\end{prop}

\begin{proof}
We do the proof for $K|_{A}$, the proof for $K$ is easier. For $\ell\in \bN$, we again use 
\[u_{\leq \ell}=(u_{1},\cdots,u_{\ell}),\]
\[v_{\leq \ell}=(v_{1},\cdots,v_{\ell}),\]
\[u_{\leq \ell}v_{\leq \ell}=(u_{1}v_{1},\cdots,u_{\ell}v_{\ell}).\]
We use similar notation for $u_{\leq \ell,0},v_{\leq \ell,0}$. 

Fix $\tau\in K$ and a weak$^{*}$-neighborhood of $\tau|_{A}$. Then we may find $\varepsilon>0$, $\ell\in \bN$, and a finite $F\subseteq \bC^{*}\ip{T_{1},\cdots,T_{\ell}}$ so that 
\[\mathcal{O}\supseteq \bigcap_{P\in F}\{\chi \in \cT(A):|\chi(P(u_{\leq \ell}v_{\leq \ell}))-\tau(P(u_{\leq \ell}v_{\leq \ell}))|<\varepsilon\}.\]

Set $\tau_{0}=\tau|_{C^{*}(u_{\leq \ell},v_{\leq \ell})}$. Let $w_{1}=1\in C(S^{1})$ and choose  $w_{2}\in \cU(C(S^{1}))$ so that $\sup_{z\in S^{1}}|w_{2}(z)-1|<\varepsilon_{\ell+1}$ and so that the pushforward of the Lebesgue measure on the circle under $z\mapsto zw_{2}(z)$ is not the Lebesgue measure on the circle (e.g., we could have that $w_{2}(z)=\overline{z}$ for $|z-1|<\frac{\varepsilon_{\ell+1}}{16}$, and then the pushforward has an atom at $1$). We use $m$ for the Lebesgue measure on $S^{1}$, and for $j\geq \ell+1$, we use $\nu_{j}$ for the normalized Lebesgue measure on $\Omega_{j}$.  Consider then for $i=1,2,$ the $*$-homomorphism 
\[
q_{i}\colon B_{0}\to C^{*}_{\lambda}(\bF(\bN\setminus [\ell+1]),\tau_{\bF(\bN\setminus [\ell])})*(C(S^{1}),m)*(C^{*}(u_{\leq \ell},v_{\leq \ell}),\tau_{0})*\bigast_{j=\ell+1}^{\infty}(C(\Omega_{j}),\nu_{j})
\] satisfying that:
\begin{itemize}
    \item for $j\leq \ell$ we map $u_{j,0},v_{j,0}$ to $u_{j},v_{j}\in C^{*}(u_{\leq \ell},v_{\leq \ell})$,
    \item for $j=\ell+1$ we map $u_{\ell+1,0}$ to the identity function $z\mapsto z$ in $C(S^{1})$, and we map $v_{\ell+1,0}$ to the  function $w_{i}$ given above,
    \item for $j\geq \ell+1$ if we regard $\bF(\bN\setminus [\ell])$ as the free group on letters $\{g_{j}:j\in \bN\setminus [\ell]\}$, then we send $u_{j,0}$ to $\lambda_{g_{j}}$ and,
    \item for $j\geq \ell+1$, we send $v_{j,0}$ to the identity function $z\mapsto z$ in $C(\Omega_{j})$.
\end{itemize}
It is direct to see that then $\chi_{i,0}=(\tau_{\bF(\bN\setminus [\ell]\times \bN\setminus [\ell])})*m*\tau_{0}*\bigast_{j=1}^{\infty}\nu_{j})\circ q_{i}\in K_{0}$ for $i=1,2$. 
These then induce elements $\chi_{1},\chi_{2}\in K$, and  it is direct to show that $\chi_{1}|_{A},\chi_{2}|_{A}\in \mathcal{O}$. Moreover, by the choice of $w_{1},w_{2}$, we have that $\chi_{1}(u_{\ell+1}v_{\ell+1})\ne \chi_{2}(u_{\ell+1}v_{\ell+1})$. In particular, one of $\chi_{i}|_{A}$ for $i=1,2$ does not equal $\tau|_{A}$. This shows that $K|_{A}$ does not have any isolated points. 
\end{proof}

Finally let us note that the constructions in this section are \emph{never} continuous bundles.

\begin{prop}\label{prop:bundles GTFOH}
Adopt notation as above. Then for all $j\in \bN$, there is an $f\in C(S^{1})$ so that $\tau\in K|_{A}\mapsto \|\pi_{\tau}(f(u_{j}v_{j}))\|$  is not continuous.
\end{prop}

\begin{proof}
First note that we can find a sequence $v_{n}\in C(S^{1})$ so that $\sup_{z\in S^{1}}|u(z)-v_{n}(z)|\leq \varepsilon_{j}$ so that if $\mu_{n}=(v_{n})_{*}(m)$ (with $m$ Lebesgue measure on $S^{1}$), then $\mu_{n}$ converges weak $^{*}$ to a measure $\mu$ but $\supp(\mu_{n})$ does not converge to $\supp(\mu)$ in the Hausdorff metric. This is direct: fix an $s\in [1/2,1)$ so that $|e^{2\pi it}-e^{2\pi ir}|\leq \varepsilon_{j}$ for all $t,r\in [s,1)$. Now for all sufficiently large $n$, we may take  $u_{n}$ so that $u_{n}(e^{2\pi i t})=z$ for $t\in [0,s)$, $u_{n}(e^{2\pi it})=1$ for $z\in [s-1/n,1-1/n)$
and with $v_{n}(e^{2\pi i t})=e^{2\pi ir}$ for $t\in [s-(3n)^{-1},s-(3n)^{-1})$ where $r\in (s,1)$ is fixed and independent of $n$. 

We then just note that we may find a sequence $\tau_{n}\in K|_{A}$ so that $\mu_{u_{j}v_{j},\tau_{n}}=\mu_{n}$.
Passing to a further subsequence, if necessary, we then have that $\tau_{n}$ converges to some $\tau$ in $K|_{A}$. But since $\supp(\mu_{n})$ does not converge to $\supp(\mu)$ in the Hausdorff metric, we may find an $f\in C(S^{1})$ with $\|\pi_{\tau_{n}}(f(u_{j}v_{j}))\|$ not converging to $\|\pi_{\tau}(f(u_{j}v_{j}))\|$ (this is a folklore result: see, for example, the argument in \cite[Lemma 2.9]{HayesPT} for an explicit proof). 
\end{proof}

There are many natural modifications one can take here. For instance, one can start with the $C^{*}$-algebra $B_{0}$ as above, and now fix a strictly increasing sequence of positive integers $n_{i}$. Now take the set $K_{0}$ of traces $\tau_{0}\in \cT(B_{0})$ so that for all $j\in \bN$, we have that $u_{n_{j},0}$ is freely independent of $C^{*}(u_{\leq n_{j}-1},v_{\leq n_{j}-1,0})$ with respect to $\tau$. If $(B,K)$ is again the separation of $B_{0}$ by $K_{0}$ and $A$ is again the $C^{*}$-algebra generated by the images of $u_{j,0}v_{j,0}$, we will still have that $A\subseteq B$ is uniformly selfless with respect to $K$. By similar methods as above, we will still have that $K$ and $K|_{A}$ do not have isolated points, and are thus of cardinality continuum, and also are not continuous $C^{*}$-bundles over $K$.

\section{Strict Comparison}\label{sec:SC come on and raise up}

For a $C^{*}$-algebra $B$ and $x,y\in B_{+}$, we say that $x$ is Cuntz subequivalent to $y$, and we write $x\lesssim y$ if there is a sequence $r_{n}\in B$ with $\|x-r_{n}yr_{n}^{*}\|\to_{n\to\infty}0$. We say that $x$ is Cuntz equivalent to $y$ if $x\lesssim y$ and $y\lesssim x$. We let $\text{Cu}(A)$ be the Cuntz equivalence classes of elements of $(A\otimes \bK)_{+}$. The relation $\lesssim$ then descends to a partial ordering on $\text{Cu}(A)$.  See \cite{CowardElliottIvanescu}; a recent survey is given in \cite{gardella2022moderntheorycuntzsemigroups}.

For a $2$-quasitrace $\tau$ on $A$, we set $d_{\tau}(a)=\mu_{a,\Tr\otimes\tau}((0,+\infty))$. If $K$ is a family of $2$-quasitraces on $A$, we say that $A$ has \emph{strict comparison with respect to $K$} if for every $n\in \bN$ and  $a,b\in (\bM_{n}(A))_{+}$  with $d_{\tau}(a)<d_{\tau}(b)$ for every $\tau\in K$, we necessarily have that $a$ is Cuntz subequivalent to $b$. In this section, we prove that selflessness with respect to a weak$^{*}$-compact, faithful family of traces $K$ implies strict comparison with respect to $K$. Our strategy follows that of Robert \cite[Theorem 3.1]{robert2023selfless} and \cite[Proposition 6.3.2] {robert2012classification}, building off of an argument of R\o rdam that $C^{*}_{\lambda}(\bF_{\infty})$ has strict comparison (as presented in \cite[Proposition 6.3.2]{robert2012classification}).

Our starting point is the following minor modification of \cite[Proposition 2.4]{WinterPure}, we include a proof for completeness. 

\begin{lem}\label{lem: CSE give yourself room}
Let $A$ be a $C^{*}$-algebra and $K$ a weak$^*$-compact set of traces. Suppose the following holds: whenever $n\in \bN$ and $a,b\in M_{n}(A)_{+}$ have the property that there exists $\varepsilon,\delta\in (0,+\infty)$ with \[\inf_{\tau\in K}\mu_{b,\tr\otimes\tau}((\delta,\infty))-\mu_{a,\tr\otimes \tau}((\varepsilon,\infty))>0,\] then $(a-\epsilon)_+$ is Cuntz subequivalent to $b$.  Then $A$ has strict comparison by elements of $K$.
\end{lem}

\begin{proof}
Fix $n\in \bN$ and $x,y\in \bM_{n}(A)_+$ with $d_{\tr\otimes \tau}(x)<d_{\tr\otimes \tau}(y)$ for all $\tau\in K$. 

Let $\varepsilon>0$, and fix $h_{\varepsilon}\in C([0,+\infty))_{+}$ with $1_{[2\varepsilon,\infty)}\leq h_{\varepsilon}\leq 1_{(\varepsilon,\infty)}$. Then 
\[ d_{\tr\otimes \tau}(y)-(\tr\otimes \tau)(h_{\varepsilon}(x))\geq \mu_{y,\tr\otimes \tau}((0,\infty))-\mu_{x,\tr\otimes \tau}((\varepsilon,\infty))>0 \] for all $\tau\in K$. By compactness of $K$ and lower semicontinuity of $\tau\mapsto d_{\tr\otimes \tau}(y)-(\tr\otimes \tau)(h_{\varepsilon}(x))$, there is some $\eta>0$ so that $d_{\tr\otimes \tau}(y)-\tr\otimes \tau(h_{\varepsilon}(x))\geq \eta$ for all $\tau\in K$.

Now for each $\tau\in K$, there is a $\delta_{\tau}>0$ so that 
\[\mu_{y,\tr\otimes\tau}([\delta_{\tau},\infty))-\tr\otimes \tau(h_{\varepsilon}(x))>\frac{\eta}{2}.\]

Let $k_\tau\in C([0,+\infty))_{+}$ with $1_{[2\delta_\tau,\infty)}\leq k_{\tau}\leq 1_{(\delta_\tau,\infty)}$.  We may find a neighborhood $\mathcal{O}_{\tau} \subseteq K$ of $\tau$ so that 
\[\mu_{y,\tr\otimes\widetilde{\tau}}([\delta_{\tau}/2,\infty))-(\tr\otimes \widetilde{\tau})(h_{\varepsilon}(x))>\frac{\eta}{2}, \textnormal{ for all $\widetilde{\tau}\in \mathcal{O}_{\tau}$.}\]
By compactness, we may find $\tau_{1}, \ldots, \tau_{n} \in K$ so that $K$ is covered by $\mathcal{O}_{\tau_{1}}, \ldots, \mathcal{O}_{\tau_{n}}$. Set $\delta=\frac{1}{2}\min(\delta_{\tau_{1}},\ldots,\delta_{\tau_{n}})$.

Then
\[\mu_{y,\tr\otimes \tau}([\delta,\infty))-\mu_{x,\tr\otimes \tau}([2\varepsilon,\infty))>\eta/2, \textnormal{ for all $\tau\in K$.}\]
Hence by assumption, $(x-2\varepsilon)_{+}$ is Cuntz subequivalent to $y$. 
Thus we may find an $r\in A$ so that $\|(x-2\varepsilon)_{+}-ryr^{*}\|<\varepsilon$. Thus $\|x-ryr^{*}\|<3\varepsilon$, which shows $x \precsim y$.
\end{proof}

We collect the following fact here, which is an important step in R\o rdam's argument that $C^{*}_{\lambda}(\bF_{\infty})$ has strict comparison. We follow the reasoning as given in \cite[Proposition 6.3.2]{robert2012classification}.

\begin{lem}\label{lem: supp proj estimate implies CSE}
Let $A$ be $C^{*}$-algebra, and let $a,b\in A_{+}$. Suppose that $M$ is a von Neumann algebra and $\Theta\colon A\to M$ is an injective $*$-homomorphism. Suppose that $\varepsilon,\delta>0$, satisfy 
\[\alpha:=\|1_{[0,\delta]}(\Theta(b))1_{[\varepsilon,\infty)}(\Theta(a))\|<1.\]
Define $g_{\delta}\colon [0,+\infty)\to [0,+\infty)$ by $g_{\delta}(t)=\min(\delta^{-2}t,t^{-1})$ (with the understanding that $g_{\delta}(0)=0$). Then
\[(1-\alpha^{2})(a-\varepsilon)_{+}\leq (a-\varepsilon)_{+}^{1/2}g_{\delta}(b)^{1/2}bg_{\delta}(b)^{1/2}(a-\varepsilon)_{+}^{1/2}.\]
In particular, $(a-\varepsilon)_{+}$ is Cuntz subequivalent to $b$. 
\end{lem}

\begin{proof}
We view $A\subseteq M$ via the map $\Theta$. 
Set $p=1_{[\delta,\infty)}(b)$, $q=1_{[\varepsilon,\infty)}(a)$ and $\alpha=\|(1-p)q\|<1$. From the fact that $q(1-p)q\leq \alpha^{2}q$, we get $(1-\alpha^{2})q\leq qpq$, and thus
\[(1-\alpha^{2})(a-\varepsilon)_{+}\leq (a-\varepsilon)_{+}^{1/2}p(a-\varepsilon)_{+}^{1/2}.\]
Define $f_{\delta}\colon [0,+\infty)\to [0,+\infty)$ by $f_{\delta}(t)=tg_{\delta}(t)$. Then:
\[(1-\alpha^{2})(a-\varepsilon)_{+}^{1/2}\leq (a-\varepsilon)_{+}f_{\delta}(b)(a-\varepsilon)_{+}^{1/2}=(a-\varepsilon)_{+}g_{\delta}(b)^{1/2}bg_{\delta}(b)^{1/2}(a-\varepsilon)_{+}^{1/2}. \qedhere \]
\end{proof}

To verify the above criterion in the context of free independence, we use the following quick consequence of \cite{VoiculescuFreeMulti}, which shows that we can quantitatively estimate the norm of a product of freely independent projections in terms of how far apart they are in traces. 

\begin{prop}\label{prop: uniform S transform estimates}
There is a function $\eta\colon (0,1]\to [0,1)$ with the following property. For all $t>0$, and all freely independent projections $p$ and $q$ in a tracial von Neumann algebra $(M,\tau)$ with $\tau(q)-\tau(p)\geq t$, we have $\|(1-q)p\|\leq \eta(t)$. 
\end{prop}

\begin{proof}
Let $(M,\tau)$ be any tracial von Neumann algebra containing freely independent projections $p$ and $q$. Set $\alpha=\tau(p)$ and $\beta=\tau(q)$. By \cite[Example 2.8]{VoiculescuFreeMulti}, we have that 
\[\|(1-q)p\|=\left(1-\alpha-\beta+2\alpha\beta+2\sqrt{\alpha\beta(1-\alpha)(1-\beta)}\right)^{1/2}.\]
Set $\Delta=\{(\alpha,\beta)\in [0,1]^{2}:\alpha\leq \beta\}$, and define $f\colon \Delta\to [0,1]$ by 
\[ f(\alpha,\beta)=1-\alpha-\beta+2\alpha\beta+2\sqrt{\alpha\beta(1-\alpha)(1-\beta)}. \] 
By calculus, we see that the maximum of $f$ on $\Delta$ is $1$ and occurs only at points of the form $(\alpha,\alpha)$ for $0\leq \alpha\leq 1$. By the compactness of $\Delta$, if we define $\eta$ by
\[\eta(t):=\sup_{(\alpha,\beta)\in \Delta:\beta-\alpha\geq t}f(\alpha,\beta)^{1/2},\]
then $\eta(t)<1$ for all $t>0$. 
\end{proof}

We note that the previous two results imply the following.

\begin{lem}\label{lem:CSE in UFP}
Let $A$ be a unital $C^{*}$-algebra and $K\subseteq \cT(A)$ weak$^{*}$-compact and faithful. Let $a,b\in A_{+}$ and suppose that $\varepsilon,\delta,\kappa>0$ satisfy that
\[\mu_{b,\tau}((\delta,\infty))-\mu_{a,\tau}((\varepsilon,\infty))\geq \kappa, \text{ for all $\tau\in K$.}\]
Let $v$ be the generator of $C^{*}_{\lambda}(\bZ)$ inside $(A,K)*(C^{*}_{\lambda}(\bZ),\tau_{\bZ})$.
Then with $\eta$ as in Proposition \ref{prop: uniform S transform estimates},
\[(1-\eta(\kappa)^{2})(a-\varepsilon)_{+}\leq (a-\varepsilon)_{+}^{1/2}vg_{\delta}(b)^{1/2}bg_{\delta}(b)^{1/2}v^{*}(a-\varepsilon)_{+}^{1/2}.\]
In particular, $(a-\varepsilon)_{+}$ is Cuntz subequivalent to $b$ in $(A,K)*(C^{*}_{\lambda}(\bZ),\tau_{\bZ})$.
\end{lem}

\begin{proof}
Since $\{\tau*\tau_{\bZ}:\tau\in K\}$ is a faithful family of traces on $(A,K)*(C^{*}_{\lambda}(\bZ),\tau_{\bZ})$, it suffices to show
\[(1-\eta(\kappa)^{2})\pi_{\tau}((a-\varepsilon)_{+})\leq \pi_{\tau}((a-\varepsilon)_{+}^{1/2})v\pi_{\tau}(g_{\delta}(b)^{1/2}bg_{\delta}(b)^{1/2})v^{*}\pi_{\tau}((a-\varepsilon)_{+}^{1/2}), \text{ for every $\tau\in K.$}\]
View $\pi_{\tau}(A)*C^{*}_{\lambda}(\bZ)\subseteq M_{\tau}*L(\bZ)$ where $M_{\tau}=\overline{\pi_{\tau}(A)}^{SOT}$. Then by Lemma \ref{lem: supp proj estimate implies CSE}, it suffices to show that 
\[\|v1_{[0,\delta]}(\pi_{\tau}(b))v^{*}1_{[\varepsilon,\infty)}(\pi_{\tau}(a))\|\leq \eta(\kappa).\]
But this follows from our assumptions on $\kappa$, Proposition \ref{prop: uniform S transform estimates}, and the fact that the projections $v1_{(\delta,\infty)}(\pi_{\tau}(b))v^{*}$ and $1_{[\varepsilon,\infty)}(\pi_{\tau}(a))$ are freely independent. 
\end{proof}

To simplify the proof that selflessness with respect to a family of traces implies strict comparison, it will be helpful to note that selflessness is preserved under matrix amplifications.

\begin{prop}\label{prop: matrix amp}
Let $A$ be a unital $C^{*}$-algebra and $K\subseteq \cT(A)$  weak$^{*}$-compact and faithful. If $(A,K)$ is selfless, then so is $(\bM_{n}(A),\tr\otimes K)$.     
\end{prop}

\begin{proof} 
By Theorem \ref{free product of selfless and arbritary thing}, there is an embedding
\[(A,K)\ast (\mathcal{C}_{n^2},\tau_{\mathcal{C}})\to (A,K)_\mathcal{U}\]
extending the canonical embedding $A \rightarrow A_\mathcal U$.

Label the generating semicirculars of $C_{n^2}$ as $s_{ij}$ for $i, j \in [n]$. Let $E_{ij}$ be matrix units in $\mathbb{M}_n$. Now as in the proof of Theorem \ref{thm: matricial reduction}, we get that
\[\widetilde{s}=\frac{1}{\sqrt{n}}\Big(\sum_{j=1}^{n}E_{jj}\otimes s_{jj}+\sum_{1\leq i<j\leq n}(E_{ij}\otimes s_{ij}+E_{ji}\otimes s_{ij})\Big)\in \bM_{n}((A,K)\ast (C_\lambda^*(\mathbb{F}_{n^2}), \tau_{\mathbb F_{n^2}}))\]
along with the copy of $M_n(A)$ generates a copy of $(\mathbb{M}_n(A), \tr_n\otimes K)\ast (\mathcal{C},\tau_\mathcal{C})$ inside $\mathbb{M}_n(A)_\mathcal{U}$.
\end{proof}

We will later shown in Theorem \ref{cor: bundle cor}(\ref{item: center-valued trace}) that there is a canonical center-valued trace $\bE\colon A\to C(K)$. Note by Remark \ref{rem: GJKERP}, we know that $(A,K)$ is selfless if and only if $(A,\bE)$ is selfless in the sense of \cite{gao2026selflessccorrespondencesoperatorvalued}. So  \cite[Theorem 7.8(v)]{gao2026selflessccorrespondencesoperatorvalued} would have given the same conclusion. We note this is essentially the same proof; ours is just tailored to our more specific set up. In particular, the main tool in both proofs is Toeplitz exactness \cite{gao2026toeplitz}.

Putting all these different tools together, we are able to show that if $(A,K)$ is selfless, then $A$ has strict comparison.

\begin{thm}\label{thm: finally we get strict comparsion}
Let $A$ be a unital $C^*$-algebra and $K \subseteq \cT(A)$ a weak$^*$-compact and faithful.  Suppose $(A,K)$ is selfless. Then $A$ has strict comparison by traces in $K$. 
\end{thm}

\begin{proof}
Let $a,b\in M_{n}(A)$ and suppose that $\varepsilon,\delta>0$ satisfy that 
\[\kappa:=\inf_{\tau\in K}\mu_{b,\tr\otimes \tau}((\delta,\infty))-\mu_{a,\tr\otimes \tau}((\varepsilon,\infty))>0.\]
By Lemma \ref{lem: CSE give yourself room}, it suffices to show that $(a-\varepsilon)_{+}$ is Cuntz subequivalent to $b$. By Proposition \ref{prop: matrix amp}, we may assume that $n=1$. 

By selflessness, we may find a cofinal ultrafilter $\mathcal{U}$ on a direct set $\Xi$ so that $(A,K)*(C^{*}_{\lambda}(\bZ),\tau_{\bZ})$ embeds into $(A_\mathcal{U},K_{\mathcal{U}})$ in a way extending the diagonal embedding. 
Then it suffices to show that $(a-\varepsilon)_{+}$ is Cuntz subequivalent to $b$ in $A_\mathcal{U}$.
Since $(A,K)*(C^{*}_{\lambda}(\bZ),\tau_{\bZ})$ embeds into $(A_\mathcal{U},K_{\mathcal{U}})$ in a way extending the diagonal embedding, it suffices to show that $(a-\varepsilon)_{+}$ is Cuntz subequivalent to $b$ in $(A,K)*(C^{*}_{\lambda}(\bZ),\tau_{\bZ})$. This follows from Lemma \ref{lem:CSE in UFP}.
\end{proof}

\section{Structural consequences of selflessness with respect to a family of traces}

In this section, we explore the main structural consequences of selflessness with respect to a family of traces.
We need the following consequence of a theorem of Choi \cite[Lemma 2.2]{ChoiEstimate}, which was also used in \cite[Section 3]{AvitzourFree} for similar purposes.

\begin{prop}\label{prop: Choi fact}
Let $(A,\varphi)$ be a $C^{*}$-probability space. Let $v$ be the generator of $C^{*}_{\lambda}(\bZ)$ in $(A,\varphi)*(C^{*}_{\lambda}(\bZ),\tau_{\bZ}).$ Then for every $a\in A$ and every $n\in \bN$ we have 
\[\frac{1}{n}\Big\|\sum_{j=1}^{n}v^{j}(a-\varphi(a))v^{-j}\Big\|\leq \frac{4\|a\|}{\sqrt{n}}.\]
\end{prop}

\begin{proof}
Set $b=a-\varphi(a)$, $(\cK_{1},\xi_{1})=(L^{2}(A,\varphi),[1])$, $(\cK_{2},\xi_{2})=(\ell^{2}(\bZ),\delta_{e})$, and  $(\cH,\xi)=(\cK_{1},\xi_{1})*(\cK_{2},\xi_{2})$. Inside of $\cH,$ define 
\[\cH_{0}=\bigoplus_{n\geq 1}\bigoplus_{\substack{j\colon [n]\to \{1,2\},\\ \text{ j is alternating},\\ j(1)=2}}\bigotimes_{i=1}^{n}\cK_{j(i)}^{o},\]
\[\cH_{1}=\bC\xi \oplus \bigoplus_{n\geq 1}\bigoplus_{\substack{j\colon [n]\to \{1,2\},\\ \text{ j is alternating},\\ j(1)=1}}\bigotimes_{i=1}^{n}\cK_{j(i)}^{o}.\]
Then $\cH=\cH_{0}\oplus \cH_{1}$,  $v^{k}\cH_{1}\subseteq \cH_{0}$ if $k\ne 0$, and $b\cH_{0}\subseteq \cH_{1}$.  Hence, by \cite[Lemma 2.2]{ChoiEstimate} (see also \cite[Lemma in Section 3]{AvitzourFree}), we have 
\[\frac{1}{n}\Big\|\sum_{j=1}^{n}v^{j}(a-\varphi(a))v^{-j}\Big\|\leq \frac{2\|b\|}{\sqrt{n}}\leq \frac{4\|a\|}{\sqrt{n}}.\qedhere \]
\end{proof}

Recall that a $C^{*}$-algebra $A$ has the \emph{quotient tracial state (QTS) property} if every quotient has a tracial state. 
We collect some properties that are quick from the above result of Choi. Namely, we can deduce a uniform Dixmier averaging property. We also collect numerous properties that will hold for a selfless pair $(A,K)$, some of which will be proved in later sections. Recall that if $A$ is a unital $C^{*}$-algebra and $n\in \bN$, then $A$ has  stable rank at most $n$ (as defined in \cite{Rieffel1983}) if the set of $a=(a_{1},\cdots,a_{n})\in A^{n}$ which generate $A$ as a left ideal is dense in $A^{n}$. By definition, the  stable rank is the minimal $n$ for which this holds. We leave it as an exercise to show that $A$ has  stable rank at most $n$ if for every $b=(b_{1},\cdots,b_{n})\in A^{n}$ and every $\varepsilon>0$, there are $a=(a_{1},\cdots,a_{n})\in A^{n}$ and $x=(x_{1},\cdots,x_{n})\in A^{n}$ with 
\[\max_{1\leq i\leq n}\|b_{i}-a_{i}\|<\varepsilon,\]
\[\Big\|1-\sum_{j=1}^{n}x_{j}a_{j}\Big\|<\varepsilon.\]
From this, it is direct to show that $A$ has  stable rank at most $n$ if and only if its ultrapower does, that  stable rank at most $n$ passes to inductive limits, and that if $A$ has  stable rank at most $n$ then the separable $C^{*}$-subalgebras of stable rank at most $n$ are cofinal among all separable $C^{*}$-subalgebras. See also \cite{FarahRordam2017} for explicit proofs of these.

\begin{thm}\label{cor: bundle cor}
Let $A$ be a unital $C^{*}$-algebra and $K$ a weak$^{*}$-compact faithful set of traces on $A$.  If $(A, K)$ is selfless, then:
\begin{enumerate}[(i)]
    \item there is a unique $*$-homomorphism $\phi\colon C(K)\to A$ so that $\tau(\phi(f))=f(\tau)$ for every $f\in C(K)$. 
    Further, $\phi(C(K))=Z(A)$. \label{item: continuous functions identify center}
    \item There is a unique center-valued trace $\mathbb{E}\colon  A\to Z(A)\cong C(K)$. Further, $\mathbb E$ satisfies that $\mathbb{E}(a)(\tau)=\tau(a)$ for all $\tau\in K$. \label{item: center-valued trace}
     \item There is uniform Dixmier averaging onto $\mathbb E$. That is, for each $\varepsilon>0$ and $a\in A$ there are unitaries $u_1,\dots, u_n\in U(A)$ with
     \[\Big\|\frac{1}{n}\sum_{i\leq n} u_i^*a u_i - \mathbb E(a)\Big\|\leq \varepsilon,\]\label{item: cor UDA}
     \item $\cT(A)$ is a Bauer simplex and $\Ext(\cT(A))=K$,  \label{item: cor Bauer}
    \item $A$ has the QTS property, \label{item: cor QTS}
   
    \item\label{item: JRW selfless bundle} The uniform tracial completion of $(A,K)$ is a selfless $W^*$-bundle in the sense of Jekel-Ryder-White (\cite{JRW}). This means there is an embedding into the tracial ultrapower
    \[(A,K)\ast (C_\lambda^*(\mathbb{Z}),\tau_\mathbb{Z})\to (A,K)^\mathcal{U}\]
    preserving the diagonal and all the traces. \label{item: UTC is selfless}
     \item $A$ has strict comparison by elements of $K$. \label{item:strict comparison}
    \item The GNS $C^*$-algebras $\pi_\tau(A)$ for $\tau\in K$ are all selfless.\label{selfless-fibres}
     \item $\tau\mapsto \ker(\pi_{\tau})$ gives a bijection between $K$ and the maximal ideals of $A$, \label{item: maximal ideals}
    \item $A$ has stable rank at most  2. \label{item:tsr at most 2}
    \end{enumerate}
\end{thm}

\begin{proof}
First let $(A,K)\ast (C_\lambda^*(\mathbb{
Z}),\tau_\mathbb{Z})$ act on $\bigoplus_K L^{2}((A,\tau)*(C^{*}_{\lambda}(\bZ),\tau_{\bZ})\subseteq \bigoplus_{\tau\in K}\mathcal{F}_{\tau}$ as in Section \ref{subsec: toepltiz}.  For $a \in A$, let $\operatorname{ev}_a$ be the operator on $L^{2}((A,\tau)*(C^{*}_{\lambda}(\bZ),\tau_{\bZ}))$ that acts on $(\xi_\tau)$ by sending it to $(\tau(a)\xi_\tau)$. Then   by Proposition \ref{prop: Choi fact} we have 
\[\begin{aligned}
\Big\|\frac{1}{n} \sum_{i\leq n} u^i a u^{-i}-\operatorname{ev}_a\Big\|&=\sup_{\tau\in K}\Big\|\frac{1}{n} \sum_{i\leq n} u_\tau^i \pi_\tau(a) u_\tau^{-i}-\tau(a)\Big\|\\
&\leq \frac{4}{\sqrt{n}} \sup_\tau\|\pi_\tau(a)\|\\
& = \frac{4\|a\|}{\sqrt{n}}.
\end{aligned}\]
Since we have an embedding $(A,K)\ast (C_\lambda^*(\mathbb{Z}),\tau_\mathbb{Z})\to A_\mathcal{U}$, we can write $u\mapsto (u_k)\in A_U$ and hence find a $k,n$ with
\[\Big\|\frac{1}{n} \sum_{i\leq n} u_k^i a u_k^{-i}-\operatorname{ev}_a\Big\|\leq \varepsilon.\]
In particular $\operatorname{ev}_a$ belongs to $A$. Note that there is a copy of $C(K)$ in $B(\bigoplus_\tau L^{2}((A,\tau)*(C^{*}_{\lambda}(\bZ),\tau_{\bZ}))$ where $f\in C(K)$ acts on $(\xi_\tau)$ by sending it to $(f(\tau)\xi_\tau)$. By the Stone-Weierstrass theorem, $\operatorname{ev}_a$ generates this copy. So $C(K)\subset Z(A)$. 

(\ref{item: continuous functions identify center}): We constructed an inclusion $\phi:C(K) \to Z(A)$ above. 

We now prove it is unique. By faithfulness of the family $\{\pi_{\tau}\}_{\tau\in K}$, it suffices to show that $\pi_{\tau}(\phi(f))=f(\tau)$ for every $f\in C(K)$. It suffices to show this for $f\in \cU(C(K))$. If $f\in \cU(C(K))$, then
\[\tau(|\pi_{\tau}(\phi(f))-f(\tau)|^{2})=2-2\Re(\overline{f(\tau)}\phi(f))=0,\]
since $\tau(\phi(f))=f(\tau)\in S^{1}$. Since $\tau$ is faithful on $\pi_{\tau}(A)$, this forces that $\pi_{\tau}(\phi(f))=f(\tau)$. 
Finally, by Dixmier averaging, the center of $A$ must exactly be $\phi(C(K))$. 

(\ref{item: center-valued trace}) The map $\mathbb{E}:A\to C(K)$ defined by sending $a\mapsto \operatorname{ev}_a$ is the desired center valued trace. It is unique due to Dixmier averaging.

(\ref{item: cor UDA}): Already proven.

(\ref{item: cor Bauer}): First note that $K$ only contains extremal traces. Indeed, if $\tau_1, \tau_2 \in \cT(A)$ and $\tau = \frac12(\tau_1 + \tau_2) \in K$, then $\tau_1$ and $\tau_2$ vanish on $\ker(\pi_\tau)$ and hence induces traces on $\pi_\tau(A)$.  As $\pi_\tau(A)$ has Dixmier averaging, $\tau$ is the unique trace on $\pi_\tau(A)$, so $\tau_1 = \tau_2 = \tau$.

Set $C=\overline{\co}^{wk^{*}}(K)$. By Milman's partial converse \cite[Theorem V.7.8]{Conway}, it suffices to show that $C=\cT(A)$. If this is false, then by separating Hahn-Banach \cite[Theorem IV.3.13]{Conway}, we may find a $\chi\in \cT(A)$, real numbers $\alpha<\beta$, and a weak$^{*}$-continuous linear function $L\colon A^{*}\to \bC$ so that 
\begin{equation}\label{eqn: HBFTW}
\Re(L(\tau))<\alpha<\beta\leq \Re(L(\chi)), \text{ for all $\tau\in K$.}
\end{equation}
By \cite[Theorem V.1.3]{Conway}, we may find an $a\in A$ so that $L(\varphi)=\varphi(a)$ for all $\varphi\in A^{*}$. Replacing $a$ with $\frac{a+a^{*}}{2}$, we may assume that $a\in A_{s.a.}$. Then (\ref{item: cor UDA}) and (\ref{eqn: HBFTW}) imply that there are unitaries $u_1\dots u_n$ with
\[\Big\|\frac{1}{n}\sum_{i\leq n} u_i a u_i^*\Big\| < \|\mathbb E(a)\|+(\beta - \alpha) \leq \beta.\]
On the other hand, 
\[\Big\|\frac{1}{n}\sum_{i\leq n} u_i a u_i^*\Big\| \geq \chi\Big(\frac{1}{n}\sum_{i\leq n} u_i a u_i^*\Big) = \chi(a) \geq \beta, \]
which is a contradiction.

(\ref{item: cor QTS}): This follows from (\ref{item: cor UDA}) and \cite[Theorem 1]{OzawaQTS}.

(\ref{item: UTC is selfless}):  This follows from composing the map $(A, K) \ast (C_\lambda^*(\mathbb Z), \tau_\mathbb Z) \to (A, K)_\mathcal U$ from Definition~\ref{defn:plain selflessness} with the quotient map $(A, K)_\mathcal U \rightarrow (A, K)^\mathcal U$.

(\ref{item:strict comparison}):
Already proven in Theorem~\ref{thm: finally we get strict comparsion}.

(\ref{selfless-fibres}): 
By Dixmier averaging, we have that $\pi_{\tau}(A)$ is simple and monotracial for all $\tau\in K$. The  asymptotically free Haar unitaries produces a non-trivial free product in the tracial ultraproduct of $\pi_{\tau}(A)$, forcing infinite dimensionality. We will prove that  $\pi_\tau(A)$ also has strict comparison for all $\tau\in K$. Then by \cite[Theorem~1.1]{robert2026strictcomparisonselflessness}, we get this is selfless. 

To see strict comparison, by Proposition~\ref{prop: matrix amp}, $(M_n(A), \mathrm{tr} \otimes K)$ is selfless, so it suffices to show that if $a, b \in \pi_\tau(A)_+$ are such that $d_\tau(a) < d_\tau(b)$, then $a \precsim b$. Fix $\varepsilon > 0$ and let $h \in C_0([0, \infty))$ be such that $\chi_{(\varepsilon, \infty)} \leq h \leq \chi_{(0, \infty)}$.  Let $\tilde a, \tilde b \in M_n(A)_+$ be lifts of $a$ and $b$ and note that
\[ 
    U = \{\tilde\tau \in K : \tilde\tau(h(a)) < d_{\tilde\tau}(b) \} 
\]
is an open set by the lower semicontinuity of $\tilde\tau \mapsto d_{\tilde\tau}(\tilde b)$ and $\tau \in U$ since $\tau(h(a)) \leq d_\tau(a)$.  Note that for each $\tilde\tau \in K$, if $f(\tilde\tau) = 0$, then
\[
    d_{\tilde\tau}(f (a - \varepsilon)_+) = 0 < 1 = d_{\tilde\tau}(f \tilde b + (1 - f)),
\]
and if $f(\tilde\tau) \neq 0$, then $\tilde\tau \in U$, so
\[ 
    d_{\tilde\tau}(f (\tilde a - \epsilon)_+) 
    < \tilde\tau(h(\tilde a)) < d_{\tilde\tau}(\tilde b) = d_\tau(f \tilde b) \leq d_{\tilde\tau}(f\tilde b + (1 -f)).      
\]
As $A$ has strict comparison with respect to $K$, we have $(\tilde a - \varepsilon)_+ \precsim b$.  Applying $\pi_\tau$ and recalling $f(\tau) = 1$, we have $(a - \varepsilon)_+ \precsim b$ in $\pi_\tau(A)$.  Since $\varepsilon > 0$ was arbitrary, $a \precsim b$.

(\ref{item: maximal ideals}): By (\ref{selfless-fibres}) and \cite[Theorem~3.1]{robert2023selfless}, we have that $A/\ker(\pi_{\tau})$ is simple for each $\tau\in K$, and thus $\ker(\pi_{\tau})$ is maximal for each $\tau\in K$.  For injectivity, note that by (\ref{selfless-fibres}) and \cite[Theorem~3.1]{robert2023selfless}, for each $\tau \in K$, $\pi_\tau(A)$ has a unique trace.  If $\sigma \in K$ and $\ker(\pi_\sigma) = \ker(\pi_\tau)$, then $\sigma$ induces a trace on $\pi_\tau(A)$ and hence $\sigma = \tau$.  To see surjectivity, let $I$ be a maximal ideal of $A$. Then by (\ref{item: cor QTS}) we can find an extremal trace $\tau$ on $A$ with $\tau|_{I}=0$. By (\ref{item: cor Bauer}), we have that $\tau\in K$. Thus $I\subseteq \ker(\pi_{\tau})$, and by maximality we conclude that $J=\ker(\pi_{\tau})$. 

(\ref{item:tsr at most 2}):  Consider the trace-kernel extension
\[0\to J\to A_\mathcal{U}\to (A,K)^\mathcal{U}\to 0.\]
Since the tracial completion of $(A,K)$ is a selfless $W^*$-bundle, in the sense of \cite{JRW} by \ref{item: JRW selfless bundle}, we get that $(A,K)^\mathcal{U}$ has stable rank $1$. Indeed, this is a quotient of the norm ultrapower of the tracial completion, which has stable rank $1$ since stable rank 1 passes to ultraproducts and quotients.  

By the proof of \cite[Lemma 6.11]{CarrionGabeSchafhauserTikuisisWhite2023}, $J$ is separably stable.  Note in particular that the hypotheses there are only used to show strict comparison with respect to traces.  In our case, this follows from \ref{item:strict comparison}.  By \cite[Theorem 6.4]{Rieffel1983}, every stable $C^*$-algebra has stable rank at most 2, and by \cite[Theorem 5.1]{Rieffel1983}, stable rank at most 2 is preserved by inductive limits.  So $J$ has stable rank at most 2.  Then \cite[Theorem 4.11]{Rieffel1983} gives
\[\operatorname{sr}((A,K)_\mathcal{U})\leq \max( \operatorname{sr}(J), \operatorname{sr}((A,K)^\mathcal{U})+1)=2.\]
It follows that $A$ has stable rank 2.  Indeed, if $a, b \in A$ and $\epsilon \in (0, 1)$, there are $c, d, x, y \in A_\mathcal U$ with $\|a - c\| < \epsilon$, $\|b - d\| < \epsilon$, and $xc + yd = 1$.  Lifting these elements to representing sequences $(c_n)$, $(d_n)$, $(x_n)$, and $(y_n)$ in $A$, for some $n$, we have $\|a - c_n\| < \epsilon$, $\|b - d_n\| < \epsilon$, and $\|x_n c_n + y_n d_n - 1\| < \epsilon$.  The latter implies $c_n$ and $d_n$ generate $A$ as a left ideal, so $A$ has stable rank at most 2.
\end{proof}

\begin{rem}
    Note that our conditions do not force $A$ to be a continuous tracial $C^*$-bundle over $K$. Indeed, the GNS of each trace doesn't need to be the fiber at that point. In fact, Theorem \ref{central-ext} gives us central extensions of PHP groups are selfless, but these are not known to be bundles if the PHP group isn't exact. Additionally, Proposition \ref{prop:bundles GTFOH} gives explicit examples of uniformly selfless pairs $(A,K)$ where $A$ is not a continuous tracial $C^*$-bundle over $K$. 
\end{rem}

\begin{rem}
    Note that stable rank $2$ is optimal. Indeed, for any unital $C^*$-algebra $A$, the trivial bundles $C[0,1]^2\otimes A$ always  has stable rank at least 2 by \cite[Theorem~5.3]{NagisaOsakaPhillips2001}. Also, the bundle $C[0,1]\otimes A$ has stable rank at least 2 if $K_1(A)\neq 0$ by \cite[Proposition~5.1]{NagisaOsakaPhillips2001}. So for $A=C_r^*(\mathbb{F}_\infty)$ we get this would be optimal via Pimsner and Voiculescu's $K$-theory computation in \cite{PimsnerVoiculescu}.  In fact, $C[0,1]\otimes A$ has stable rank $1$ if and only if $A$ has no $K_1$-obstructions (all ideals $I$ of $A$ satisfy $K_1(I)=0$), \cite[Theorem 1.3]{AntoineBosaPereraPetzka2014}.
\end{rem}

\section{Tracial pureness and pureness}

We recall the definition of tracial pureness that first appeared in \cite[Section 2]{WinterPure}.
Recall that an element $a$ of a $C^{*}$-algebra is \emph{full} if the closed two-sided ideal generated by $a$ is all of $A$.  

\begin{defn}\label{defn: tracial pure}
    Let $A$ be a unital $C^{*}$-algebra. We say that $A$ is \emph{tracially divisible} if for every full $a\in \bM_{n}(A)_{+}$ with $\|a\|\leq 1$ and for every $\varepsilon>0$, there are a $k\in \bN$ and a cpc order zero $\phi\colon \bM_{k}(\bC)\to \overline{a\bM_{n}(A)a}$ so that $\tr\otimes \tau(\phi(1))>\tr\otimes \tau(a)-\varepsilon$ for all $\tau\in \cT(A)$. We say that $A$ is \emph{tracially pure} if $A$ has strict comparison by traces and if it is tracially divisible. 
\end{defn}

A few remarks about the definition: Winter requires only strict comparison by quasitraces. In our examples, we will always have strict comparison by traces,  and by a slight modifications to the proof of \cite[Proposition 2.4]{EvingtonEtAl2026}, this implies that all quasitraces are traces (see also \cite[Theorem 3.6]{NRStricComp} for a similar statement under a different convention for the definition of strict comparison). Winter also works only in the simple case, where fullness of $a$ is equivalent to $a$ being nonzero. There are various conventions one could take for tracial pureness in the case of $A$ being non-simple, the above definition is the correct one for our purposes.  Note that this notion of tracial pureness is also considered in \cite{EvingtonEtAl2026}, where it is shown to imply $K_1$-injectivity and pureness of the uniform tracial completion.

We use the following.

\begin{thm}[Theorem 2.3 and Remark 2.4 of \cite{thiel2026ranksoperatorspurenesscalgebras}] \label{thm:ThielAI}
    Suppose $A$ is a unital $C^{*}$-algebra. Suppose that for every $\varepsilon>0$, there are $n\in \bN$ and a full element $c\in \bM_{n}(A)_+$  with $\sup_{\tau\in \cT(A)}d_{\tau}(c)<\varepsilon$. Then for every $\varepsilon>0$, and every continuous affine function $f\colon \cT(A)\to (0,\infty)$ there is an $k\in \bN$ and an element $b\in \bM_{k}(A)_{+}$ with 
    \[\sup_{\tau\in \cT(A)}|d_{\tau}(b)-f(\tau)|<\varepsilon.\]
\end{thm}

\begin{cor}\label{cor: tracial purity}
    Suppose $A$ is a unital $C^{*}$-algebra with strict comparison by traces. Suppose that for every $\varepsilon>0$ there are $n\in \bN$ and $c\in \bM_{n}(A)_{+}$ with $0<d_{\tau}(c)<\varepsilon$ for every $\tau\in \cT(A)$. Then $A$ is tracially pure.
\end{cor}

\begin{proof}
First we claim that if $c\in \bM_{n}(A)_{+}$ and $d_{\tau}(c)>0$ for all $\tau\in \cT(A)$, then $c$ is full. By the lower semicontinuity of $\tau \mapsto d_{\tau}(c)$ and compactness of $\cT(A)$, we may find an $\eta>0$ with $d_{\tau}(c)\geq \eta$ for all $\tau\in \cT(A)$. So there is an $m\in \bN$ with $d_{\tau}(1_{\bM_{n}(A)})<d_{\tau}(c^{\oplus m})$ for all $\tau\in \cT(A)$. Hence, by strict comparison, we have that $1_{\bM_{n}(A)}$ is Cuntz subequivalent to $c^{\oplus m}$. Thus we can find $x_{1},\cdots,x_{m}\in \bM_{n}(A)$ with
\[\Big\|1_{\bM_{n}(A)}-\sum_{j=1}^{m}x_{j}cx_{j}^{*}\Big\|<1,\]
this implies that $1_{\bM_{n}(A)}$ is in the closed two-sided ideal generated by $c$. So $c$ is full.

Now fix $k\in \bN$, $a\in A_{+}$ full with $\|a\|\leq 1$ and $\varepsilon>0$. Since $a\geq 0$ and is full, we have that $\tau(a)>0$ for all $\tau\in \cT(A)$ (otherwise $a^{1/2}$ lies in the closed two-sided ideal $\{x\in A:\tau(x^{*}x)=0\}$). So by compactness, we may choose $\delta\in (0,\varepsilon/3)$ with $\tau(a)\geq \delta$ for all $\tau\in \cT(A)$. By Theorem \ref{thm:ThielAI} we may find $m\in \bN$ and $b\in \bM_{m}(A)_{+}$ with
\[\sup_{\tau\in \cT(A)}\left|d_{\tau}(b)-\frac{ \tau(a)-\delta/2}{k}\right|<\frac{\delta}{2k}.\]
So
\[\frac{\tau(a)-\delta}{k}<d_{\tau}(b)<\frac{\tau(a)}{k}, \text{ for all $\tau\in \cT(A)$.}\]
In particular, since $0\leq a\leq 1$ we have $d_{\tau}(b^{\oplus k})<\tau(a)\leq d_{\tau}(a)$ for all $\tau\in \cT(A)$. Thus by strict comparison we have that $b^{\oplus k}\lesssim a$. As in Lemma \ref{lem: CSE give yourself room}, we may choose an $\eta>0$ so that 
\[\mu_{b,\tau}([\eta,\infty))>d_{\tau}(b)-\frac{\delta}{4k}\]
for all $\tau\in \cT(A)$. Since $t^{1/l}\to_{\ell\to\infty}1$ uniformly on $[\eta,\|b\|]$ we may choose an $\ell\in \bN$ so that 
\[\tau(b^{1/\ell})>d_{\tau}(b)-\frac{\delta}{2k}>\frac{\tau(a)-2\delta}{k}.\]
for every $\tau\in \cT(A)$.
Thus
\[\frac{\tau(a)-2\delta}{k}<\tau(b^{1/\ell})\]
for every $\tau\in \cT(A)$. Since $b^{1/\ell}$ is equivalent to $b$, we have that $(b^{1/\ell})^{\oplus k}\lesssim a$. Hence by \cite[Proposition 1.12]{WinterPure}, there are a cpc order zero map $\varphi\colon \bM_{k}(\bC)\to \overline{aAa}$ and a $v\in \bM_{1,m}(A)$ with $v^{*}v=(b^{1/\ell}-\frac{\delta}{k})_{+}$ and $vv^{*}=\varphi(E_{11})$. Thus
\[\tau(\varphi(1))=k\tau\Big(\Big(b^{1/\ell}-\frac{\delta}{k}\Big)_{+}\Big)\geq k\tau(b^{1/\ell})-\delta>\tau(a)-3\delta>\tau(a)-\varepsilon.\]

Running the above argument in the above paragraph with $A$ replaced with $\bM_{n}(A)$ shows  that $A$ is tracially divisible. 
\end{proof}

We verify the above condition for the case of selflessness with respect to a family of traces. 

\begin{prop}\label{prop:Portmanteau for fun}
Let $A$ be a unital $C^{*}$-algebra and $K \subseteq \cT(A)$ weak$^{*}$-compact and faithful. Suppose that $(A,K)$ is selfless. Then for every $\varepsilon>0$, there is  $a\in A_{+}$ so that $\frac{\varepsilon}{8}<d_{\tau}(a)<\varepsilon$ for every $a\in A$ and  $\tau\in \cT(A)$.
\end{prop}

\begin{proof}
We may assume $A$ is separable.  Fix a free ultrafilter $\mathcal U$ on $\mathbb N$.  For $(\tau_n)_{n=1}^\infty \in K^\mathbb N$,  let $\tau_\mathcal U \in \cT(A_\mathcal U)$ denote the corresponding limit trace on  given by 
\[\tau_{\mathcal{U}}((x_{n})_{n\to\mathcal{U}})=\lim_{n\to\mathcal{U}}\tau_{n}(x_{n}).\]
Fix $u\in \cU(A_\mathcal{U})$ so that $\mu_{u,\tau_{\mathcal{U}}}$ is Lebesgue measure on the circle for  every $\tau\in K^{\bN}$ 
and so that $u$ is freely independent of $A$ for every $\tau_{\mathcal{U}}$.

Find a $k\in C(S^{1},[0,1])$ with $k_{*}(m)=\mathrm{Leb}_{[0,1]}$ where $m$ is Lebesgue measure on the circle. Consider the function
\[f_{\varepsilon}(x)=\begin{cases}
1, &\text{ if $0\leq t\leq \frac{\varepsilon}{2},$}\\
\frac{-2}{\varepsilon}(t-\frac{\varepsilon}{2})+1&\frac{\varepsilon}{2}\leq t\leq \varepsilon,\\
0,& \varepsilon\leq t\leq 1.
\end{cases}.\]
Let $\nu=(f_{\varepsilon})_{*}(\mathrm{Leb}_{[0,1]})$ and write $f_{\varepsilon}(k(u))=(a_{n})_{n\to\mathcal{U}}$ for a sequence $(a_{n})_{n}\in A^{\bN}$ with $0\leq a_{n}\leq 1$.  Note that we have that 
\[\lim_{n\to\mathcal{U}}\mu_{a_{n},\tau}=\nu\]
uniformly for $\tau\in K$. For $\delta\in (0,1)$ we have $\nu(\{\delta\})=0$ and thus by the Portmanteau theorem \cite[Theorem 11.1.1]{DudleyProb}, for every $\tau\in K^{\bN}$ we have that 
\[\lim_{n\to\mathcal{U}}\mu_{a_{n},\tau_{n}}((\delta,\infty))=\nu((\delta,\infty)), \text{ for every $\delta\in (0,1)$.} \]
Since this is true for \emph{every} sequence $(\tau_{n})_{n}\in K^{\bN}$ it follows that
\[\lim_{n\to\mathcal{U}}\sup_{\tau\in K}|\mu_{a_{n},\tau}((\delta,\infty))-\nu((\delta,\infty))|=0, \text{ for all $\tau\in K,\delta\in (0,1)$.}\]
Thus for every $\delta>0$ on a $\mathcal{U}$-large set of $n$ it follows that
\[\frac{1}{2}\nu((\delta,\infty))< \mu_{a_{n},\tau}((\delta,\infty))< 2\nu((\delta,\infty)).\]
For every $0<\delta<1$,
\[\frac{\varepsilon}{2}\leq \nu((\delta,\infty)\leq \varepsilon.\]
Thus for a $\mathcal{U}$-large set of $n$, $a=(a_{n}-\delta)_{+}$ does the job after replacing $\varepsilon$ with $\frac{\varepsilon}{2}$. 
\end{proof}

\begin{cor}\label{cor: tracial pure stuff}
Let $A$ be a unital $C^{*}$-algebra and $K\subseteq \cT(A)$ weak$^{*}$-compact and faithful. If $(A,K)$ is selfless, then $A$ is tracially pure.   
\end{cor}

\begin{proof}
By Theorem \ref{thm: finally we get strict comparsion} we know that $A$ has strict comparison.
 Proposition \ref{prop:Portmanteau for fun} verifies the additional hypothesis of Corollary \ref{cor: tracial purity} and hence $A$ is tracially pure.
\end{proof}

We remark that only uniform weak asymptotic freeness was needed to obtain Proposition \ref{prop:Portmanteau for fun}. Because of this, our proof of Corollary \ref{cor: tracial pure stuff} may be modified to obtain the following.

\begin{cor}
 Suppose $A$ is a unital $C^{*}$-algebra. Assume that $\cT(A)$ is faithful, and a Bauer simplex, and that $A$ has strict comparison by traces. If the uniform tracial completion is selfless in the sense of \cite{JRW}, then $A$ is tracially pure.    
\end{cor}

\subsection{Pureness in the case of continuous bundles}

We will see in this subsection that if $(A,\bE,K)$ is a continuous tracial $C^{*}$-bundle (in the sense of Definition \ref{defn: continuous tracial C*-bundle}), then $(A,K)$ is also pure. 
We recall the notion of pureness here.
\begin{defn}\label{defn: pure}
Let $A$ be a unital $C^{*}$-algebra. We say that $\text{Cu}(A)$ is \emph{almost unperforated} if whenever $n,k\in \bN$ and $a,b\in \bM_{n}(A)_{+}\setminus\{0\}$ satisfy $a^{\oplus (k+1)}\lesssim b^{\oplus k}$, we have that $a\lesssim b$. 
We say that $\text{Cu}(A)$ is \emph{almost divisible} if for all $n,k\in \bN$. all $\delta>0$, and all $a\in \bM_{n}(A)_{+}$ there is a $b\in \bM_{m}(A)_{+}$ with 
\[b^{\oplus k}\lesssim a,\,\,\, (a-\delta)_{+}\lesssim b^{\oplus (k+1)}.\]
We say that $A$ is \emph{pure} if $\text{Cu}(A)$ is almost unperforated and almost divisible. 
\end{defn}

Throughout, we assume that $A$ is a unital $C^{*}$-algebra, $K$ a compact Hausdorff space, that we have an identification of $C(K)=Z(A)$, and that there is a faithful center-valued trace $\bE\colon A\to C(K)$. 
We view $K\subseteq \cT(A)$ via $x\mapsto \delta_{x}\circ \bE$. 

For a closed $F\subseteq K$, we set 
\[I_{F}=\{fa:f\in C(K),\ a\in A,\ f|_{F}=0\}.\]
By the Cohen-Hewitt factorization theorem (\cite{Cohen,Hewitt}), this is a closed $2$-sided ideal of $A$. 

\begin{lem}\label{lem: continuous bundles give good quotients}
For every $F\subseteq K$ closed we have 
\[I_{F}=\bigcap_{\tau\in F}\ker(\pi_{\tau}).\]
In particular,
\[\|a+I_{F}\|=\sup_{\tau\in F}\|\pi_{\tau}(a)\|\]
for all $a\in A$. 
\end{lem}

\begin{proof}
The second claim follows from the first as $\ker(\bigoplus_{\tau\in F}\pi_{\tau})=\bigcap_{\tau\in F}\ker(\pi_{\tau})$. 
To prove the first claim, note that
\[I_{F}\subseteq \bigcap_{\tau\in F}\ker(\pi_{\tau}).\]
For the reverse inclusion, suppose  $\pi_{\tau}(a)=0$ for all $\tau\in F$. Given $\varepsilon>0$, let $U=\{\tau\in K:\|\pi_{\tau}(a)\|<\varepsilon\}$. Because we are assuming throughout this subsection that $a\mapsto\|\pi_{\tau}(a)\|$ is continuous, it follows that $U$ is an open subset of $K$. 

Choose $f\in C(K)$ with $f|_{F}=0$ and $f|_{K\setminus U}=1$, and with $0\leq f\leq 1$. Then $fa\in I_{F}$ and for all $\tau\in U$ we have that 
\[\|\pi_{\tau}(a-fa)\|=(1-f(\tau))\|\pi_{\tau}(a)\|<\varepsilon,\]
whereas for all $\tau\in K\setminus U$ we have that $\pi_{\tau}(a-fa)=0$. Thus
\[\|a-fa\|=\sup_{\tau\in K}\|\pi_{\tau}(a-fa)\|\leq \varepsilon.\]
Since $fa\in I_{F}$ and $I_{F}$ is a closed ideal, it follows that $a\in I_{F}$.
\end{proof}

\begin{cor}\label{cor: restrict bundles}
Suppose that $(A,\bE,K)$ is a continuous tracial $C^{*}$-bundle.
For all $F\subseteq K$ closed, view $F\subseteq \cT(A/I_{F})$. If $(A,K)$ is selfless, then $(A/I_{F},F)$ is selfless for all $F\subseteq K$ closed.     
\end{cor}

\begin{proof}
Note that $(A, K)$ is uniformly selfless by Proposition~\ref{prop: Bundle uniform selfless}.  It suffices to show $(A / I_F, F)$ is uniformly selfless by Proposition~\ref{prop: uniform selfless implies selfless}.  The main difficulty is then that $F$ is a faithful set of traces on $A/I_{F}$, which follows from Lemma \ref{lem: continuous bundles give good quotients}.    
\end{proof}

\begin{prop}\label{prop:almost unperforated}
Suppose that $(A,\bE,K)$ is a continuous tracial $C^{*}$-bundle. If $(A,K)$ is selfless,
then $\textnormal{Cu}(A)$ is almost unperforated.
\end{prop}

\begin{proof}
Since $(\bM_{n}(A),\tr\otimes K)$ is selfless by Proposition \ref{prop: matrix amp}, it suffices to show that if $a,b\in A_{+}$ and $k\in \bN$ with $a^{\oplus (k+1)}\lesssim b^{\oplus k}$, then $a\lesssim b$. Let $\varepsilon>0$, and let $F=\{\tau\in K:\|\pi_{\tau}(a)\|\geq \varepsilon\}$. Note that $F$ is closed, since $A$ is a continuous tracial $C^{*}$-bundle.  Let $q_{F}\colon A\to A/I_{F}$ denote the quotient map.

For each $\tau\in F$ we have that $d_{\tau}(a)>0$, and thus $d_{\tau}(b)>0$. Moreover, for each $\tau\in F$ we have 
\[d_{\tau}(a)\leq \frac{k}{k+1}d_{\tau}(b)<d_{\tau}(b).\]
Since $A/I_{F}$ is selfless by Corollary \ref{cor: restrict bundles}, and hence has strict comparison by Theorem \ref{thm: finally we get strict comparsion}, it follows that $a\lesssim b.$ Hence we may find an $r\in A$ with
\[\|q_{F}(r)q_{F}(b)q_{F}(r)^{*}-q_{F}(a)\|<\varepsilon.\]
Set 
\[U=\{\tau\in K:\|\pi_{\tau}(rbr^{*}-a)\|<\varepsilon\}.\]
Then, since $A$ is a continuous $C^{*}$-bundle over $K$, we have that $U$ is open and contains $F$. Let $f\in C(K)_{+}$ with $1_{F}\leq f\leq 1_{U}$, and set $s=f^{1/2}r$. Then for all $\tau\in F$ we have that 
\[\|\pi_{\tau}(sbs^{*}-a)\|=\|\pi_{\tau}(rbr^{*}-a)\|<\varepsilon,\]
whereas for all $\tau\in K\setminus U$ we have that $\tau\notin F$ and so
\[\|\pi_{\tau}(sbs^{*}-a)\|=\|\pi_{\tau}(a)\|<\varepsilon.\]
Finally, for all $\tau\in U\setminus F$, we have that 
\[\|\pi_{\tau}(sbs^{*}-a)\|=\|f(\tau)\pi_{\tau}(rbr^{*})-\pi_{\tau}(a)\|\leq f(\tau)\|\pi_{\tau}(rbr^{*}-a)\|+(1-f(\tau))\|\pi_{\tau}(a)\|.\]
Because $\tau\notin F$, the second term is less than $\varepsilon,$ and the first is less than $\varepsilon$ by choice of $U$. Hence
\[\|\pi_{\tau}(sbs^{*}-a)\|<2\varepsilon \text{ for all $\tau\in U\setminus F$.}\]
Altogether, we have shown that 
\[\|sbs^{*}-a\|=\sup_{\tau\in K}\|\pi_{\tau}(sbs^{*}-a)\|<\varepsilon,\]
and since $\varepsilon>0$ was arbitrary, this proves that $a\lesssim b$. 
\end{proof}

\begin{prop}
Suppose $(A,\bE,K)$ is a continuous tracial $C^{*}$-bundle.
If $(A,K)$ is  selfless,
then $\textnormal{Cu}(A)$ is almost divisible.

\end{prop}

\begin{proof}
As before, since $(\bM_{n}(A),\tr\otimes K)$ is  selfless by Proposition \ref{prop: matrix amp}, it suffices to show that if $b\in A_{+}$, $k\in \bN$, and $\delta>0$, then there is some $a\in A_{+}$ with $a^{\oplus k}\lesssim b$ and $(b-\delta)_{+}\lesssim a^{\oplus (k+1)}$.
Let $h_{\delta}\in C([0,+\infty))_{+}$ with $0\leq h_{\delta}\leq 1$, $h_{\delta}=0$ on $[0,\delta/4]$ and $h_{\delta}=1$ on $[\delta/2,\infty)$. 
Let 
\[F=\{\tau\in K:\|\pi_{\tau}(b)\|\geq \delta/2\}.\]
Adopt notation as in Proposition \ref{prop:almost unperforated}
Note that $\tau\mapsto \frac{1}{(k+1/2)}\tau(h_{\delta}(b))$ is a continuous affine function on $\cT(A)$. Thus by Theorem \ref{thm:ThielAI} we may approximate $\frac{1}{k+1/2}\tau(h_{\delta}(b))$ uniformly by functions of the form $d_{\tau}(c)$ for $c\in A_{+}$.  
Since $\tau(h_{\delta}(b))>0$ for all $\tau\in F$ (and hence $\inf_{\tau\in F}\tau(h_{\delta}(b))>0$ by compactness), we may thus find a $\overline{c}\in (A/I_{F})_{+}$ so that 
\[(k+1/3)d_{\tau}(\overline{c})\leq \tau(h_{\delta}(b))\leq (k+2/3)d_{\tau}(\overline{c}), \text{ for all $\tau\in F$.}\]
Write $\overline{c}=q_{F}(c)$ for some $c\in A_{+}$.
In particular,   since $\|\pi_{\tau}(b)\|\geq \delta/2$  for all $\tau\in F$ it follows that
\[d_{\tau}(c)\geq \frac{\tau(h_{\delta}(b))}{k+2/3}>0 \text{ for all $\tau\in F$}.\]
Thus for all $\tau\in F$ we have
\[kd_{\tau}(c)<(k+1/3)d_{\tau}(c)\leq \tau(h_{\delta}(b))\leq d_{\tau}(b).\]
Similarly,
\[d_{\tau}((b-\delta)_{+})\leq \tau(h_{\delta}(b))\leq (k+2/3)d_{\tau}(c)<(k+1)d_{\tau}(b). \]
Since $A/I_{F}$ has strict comparison, we have 
\[q_{F}(c^{\oplus k})\lesssim q_{F}(b)\]
\[q_{F}((b-\delta)_{+})\lesssim q_{F}(c^{\oplus (k+1)}).\]
By R\o rdam's lemma, we may choose $r\in \bM_{(k+1),1}(A)$ so that $q_{F}(r)q_{F}(c)^{\oplus (k+1)}q_{F}(r)^{*}=(q_{F}(b)-2\delta)_{+}$ (this follows by slight modifications of the proof of \cite[Proposition 2.4]{RordamLemma}).
Set $\varepsilon=\frac{\delta}{\|w\|^{2}+1}$, and choose $s\in \bM_{1,k}(A)$ so that 
\[\|q_{F}(s)q_{F}(b)q_{F}(s)^{*}-q_{F}(c)^{\oplus k})\|<\varepsilon.\]

Let 
\[U=\{\tau\in K:\|\pi_{\tau}(sbs^{*}-c^{\oplus k})\|<\varepsilon, \|\pi_{\tau}(rc^{\oplus (k+1)}r^{*}-(b-2\delta)_{+})\|<\varepsilon\},\]
note that $U$ is an open set as $A$ is a continuous tracial $C^{*}$-bundle. Since $F\subseteq U$ we may find an $f\in C(K)$ with $1_{F}\leq f\leq 1_{U}$. Then:
\[\|(f^{1/2}s)b(f^{1/2}s)^{*}-(fc)^{\oplus k}\|<\varepsilon,\]
so  $[(fc-\varepsilon)_{+}]^{\oplus k}\lesssim (f^{1/2}s)b(f^{1/2}s)^{*}\lesssim b$. 
Moreover, for $\tau\in K\setminus F$ we have that $(\pi_{\tau}(b)-2\delta)_{+}=0$ and since $f|_{F}=1$ it follows that $f(b-2\delta)_{+}=(b-2\delta)_{+}$. 
Thus
\[\|r(fc)^{\oplus (k+1)}r^{*}-(b-2\delta)_{+}\|=\|r(fc)^{\oplus (k+1)}r^{*}-f(b-2\delta)_{+}\|\leq \sup_{\tau\in U}\|\pi_{\tau}(rc^{\oplus (k+1)}r^{*}-(b-2\delta)_{+})\|\leq \varepsilon.\]
So
\[\|r(fc-\varepsilon)_{+}^{\oplus k}r^{*}-(b-2\delta)_{+}\|\leq (\|r\|^{2}+1)\varepsilon<\delta.\]
Hence
\[(b-3\delta)_{+}\lesssim r(fc-\varepsilon)_{+}^{\oplus (k+1)}\lesssim (fc-\varepsilon)_{+}^{\oplus (k+1)}.\]
Since $\delta>0$ was arbitrary, we can replace $\delta$ with $\delta/3$ and set $a=(fc-\varepsilon)_{+}$ to complete the proof.    
\end{proof}

\begin{cor}\label{cor:Pure}
Suppose that $(A,\bE,K)$ is a continuous tracial $C^{*}$-bundle.
If $(A,K)$ is  selfless, then  $A$ is a pure $C^{*}$-algebra.    
\end{cor}

\begin{proof}
By definition, a pure $C^{*}$-algebra is one whose Cuntz semigroup is almost unperforated and almost divisible.     
\end{proof}

\bibliographystyle{amsalpha}
\bibliography{generator}

\end{document}